\documentclass[11pt]{amsart}
\usepackage{amsmath,amssymb,amsthm}
\usepackage[english]{babel}
\usepackage[left=2.1cm,right=2.1cm,top=2.71cm,bottom=2.71cm]{geometry}
\usepackage[colorlinks=true,urlcolor=black,citecolor=black,linkcolor=black,
  pdfpagelabels,bookmarksnumbered,bookmarksopen]{hyperref}
\usepackage{xcolor}
\newif\ifmpcomparison
\mpcomparisontrue
\DeclareRobustCommand{\red}[1]{\ifmpcomparison{\color{red}#1}\fi}

\makeatletter
\def\@seccntformat#1{\protect\textup{\protect\@secnumfont
  \csname the#1\endcsname\protect\enspace}}
\makeatother
\newtheorem{theorem}{Theorem}[section]
\newtheorem{lemma}[theorem]{Lemma}
\newtheorem{proposition}[theorem]{Proposition}
\theoremstyle{remark}
\newtheorem{remark}[theorem]{Remark}
\theoremstyle{plain}
\numberwithin{equation}{section}
\newcommand{\R}{\mathbb R}
\newcommand{\Z}{\mathbb Z}
\newcommand{\V}{\mathbb V}
\newcommand{\e}{\mathrm e}

\title[Singular limit of normalized mountain-pass solutions]
{Singular limit of normalized mountain-pass\\
solutions to the nonlinear Schr\"odinger equation\\
on lattice graphs and metric grids}
\author[C. Ji]{Chao Ji}

\address[C. Ji]{\newline\indent
	School of Mathematics
	\newline\indent
	East China University of Science and Technology
	\newline\indent
	Shanghai 200237, PR China }
\email{\href{mailto:jichao@ecust.edu.cn}{jichao@ecust.edu.cn}}

\author[K. Sheng]{Kai Sheng}

\address[K. Sheng]{\newline\indent
	School of Mathematics
	\newline\indent
	East China University of Science and Technology
	\newline\indent
	Shanghai 200237, PR China}

\email{\href{mailto:shengkai2001@outlook.com}{shengkai2001@outlook.com}}

\date{}

\begin{document}
\emergencystretch=4em
\raggedbottom
\makeatletter
\@secpenalty=0
\@beginparpenalty=0
\@endparpenalty=0
\makeatother

\begin{abstract}
In this paper, we study the singular limit of normalized mountain-pass
solutions of the nonlinear Schr\"odinger equation on lattice graphs of
dimension $d\geq1$ and on metric grids of dimension $d\geq2$ as the
edge length $\varepsilon>0$ tends to zero.
First, we prove that in the mass-critical case $p=2+4/d$, the problem
on $\Z_\varepsilon^d$ admits both a positive energy ground state and a
positive normalized mountain-pass solution for every $\varepsilon>0$
and every mass $\mu$ sufficiently close to $\mu_*$ from below, where
$\mu_*$ denotes the critical mass on $\R^d$.
For any fixed mass, however, the rescaled extensions
of positive solutions cannot converge strongly in $H^1(\R^d)$ to a
positive solution of $-\Delta u+\omega u=u^{1+4/d}$ in $\R^d$ for any
prescribed $\omega>0$ as the rescaled edge length $\sigma>0$ tends to zero.
When the mass $\mu$ varies, we show by a finite-dimensional reduction that such convergence holds
for a suitable choice of positive normalized mountain-pass solutions
on lattice graphs if and only if $(\mu_*-\mu)/\sigma^2\rightarrow c_d\omega$ as
$\sigma\rightarrow0$, where $c_d>0$ is an explicit constant depending
only on $d$. In contrast, under the same condition on the masses, the $L^2$-norms
of the gradients of the rescaled extensions of positive energy ground
states tend to infinity.
Then, in the mass-supercritical regime $2+4/d<p<2^*$, we use a local
minimization argument under an additional constraint to obtain a
positive normalized mountain-pass solution for every prescribed mass
$\mu>0$ and all sufficiently small $\varepsilon>0$.
Moreover, the extensions of suitably chosen solutions converge
strongly in $H^1(\R^d)$, up to translations, to the corresponding
mountain-pass solution on $\R^d$ as $\varepsilon\rightarrow0$, and we
obtain an explicit rate of convergence for the mountain-pass levels.
Finally, we establish analogous results on metric grids and determine
the corresponding constant in the mass-critical case, where,
under the additional assumption that the masses~remain~bounded,
we also prove the necessity of the convergence condition.
\end{abstract}
\maketitle

\section{Introduction}

In this paper, we study the singular limit of normalized mountain-pass solutions
of the nonlinear Schr\"odinger equation on lattice graphs and metric grids as
the edge length tends to zero.
Firstly,~we consider the lattice graph $\Z_\varepsilon^d=(\V_\varepsilon^d,\mathbb E_\varepsilon^d)$
for $d\geq1$ and $\varepsilon>0$, where $\V_\varepsilon^d=\varepsilon\Z^d$ and
$\mathbb E_\varepsilon^d=\{\{x,y\}:x,y\in\V_\varepsilon^d,\ |x-y|=\varepsilon\}$.
On $\V_\varepsilon^d$ we study the following problem
\begin{equation}\label{eq:lattice}
  \left\{
  \begin{aligned}
    &-\Delta_\varepsilon u+\lambda u=|u|^{p-2}u \quad\text{on }\V_\varepsilon^d,\\
    &\varepsilon^d\sum_{x\in \V_\varepsilon^d}|u(x)|^2=\mu,
  \end{aligned}
  \right.
\end{equation}
where $\mu>0$ is prescribed and the frequency $\lambda\in\R$ is to be
determined together with $u$. We use the rescaled graph Laplacian
$\Delta_\varepsilon$ on $\V_\varepsilon^d$, defined by
$\Delta_\varepsilon u(x)=\frac{1}{\varepsilon^2}\sum_{y\sim x}(u(y)-u(x))$,
where $y\sim x$ means $\{x,y\}\in\mathbb E_\varepsilon^d$.
Our main results concern $2+4/d\leq p<2^*$, where
$2^*=\infty$ for $d=1,2$ and $2^*=2d/(d-2)$ for $d\geq3$.

To explain how the singular limit arises, we first recall that the
rescaled graph Laplacian $\Delta_\varepsilon$ in \eqref{eq:lattice} is a centered
finite difference approximation of the Laplacian on $\R^d$
(see, for instance, \cite[Section~1]{HeJi}). Indeed, by Taylor's
formula, for every $v\in C_c^\infty(\R^d)$, we have
\[
 \sup_{x\in\V_\varepsilon^d}\left|\Delta_\varepsilon(v|_{\V_\varepsilon^d})(x)-\Delta v(x)\right|
 \rightarrow0\qquad\text{as }\varepsilon\rightarrow0 .
\]
Moreover, since each vertex $x\in\V_\varepsilon^d$ corresponds to a cube
$x+[0,\varepsilon)^d$ of volume $\varepsilon^d$, it follows from the definition of the
Riemann integral that
\[
 \varepsilon^d\sum_{x\in\V_\varepsilon^d}|v(x)|^r\rightarrow\int_{\R^d}|v|^r\,dx
 \qquad\text{as }\varepsilon\rightarrow0,\quad r=2,p.
\]

For $d\geq2$, we obtain the metric grid $\mathcal G_\varepsilon^d$ by joining
neighboring vertices of $\Z_\varepsilon^d$ by edges of length~$\varepsilon$.
In order to approximate the $L^2$-mass on $\R^d$ by an integral on
$\mathcal G_\varepsilon^d$, we associate with each vertex $x\in\V_\varepsilon^d$
the $d$ edges $[x,x+\varepsilon e_j]$, $1\le j\le d$, where
$e_1,\ldots,e_d$ denote the standard basis vectors of $\R^d$.
Since these edges have total length $d\varepsilon$, the measure
$(\varepsilon^{d-1}/d)\,ds$, where $s$ denotes arclength, assigns them
the same weight $\varepsilon^d$ as the vertex $x$ in \eqref{eq:lattice}. Moreover, since $|v'|^2=|\partial_jv|^2$ on
each edge parallel to the $j$-th coordinate axis, the estimates of
Dovetta \cite[Lemma~4.1]{Dovetta} give, for every $v\in C_c^\infty(\R^d)$
and $r=2,p$,
\[
 \begin{aligned}
 \frac{\varepsilon^{d-1}}d\int_{\mathcal G_\varepsilon^d}|v|^r\,ds
 &\rightarrow\int_{\R^d}|v|^r\,dx,\\
 \varepsilon^{d-1}\int_{\mathcal G_\varepsilon^d}|v'|^2\,ds
 &\rightarrow\int_{\R^d}|\nabla v|^2\,dx
 \end{aligned}
 \qquad\text{as }\varepsilon\rightarrow0 .
\]
Accordingly, we consider the following problem on $\mathcal G_\varepsilon^d$
with prescribed mass $\mu>0$
\begin{equation}\label{eq:metric}
  \left\{
  \begin{aligned}
    &-u''+\frac{\lambda}{d}u=\frac1d|u|^{p-2}u
      &&\text{on each edge},\\
    &\sum_{\e\succ\mathrm v}\frac{du}{dx_\e}(\mathrm v)=0
      &&\text{for every }\mathrm v\in\V_\varepsilon^d,\\
    &\frac{\varepsilon^{d-1}}d\int_{\mathcal G_\varepsilon^d}|u|^2\,ds=\mu,
  \end{aligned}
  \right.
\end{equation}
where $u$ is continuous on $\mathcal G_\varepsilon^d$, $\e\succ\mathrm v$ means that
the edge $\e$ is incident to the vertex $\mathrm v$, and $x_\e$ denotes
arclength along $\e$ measured from $\mathrm v$.
Nonlinear Schr\"odinger equations on metric graphs are used to describe
stationary waves on networks of one-dimensional wires
(see, for instance, \cite{GnutzmannWaltner}).

Problems \eqref{eq:lattice} and \eqref{eq:metric} arise from the study
of standing waves of prescribed mass for the focusing nonlinear
Schr\"odinger equation. Indeed, substituting $\psi(t,x)=e^{i\omega t}u(x)$
into the time-dependent nonlinear Schr\"odinger equation on $\R^d$
\[
 i\partial_t\psi=-\Delta\psi-|\psi|^{p-2}\psi
\]
yields $-\Delta u+\omega u=|u|^{p-2}u$.
Since the $L^2$-mass is conserved under the nonlinear Schr\"odinger flow
and is equal to $\|u\|_2^2$ for a standing wave of this form, it is
natural to prescribe $\|u\|_2^2=\mu$ and determine $\omega$ together
with $u$.
From a variational point of view, this amounts to finding a critical
point of $E_{\R^d}(u)=\frac12\|\nabla u\|_2^2-\frac1p\|u\|_p^p$ under
the constraint $\|u\|_2^2=\mu$, with $\omega$ as the Lagrange multiplier
(see \cite{Cazenave} and \cite[Section~1]{JeanjeanLu}).
The same variational interpretation holds for \eqref{eq:lattice} and
\eqref{eq:metric}, with $\lambda$ as the Lagrange multiplier.
Following He and Ji \cite{HeJi}, we call a global minimizer of the energy
functional under the mass constraint an \emph{energy ground state} at mass $\mu$.
At a fixed frequency $\omega>0$, an \emph{action ground state} is a global
minimizer of the action functional on the associated Nehari manifold.
In the sequel, we call a solution of prescribed mass a normalized
mountain-pass solution if it attains the mountain-pass level of the
corresponding
energy functional under the mass constraint.
Thus, the study of the singular limit of \eqref{eq:lattice} and
\eqref{eq:metric} is naturally connected to the approximation of standing
wave profiles on $\R^d$ by the extensions of normalized solutions on
$\V_\varepsilon^d$ and $\mathcal G_\varepsilon^d$ as $\varepsilon\rightarrow0$ (see~\cite{Dovetta,HeJi}).

\subsection{Literature review}
To explain the role of normalized mountain-pass solutions in the study
of the singular limit, we first recall how the existence of energy ground states
on $\R^d$ depends on $p$.
For the power nonlinearity $f(u)=|u|^{p-2}u$, the critical exponent
with respect to the $L^2$-constraint is $2+4/d$.
In the mass-subcritical case $2<p<2+4/d$, Cazenave and Lions
\cite[Theorem~II.1]{CazenaveLions} proved the compactness of minimizing
sequences up to translations and thereby established the existence of
an energy ground state on $\R^d$ for every prescribed mass $\mu>0$.
When $p=2+4/d$, however, the existence of an energy ground state depends also
on the prescribed mass.
Indeed, Weinstein \cite[Theorem~B and Corollary~2.1]{WeinsteinSharp} expressed
the best constant in the Gagliardo--Nirenberg inequality on $\R^d$ in terms of
the positive radial solution $Q_*\in H^1(\R^d)$ of
$-\Delta Q_*+Q_*=Q_*^{1+4/d}$.
For $\mu_*=\|Q_*\|_2^2$, the sharp Gagliardo--Nirenberg inequality
on $\R^d$ and the mass-preserving scaling $u_s(x)=s^{d/2}u(sx)$,
$s>0$, give
\[
 \inf_{\|u\|_2^2=\mu}E_{\R^d}(u)=
 \begin{cases}
  0,&0<\mu\le\mu_*,\\
  -\infty,&\mu>\mu_*,
 \end{cases}
\]
and the infimum is attained if and only if $\mu=\mu_*$.

In the mass-supercritical case $2+4/d<p<2^*$, since
$E_{\R^d}(u_s)\rightarrow-\infty$ as $s\rightarrow+\infty$ for every
nonzero $u\in H^1(\R^d)$, one can no longer obtain normalized solutions
by global minimization. A natural approach is then to apply the
mountain-pass theorem. However, one of the main difficulties is to
obtain a bounded Palais--Smale sequence. To overcome this difficulty,
Jeanjean \cite[Theorems~2.1 and~2.2]{Jeanjean} introduced
the scaling parameter as an additional variable and proved the existence
of a normalized mountain-pass solution for every prescribed mass $\mu>0$.
Another approach to obtaining bounded Palais--Smale sequences is the
monotonicity trick introduced by Struwe \cite{Str88} and developed by
Jeanjean \cite{Je99}. Recently, Borthwick, Chang, Jeanjean and Soave
\cite[Theorem~1.5]{BCJS24} extended this approach to constrained functionals.
For further results on normalized solutions on $\R^d$, we refer to
\cite{BieganowskiMederski,IkomaTanaka,JeanjeanLu,JeanjeanLu2020,Soave2020} and the references therein.

We next turn to the prescribed-mass problem on $\V_\varepsilon^d$ for fixed $\varepsilon>0$.
In contrast to the case of $\R^d$, the corresponding functional is
bounded below at every prescribed mass even when $p>2+4/d$.
Indeed, since $\varepsilon^d\sum_{x\in\V_\varepsilon^d}|u(x)|^2=\mu$ implies
$\|u\|_\infty^2\leq\mu \varepsilon^{-d}$, we have
\[
 \inf_{\varepsilon^d\sum_{x\in\V_\varepsilon^d}|u(x)|^2=\mu}
 \left\{
 \frac{\varepsilon^{d-2}}{2}\sum_{x\in\V_\varepsilon^d}\sum_{j=1}^d
 |u(x+\varepsilon e_j)-u(x)|^2
 -\frac{\varepsilon^d}{p}\sum_{x\in\V_\varepsilon^d}|u(x)|^p
 \right\}
 \geq -\frac{\mu^{p/2}}{p \varepsilon^{d(p-2)/2}}>-\infty.
\]
For $\varepsilon=1$, Weinstein
\cite[Theorem~3.1 and Propositions~4.1--4.2]{Weinstein} used an interpolation inequality on $\V_1^d$
to show that this infimum is negative for every $\mu>0$ if
$2<p<2+4/d$, whereas for $p\geq2+4/d$ it is negative if and only if
$\mu$ exceeds a positive threshold.
For a more general class of nonlinearities, He, Ji and Tao
\cite[Theorem~1.1\textup{(i)--(ii)}]{HeJiTao} further proved by discrete
Schwarz rearrangement on $\V_1^d$ that the infimum, whenever negative,
is attained by a positive function.

Once normalized solutions have been obtained for fixed $\varepsilon>0$, it is
natural to study their behavior as $\varepsilon\rightarrow0$. One approach
is to construct solutions on $\V_\varepsilon^d$ by perturbing ground states
on $\R^d$. Using piecewise affine finite elements, Bambusi and Penati
\cite[Theorem~2.1]{BambusiPenati} obtained standing waves of prescribed
mass for $d=1,2$ and $3\leq p<2+4/d$.
For $p=4$ and $d=1,2,3$, Jenkinson and Weinstein
\cite[Theorems~3.1 and~3.2]{JenkinsonWeinstein} used a bifurcation
argument to construct branches of standing waves parametrized by
the frequency.

Another approach is to start with ground states on $\V_\varepsilon^d$ and
study the convergence of their extensions as $\varepsilon\rightarrow0$.
In this direction, He and Ji \cite[Theorem~1.1]{HeJi} first extended
the vertex values to the edges and then to $\R^d$. For $2<p<2^*$ and
a fixed frequency, they proved that, as $\varepsilon\rightarrow0$, the extensions
of positive action ground states converge
strongly in $H^1(\R^d)$, up to
translations, to an action ground state on $\R^d$ at the same frequency.
Moreover, for $2<p<2+4/d$, they proved that, as $\varepsilon\rightarrow0$,
the energy ground-state level on $\V_\varepsilon^d$ converges to that on $\R^d$
and the extensions of positive energy ground states converge strongly
in $H^1(\R^d)$, up to translations, to an energy ground state on $\R^d$ at the same mass
(see \cite[Theorem~1.3]{HeJi}).
For $d\geq2$ and $2+4/d<p<2^*$, however, He and Ji
\cite[proof of Theorem~1.4, (4.2)--(4.3)]{HeJi} used a function supported at a single vertex
to show that the constrained infimum on $\V_\varepsilon^d$ tends to $-\infty$
as $\varepsilon\rightarrow0$.
Moreover, they proved that the $H^1(\R^d)$-norms of the extensions of
positive energy ground states tend to infinity as $\varepsilon\rightarrow0$
(see \cite[Theorem~1.4]{HeJi}).

We now turn to the prescribed-mass problem on $\mathcal G_\varepsilon^d$,
where the existence of energy ground states depends both on the dimension $d$
of the grid and on the one-dimensional structure of its edges. Combining the one- and two-dimensional Sobolev
inequalities on $\mathcal G_1^2$, Adami, Dovetta, Serra and Tilli
\cite[Theorem~1.2]{AdamiDovettaSerraTilli} proved that, for $4<p<6$,
the constrained infimum is attained if and only if the mass is greater
than or equal to a positive threshold. By the Sobolev inequality on
$\mathcal G_1^3$, Adami and Dovetta \cite[Theorem~1.1]{AdamiDovetta}
obtained the analogous result for $10/3<p<6$.
For $p>6$, however, the constrained infimum is $-\infty$ at every
mass $\mu>0$, since a function of mass $\mu$ can be concentrated
in the interior of a single edge and $6$ is the mass-critical
exponent in dimension one. Nevertheless, by a mountain-pass
argument, Dovetta, Jeanjean and Serra
\cite[Theorem~1.2]{DovettaJeanjeanSerra} proved the existence of
positive normalized solutions on periodic metric graphs for
sufficiently small prescribed masses.

With regard to the singular limit on $\mathcal G_\varepsilon^d$, Dovetta
\cite[Theorems~2.1 and~2.2]{Dovetta} used restriction and extension
estimates to construct minimizing sequences on $\R^d$.
For $2<p<2^*$, he proved that, at fixed frequency, the extensions of
positive action ground states converge
strongly in $H^1(\R^d)$, up to translations,
to the corresponding action ground state on $\R^d$ as $\varepsilon\rightarrow0$.
For the prescribed-mass problem with $2<p<2+4/d$, he further proved
that the energy ground-state level on $\mathcal G_\varepsilon^d$ converges to that
on $\R^d$ and the extensions of positive energy ground states converge strongly
in $H^1(\R^d)$, up to translations, to the corresponding energy ground state
on $\R^d$ as $\varepsilon\rightarrow0$.

Motivated by He and Ji \cite{HeJi} and Dovetta
\cite{Dovetta}, in this paper we study the existence of
normalized mountain-pass solutions for $p=2+4/d$ and the singular limit
of normalized mountain-pass solutions for $2+4/d\le p<2^*$. In the mass-critical case, since every positive
$H^1(\R^d)$ solution at a positive frequency has mass $\mu_*$,
we first ask whether the rescaled extensions of positive solutions
can converge to such a solution at the fixed mass $\mu_*$.
If the mass is allowed to vary, we further ask how fast it must
approach $\mu_*$ relative to the rescaled edge length for the limit
to have a prescribed frequency. In view of \cite[Theorem~1.4]{HeJi}, we next ask whether, in the
mass-supercritical case, one can choose, for every prescribed mass,
positive normalized mountain-pass solutions whose extensions converge
to the corresponding solution~on~$\R^d$~as~$\varepsilon\rightarrow0$.

\subsection{Main results}\label{subsec:main-results}
In order to compare solutions of \eqref{eq:lattice} with those on $\R^d$,
we first introduce some notation. In view of the mass constraint in
\eqref{eq:lattice}, we take $m_{\V_\varepsilon^d}$ to be $\varepsilon^d$ times the counting
measure on $\V_\varepsilon^d$, while $m_{\R^d}$ denotes Lebesgue measure on $\R^d$.
For $X=\V_\varepsilon^d$ or $\R^d$, we work in the real Sobolev space $H^1(X)$ and
recall that $H^1(\V_\varepsilon^d)=\ell^2(\V_\varepsilon^d)$ as sets for each fixed $\varepsilon>0$.
With this notation, for $u\in H^1(X)$, we set
\[
 M_X(u)=\int_X|u|^2\,dm_X,\qquad
 E_X(u)=\frac12 A_X(u)-\frac1p\int_X|u|^p\,dm_X,
\]
where
\[
 A_{\V_\varepsilon^d}(u)=\varepsilon^{d-2}\sum_{x\in \V_\varepsilon^d}\sum_{j=1}^d
       |u(x+\varepsilon e_j)-u(x)|^2,\qquad
 A_{\R^d}(u)=\int_{\R^d}|\nabla u|^2\,dx.
\]
Given $\mu>0$, we further set $H^1_\mu(X)=\{u\in H^1(X):M_X(u)=\mu\}$.
By the Lagrange multiplier method, the critical points of
$E_{\V_\varepsilon^d}$ on $H^1_\mu(\V_\varepsilon^d)$ are precisely the solutions of
\eqref{eq:lattice} for some $\lambda\in\R$. Compared with the normalization
used by He and Ji \cite[(1.8) and Theorem~1.3]{HeJi}, our constraint
$H^1_\mu(\V_\varepsilon^d)$ corresponds to $H^1_{\mu/\varepsilon^d}(\V_\varepsilon^d)$
in their notation, and $E_{\V_\varepsilon^d}$ is $\varepsilon^{d-1}$ times
their energy functional $\widehat E_{\V_\varepsilon^d}$.

We first consider \eqref{eq:lattice} in the mass-critical case
$p=2+4/d$. For masses sufficiently close to $\mu_*$ from below, we prove
the existence of both a positive energy ground state and a positive normalized
mountain-pass solution. To compare the limiting behavior of these two
solutions, we use the piecewise-affine extension operator
$\hat{\mathcal A}:H^1(\V_\varepsilon^d)\rightarrow H^1(\R^d)$ introduced by He and Ji \cite[Section~3]{HeJi}
(see Section~\ref{subsec:restriction-extension}).
As for the corresponding problem on $\R^d$, recall that for every
$\omega>0$ and $a\in\R^d$ the function
$q_{\omega,a}(x)=\omega^{d/4}Q_*(\sqrt\omega(x-a))$ satisfies
\[
 -\Delta q_{\omega,a}+\omega q_{\omega,a}=q_{\omega,a}^{p-1}
 \quad\text{in }\R^d,\qquad \|q_{\omega,a}\|_2^2=\mu_* .
\]
Thus, the mass $\mu_*$ alone does not determine the frequency $\omega$.
Under the mass-preserving scaling $u(x)\mapsto\ell^{d/2}u(\ell x)$,
$\ell>0$, the edge length becomes $\varepsilon/\ell$. In the following theorem,
we give a necessary condition on the mass for the rescaled extensions
of positive solutions to converge to $q_{\omega,0}$. Moreover, we show
that this condition is also sufficient for a suitable choice of positive
normalized mountain-pass solutions. For this purpose, set
$D_1=\sum_{j=1}^d\|\partial_{jj}Q_*\|_2^2$.

\begin{theorem}\label{thm:critical-lattice}
Let $d\ge1$ and $p=2+4/d$.
\begin{enumerate}
\item[\textup{(i)}] There exists $\delta_d\in(0,\mu_*)$, depending only
on $d$, such that for every $\varepsilon>0$ and every $\mu\in(\mu_*-\delta_d,\mu_*)$,
problem \eqref{eq:lattice} admits two distinct positive solutions,
an energy ground state $g_\varepsilon$ at mass $\mu$ and a normalized
mountain-pass solution $u_\varepsilon$, with
\[
 E_{\V_\varepsilon^d}(g_\varepsilon)<0<E_{\V_\varepsilon^d}(u_\varepsilon).
\]
\end{enumerate}

In \textup{(ii)} and \textup{(iii)}, fix $\omega>0$ and let $(m_n)$ be a
sequence of positive masses. Suppose that the edge lengths $\varepsilon_n>0$
and the scaling parameters $\ell_n>0$ satisfy
$\varepsilon_n/\ell_n\rightarrow0$ as $n\rightarrow\infty$.
\begin{enumerate}
\item[\textup{(ii)}] Let $u_n\in H^1_{m_n}(\V_{\varepsilon_n}^d)$ be a positive
solution of \eqref{eq:lattice} with $\varepsilon=\varepsilon_n$ and $\mu=m_n$.
If there exist $y_n\in\V_{\varepsilon_n}^d$ such that
\begin{equation}\label{eq:lattice-limit-omega}
 \ell_n^{d/2}(\hat{\mathcal A}u_n)(y_n+\ell_n\,\cdot)
 \rightarrow q_{\omega,0}\quad\text{in }H^1(\R^d)
 \quad\text{as }n\rightarrow\infty,
\end{equation}
then the masses satisfy
\begin{equation}\label{eq:lattice-mass-omega}
 \frac{\mu_*-m_n}{(\varepsilon_n/\ell_n)^2}\rightarrow\frac{\omega D_1}{6}
 \qquad\text{as }n\rightarrow\infty .
\end{equation}
In particular, \eqref{eq:lattice-limit-omega} cannot hold if $m_n\equiv\mu$ for some $\mu>0$.

\item[\textup{(iii)}] Conversely, if \eqref{eq:lattice-mass-omega} holds,
then for all sufficiently large $n$ one can choose positive normalized
mountain-pass solutions $u_n\in H^1_{m_n}(\V_{\varepsilon_n}^d)$ of \eqref{eq:lattice}
satisfying \eqref{eq:lattice-limit-omega} with $y_n=0$. The corresponding
Lagrange multipliers satisfy $\ell_n^2\lambda_n\rightarrow\omega$ as
$n\rightarrow\infty$.
In contrast, every sequence of positive energy ground states $g_n$
on $\V_{\varepsilon_n}^d$ at masses $m_n$ satisfies
\[
 \ell_n\|\nabla \hat{\mathcal A}g_n\|_2\rightarrow+\infty
 \qquad\text{as }n\rightarrow\infty .
\]
\end{enumerate}
\end{theorem}

We next consider \eqref{eq:lattice} in the mass-supercritical regime
$2+4/d<p<2^*$. In contrast to the mass-critical case, the frequency of
a positive $H^1(\R^d)$ solution is now uniquely determined by its mass.
Indeed, let $P\in H^1(\R^d)$ be the positive radial solution of $-\Delta P+P=P^{p-1}$
in $\R^d$. For each $\omega>0$, every positive $H^1(\R^d)$ solution
at frequency $\omega$ is, up to translation, $\omega^{1/(p-2)}P(\sqrt\omega\,\cdot)$
(see \cite[Theorem~1.2]{Frank}). Since $2/(p-2)-d/2<0$, its mass
$\omega^{2/(p-2)-d/2}\|P\|_2^2$ decreases from $+\infty$ to $0$ as
$\omega$ increases from $0$ to $+\infty$.
Thus, for each $\mu>0$ there exist a unique $\omega_\mu>0$ and a
unique positive radial solution $\varphi_\mu\in H^1(\R^d)$ of
\begin{equation}\label{eq:euclidean-equation}
 -\Delta \varphi_\mu+\omega_\mu \varphi_\mu=\varphi_\mu^{p-1}\quad\text{in }\R^d,\qquad
 \|\varphi_\mu\|_2^2=\mu .
\end{equation}

To compare the mountain-pass levels on $\V_\varepsilon^d$ and $\R^d$ in the
mass-supercritical case, fix $0<a\le a_0(d,p,\mu)$ as in
Lemma~\ref{lem:endpoint-signs}.
For $X=\V_\varepsilon^d$ or $\R^d$, set
\begin{equation}\label{eq:mp-path-class}
 \begin{aligned}
 \Gamma_X&=\{\gamma\in C([0,1],H^1_\mu(X)):
             A_X(\gamma(0))\le a,\ E_X(\gamma(1))<0\},\\
 c_X(\mu)&=\inf_{\gamma\in\Gamma_X}\max_{s\in[0,1]}E_X(\gamma(s)).
 \end{aligned}
\end{equation}
Since $a$ is fixed, we omit the dependence of $\Gamma_X$ and $c_X(\mu)$
on $a$. For $2\leq r<2^*$, we further set
\[
 \beta(d,r)=\min\{1,d-(d-2)r/2\}.
\]
In the following theorem, we first estimate the difference between the
two mountain-pass levels and then prove the existence and convergence
of positive normalized mountain-pass solutions on $\V_\varepsilon^d$.

\pagebreak[3]
\begin{samepage}
\begin{theorem}\label{thm:lattice}
Let $d\geq1$, $2+4/d<p<2^*$ and $\mu>0$. For each
$0<a\leq a_0(d,p,\mu)$ there exist $C,\varepsilon_0>0$, depending only on
$d,p,\mu,a$, such that the following hold.
\begin{enumerate}
\item[\textup{(i)}] The mountain-pass level on $\R^d$ satisfies
$c_{\R^d}(\mu)=E_{\R^d}(\varphi_\mu)>0$, and
\[
 |c_{\V_\varepsilon^d}(\mu)-c_{\R^d}(\mu)|\le C \varepsilon^{\beta(d,p)}
 \qquad(0<\varepsilon<\varepsilon_0).
\]
\item[\textup{(ii)}] For every $0<\varepsilon<\varepsilon_0$, problem \eqref{eq:lattice}
admits a positive normalized mountain-pass solution $u_\varepsilon\in H^1_\mu(\V_\varepsilon^d)$
with Lagrange multiplier $\lambda_\varepsilon>0$ and $E_{\V_\varepsilon^d}(u_\varepsilon)=c_{\V_\varepsilon^d}(\mu)$.
Moreover, $u_\varepsilon$ can be chosen so that, for some $y_\varepsilon\in\V_\varepsilon^d$,
\[
 (\hat{\mathcal A} u_\varepsilon)(\cdot+y_\varepsilon)\rightarrow \varphi_\mu\quad\text{in }H^1(\R^d),\qquad
 \lambda_\varepsilon\rightarrow\omega_\mu\qquad\text{as }\varepsilon\rightarrow0 .
\]
\end{enumerate}
\end{theorem}
\end{samepage}

\begin{remark}
For $d\geq3$, taking $p=2^*$ and $\lambda=0$ in the first equation
of \eqref{eq:lattice}, we obtain the Sobolev critical Lane--Emden equation
\[
 -\Delta_\varepsilon u=|u|^{2^*-2}u\quad\text{on }\V_\varepsilon^d.
\]
He and Ji \cite[Remark~6.3]{HeJi} conjectured that this equation admits
higher-energy solutions exhibiting singular limit behavior.
As regards convergence to a single ground state on $\R^d$, we give
a negative answer to this conjecture. Indeed, regardless of the action
levels of the solutions, their piecewise-affine extensions cannot converge strongly in
$D^{1,2}(\R^d)$ to a single ground state after translations and critical
scalings for which the rescaled edge length tends to zero
(see Proposition~\ref{prop:lane-emden}).
\end{remark}

We now return to the prescribed-mass problem and, for $d\geq2$, extend
the results of Theorems~\ref{thm:critical-lattice} and~\ref{thm:lattice}
to the metric grid $\mathcal G_\varepsilon^d$.
As usual, $H^1(\mathcal G_\varepsilon^d)$ consists of continuous functions
whose restrictions to the edges have square-summable $H^1$ norms.
For $v\in H^1(\mathcal G_\varepsilon^d)$, write $\hat v=v|_{\V_\varepsilon^d}$
for its restriction to the vertices. The extension operator
$\mathcal A:H^1(\mathcal G_\varepsilon^d)\rightarrow H^1(\R^d)$ is given by
$\mathcal A v=\hat{\mathcal A}\hat v$.
For $X=\mathcal G_\varepsilon^d$, we define $M_X$, $E_X$ and $H^1_\mu(X)$ as
before, with
\[
 dm_{\mathcal G_\varepsilon^d}=\frac{\varepsilon^{d-1}}d\,ds,\qquad
 A_{\mathcal G_\varepsilon^d}(v)=\varepsilon^{d-1}\int_{\mathcal G_\varepsilon^d}|v'|^2\,ds.
\]
Then, by the Lagrange multiplier method, the critical points of
$E_{\mathcal G_\varepsilon^d}$ on $H^1_\mu(\mathcal G_\varepsilon^d)$ are precisely the
solutions of \eqref{eq:metric} for some $\lambda\in\R$.
For comparison with Dovetta \cite[Theorem~2.2]{Dovetta}, we point out
that the prescribed mass $\mu$ in \eqref{eq:metric} corresponds to the
mass $d\mu/\varepsilon^{d-1}$ in his notation and that $E_{\mathcal G_\varepsilon^d}$ is
$\varepsilon^{d-1}$ times the functional considered therein.

In the mass-critical case, we obtain an analogue of
Theorem~\ref{thm:critical-lattice} on $\mathcal G_\varepsilon^d$. In particular,
the existence result holds for the same range of masses. In proving the necessity of the condition on the masses, however,
we assume in addition that the sequence of masses is bounded. Moreover,
the constant $D_1$ in \eqref{eq:lattice-mass-omega} is replaced by
\[
 D_2=D_1-\frac1d\|\Delta Q_*\|_2^2=\frac{2(d-1)}{3d}D_1
 \qquad\text{(see \eqref{eq:grid-coefficient}).}
\]

\begin{theorem}\label{thm:critical-metric}
Let $d\ge2$ and $p=2+4/d$.
\begin{enumerate}
\item[\textup{(i)}] For every $\varepsilon>0$ and every $\mu\in(\mu_*-\delta_d,\mu_*)$,
with $\delta_d$ as in Theorem~\ref{thm:critical-lattice}\textup{(i)},
problem \eqref{eq:metric} admits two distinct positive solutions,
an energy ground state $g_\varepsilon$ at mass $\mu$ and
a normalized mountain-pass solution $v_\varepsilon$, with
\[
 E_{\mathcal G_\varepsilon^d}(g_\varepsilon)<0<E_{\mathcal G_\varepsilon^d}(v_\varepsilon).
\]
\end{enumerate}

In \textup{(ii)} and \textup{(iii)}, fix $\omega>0$ and let $(m_n)$ be a
sequence of positive masses. Suppose that the edge lengths $\varepsilon_n>0$
and the scaling parameters $\ell_n>0$ satisfy
$\varepsilon_n/\ell_n\rightarrow0$ as $n\rightarrow\infty$.
\begin{enumerate}
\item[\textup{(ii)}] Assume that $\sup_n m_n<\infty$ and let
$v_n\in H^1_{m_n}(\mathcal G_{\varepsilon_n}^d)$ be a positive
solution of \eqref{eq:metric} with $\varepsilon=\varepsilon_n$ and $\mu=m_n$.
If there exist $y_n\in\V_{\varepsilon_n}^d$ such that
\begin{equation}\label{eq:grid-limit-omega}
 \ell_n^{d/2}\bigl(\mathcal A v_n\bigr)(y_n+\ell_n\,\cdot)
 \rightarrow q_{\omega,0}\quad\text{in }H^1(\R^d)
 \quad\text{as }n\rightarrow\infty,
\end{equation}
then the masses satisfy
\begin{equation}\label{eq:grid-mass-omega}
 \frac{\mu_*-m_n}{(\varepsilon_n/\ell_n)^2}\rightarrow\frac{\omega D_2}{6}
 \qquad\text{as }n\rightarrow\infty .
\end{equation}
In particular, \eqref{eq:grid-limit-omega} cannot hold if $m_n\equiv\mu$ for some $\mu>0$.

\item[\textup{(iii)}] Conversely, if \eqref{eq:grid-mass-omega} holds,
then for all sufficiently large $n$ one can choose positive normalized
mountain-pass solutions $v_n\in H^1_{m_n}(\mathcal G_{\varepsilon_n}^d)$ of
\eqref{eq:metric} satisfying \eqref{eq:grid-limit-omega} with $y_n=0$.
The corresponding Lagrange multipliers satisfy
$\ell_n^2\lambda_n\rightarrow\omega$ as $n\rightarrow\infty$.
In contrast, every sequence of positive energy ground states $g_n$
on $\mathcal G_{\varepsilon_n}^d$ at masses $m_n$ satisfies
\[
 \ell_n\big\|\nabla \mathcal A g_n\big\|_2
 \rightarrow+\infty\qquad\text{as }n\rightarrow\infty .
\]
\end{enumerate}
\end{theorem}

For $2+4/d<p<2^*$, we define $\Gamma_{\mathcal G_\varepsilon^d}$ and
$c_{\mathcal G_\varepsilon^d}(\mu)$ by \eqref{eq:mp-path-class} with $X=\mathcal G_\varepsilon^d$.
In this case, we obtain the following analogue of Theorem~\ref{thm:lattice},
with the same power of $\varepsilon$ in the estimate for the mountain-pass level.

\begin{theorem}\label{thm:metric}
Let $d\geq2$, $2+4/d<p<2^*$ and $\mu>0$. For each $0<a\leq a_0(d,p,\mu)$,
the constants $C,\varepsilon_0>0$ in Theorem~\ref{thm:lattice} can be chosen so
that the following hold.
\begin{enumerate}
\item[\textup{(i)}] The mountain-pass level on $\mathcal G_\varepsilon^d$ satisfies
\[
 |c_{\mathcal G_\varepsilon^d}(\mu)-c_{\R^d}(\mu)|\le C \varepsilon^{\beta(d,p)}
 \qquad(0<\varepsilon<\varepsilon_0).
\]
\item[\textup{(ii)}] For every $0<\varepsilon<\varepsilon_0$, problem \eqref{eq:metric}
admits a positive normalized mountain-pass solution $v_\varepsilon\in H^1_\mu(\mathcal G_\varepsilon^d)$
with Lagrange multiplier $\lambda_\varepsilon>0$ and
$E_{\mathcal G_\varepsilon^d}(v_\varepsilon)=c_{\mathcal G_\varepsilon^d}(\mu)$.
Moreover, $v_\varepsilon$ can be chosen so that, for some $y_\varepsilon\in\V_\varepsilon^d$,
\[
 \bigl(\mathcal A v_\varepsilon\bigr)(\cdot+y_\varepsilon)\rightarrow \varphi_\mu\quad\text{in }H^1(\R^d),
 \qquad\lambda_\varepsilon\rightarrow\omega_\mu\qquad\text{as }\varepsilon\rightarrow0 .
\]
\end{enumerate}
\end{theorem}

To the best of our knowledge, the singular limit of normalized
mountain-pass solutions of \eqref{eq:lattice} and \eqref{eq:metric}
has not been studied for $2+4/d\leq p<2^*$.
In contrast to the mass-subcritical results of He and Ji
\cite[Theorem~1.3]{HeJi} and Dovetta \cite[Theorem~2.2]{Dovetta},
Theorems~\ref{thm:critical-lattice} and~\ref{thm:critical-metric} show that,
in the mass-critical case, neither \eqref{eq:lattice-limit-omega} nor
\eqref{eq:grid-limit-omega} can hold at any fixed mass, even at $\mu=\mu_*$.
However, if the mass varies according to \eqref{eq:lattice-mass-omega}
and \eqref{eq:grid-mass-omega}, respectively, such convergence holds
for suitably chosen positive normalized mountain-pass solutions, whereas
for positive energy ground states at the same masses, the $L^2$-norms of the
gradients of their rescaled extensions tend to infinity.
In the mass-supercritical case, Theorems~\ref{thm:lattice}\textup{(ii)}
and~\ref{thm:metric}\textup{(ii)} can be regarded as analogues of
\cite[Theorem~1.3]{HeJi} and \cite[Theorem~2.2]{Dovetta}, respectively,
for normalized mountain-pass solutions.
It is worth pointing out that, for $d\geq2$, the convergence in
Theorem~\ref{thm:lattice}\textup{(ii)} is in sharp contrast to the result
of He and Ji \cite[Theorem~1.4]{HeJi}, who proved that the $H^1(\R^d)$-norms
of the extensions of positive energy ground states at the same prescribed mass
tend to infinity as $\varepsilon\rightarrow0$.
Finally, the estimates for the mountain-pass levels in
Theorems~\ref{thm:lattice}\textup{(i)} and~\ref{thm:metric}\textup{(i)}
involve the same power of $\varepsilon$ as the estimate of He and Ji
\cite[Theorem~1.1\textup{(i)}]{HeJi} for the action ground-state level
at fixed frequency.

\subsection{Difficulties and ideas of the proofs}
Our study of \eqref{eq:lattice} focuses on the following three problems.
\begin{enumerate}
\item[\textup{(A)}] the existence of two distinct positive solutions
of the same mass and the conditions under which
\eqref{eq:lattice-limit-omega} can hold for $p=2+4/d$,
\item[\textup{(B)}] the rate of convergence of $c_{\V_\varepsilon^d}(\mu)$ to
$c_{\R^d}(\mu)$ as $\varepsilon\rightarrow0$ for $2+4/d<p<2^*$, and
\item[\textup{(C)}] the attainment of $c_{\V_\varepsilon^d}(\mu)$ for all
sufficiently small $\varepsilon>0$ in the same range of $p$ and the convergence
of the extensions of the corresponding solutions as $\varepsilon\rightarrow0$.
\end{enumerate}

With regard to (A), we first show that
$\inf_{u\in H^1_{\mu_*}(\V_\varepsilon^d)}E_{\V_\varepsilon^d}(u)<0$.
By continuity and a concentration--compactness argument
(see, for instance, \cite[Theorem~2.1]{Weinstein}), we then obtain
a positive energy ground state for every mass sufficiently close to $\mu_*$ from below.
However, since $\ell_n\|\nabla \hat{\mathcal A}g_n\|_2\rightarrow+\infty$
as $n\rightarrow\infty$ for the energy ground states $g_n$ in
Theorem~\ref{thm:critical-lattice}\textup{(iii)}, it is natural to ask
whether one can choose a second positive solution at each of these
masses so that \eqref{eq:lattice-limit-omega} holds.
To this end, we use a finite-dimensional reduction near the family of
translates and mass-preserving scalings of $Q_*$
(see, for instance, \cite[Section~2]{AmbrosettiBadiale}).
The key step is to show that the mountain-pass levels of the original
and reduced problems coincide, which yields a positive normalized
mountain-pass solution.

The main difficulty in proving Theorem~\ref{thm:critical-lattice} lies in
determining whether \eqref{eq:lattice-limit-omega} can hold for positive
solutions of fixed mass.
In the mass-subcritical case, He and Ji
\cite[Lemmas~2.7 and~4.2]{HeJi} used
the strict negativity of $\inf_{u\in H^1_\mu(\R^d)}E_{\R^d}(u)$
and the Gagliardo--Nirenberg inequality on $\V_\varepsilon^d$ to
bound
$A_{\V_\varepsilon^d}(g_\varepsilon)$ away from zero uniformly in $\varepsilon$ for
energy ground states $g_\varepsilon$ on $\V_\varepsilon^d$. Moreover, since $d(p-2)/2<2$,
 the same inequality gives a uniform upper bound. However, for $p=2+4/d$, we have
\[
 \inf_{u\in H^1_{\mu_*}(\R^d)}E_{\R^d}(u)=0,\qquad
 \frac{d(p-2)}2=2,
\]
so that their argument cannot be applied directly.
To overcome this difficulty, we apply the finite-dimensional reduction
to any sequence of positive solutions satisfying \eqref{eq:lattice-limit-omega}.
In this way, we obtain the second-order expansion of the mass in
\eqref{eq:lattice-mass-omega}, which rules out \eqref{eq:lattice-limit-omega}
at any fixed mass.
Conversely, under \eqref{eq:lattice-mass-omega}, we first determine
the limiting scale of the mountain-pass solutions constructed in the
proof of Theorem~\ref{thm:critical-lattice}\textup{(i)} and then obtain
\eqref{eq:lattice-limit-omega} by scaling these solutions to the
prescribed edge length.

Concerning (B), we start with the path $s\mapsto s^{d/2}\varphi_\mu(s\,\cdot)$,
along which $E_{\R^d}$ attains its maximum at $s=1$. We restrict these
functions to $\V_\varepsilon^d$ and multiply each restriction by a positive
constant so that its mass is $\mu$. By choosing suitable endpoints, we
then obtain a path in $\Gamma_{\V_\varepsilon^d}$ for all sufficiently small
$\varepsilon>0$ and hence an upper bound for $c_{\V_\varepsilon^d}(\mu)$.
The main difficulty here is to estimate $c_{\V_\varepsilon^d}(\mu)$ from below.
In the mass-subcritical case, He and Ji \cite[Theorem~1.3]{HeJi}
compared
\[
 \inf_{u\in H^1_\mu(\V_\varepsilon^d)}E_{\V_\varepsilon^d}(u)
 \quad\text{and}\quad
 \inf_{u\in H^1_\mu(\R^d)}E_{\R^d}(u).
\]
For $2+4/d<p<2^*$, however, the latter infimum is $-\infty$, so that
their argument cannot be applied directly to our problem.
In order to obtain the lower bound, we show that, for all sufficiently
small $\varepsilon>0$, the Nehari functional at frequency $\omega_\mu$ has opposite
signs at the endpoints of every path in $\Gamma_{\V_\varepsilon^d}$. Thus, each
such path intersects the associated Nehari manifold. Since the action
at frequency $\omega_\mu$ coincides with $E_{\V_\varepsilon^d}+\omega_\mu\mu/2$
on $H^1_\mu(\V_\varepsilon^d)$, the desired lower bound follows from the estimate
of He and Ji \cite[Theorem~1.1\textup{(i)}]{HeJi} for the action ground-state level.

As for (C), a natural approach on $\R^d$ is to seek normalized solutions
as critical points of $E_{\R^d}$ on the Pohozaev manifold
(see, for instance, Bartsch and Soave \cite[Section~4]{BartschSoave}
and the correction in \cite[Section~3]{BartschSoaveCorrection}).
Indeed, for $u\in H^1_\mu(\R^d)$, the Pohozaev constraint is given by
\[
 \left.\frac{d}{ds}E_{\R^d}(u_s)\right|_{s=1}=0,
 \qquad u_s(x)=s^{d/2}u(sx).
\]
However, if $u\in H^1_\mu(\V_\varepsilon^d)$, then $u_s$ is defined on
$\V_{\varepsilon/s}^d$, so that we cannot differentiate $E_{\V_\varepsilon^d}(u_s)$
with respect to $s$ at $s=1$ for fixed $\varepsilon>0$.
To overcome this difficulty, we construct a flow $\Phi_s$ on
$H^1_\mu(\V_\varepsilon^d)$ and replace the Pohozaev constraint by
\[
 \left.\frac{d}{ds}E_{\V_\varepsilon^d}(\Phi_su)\right|_{s=0}=0.
\]
A local minimization argument under this additional constraint yields
a critical point $u_\varepsilon$ of $E_{\V_\varepsilon^d}$ on $H^1_\mu(\V_\varepsilon^d)$ satisfying
$E_{\V_\varepsilon^d}(u_\varepsilon)\leq c_{\V_\varepsilon^d}(\mu)$.
For the reverse inequality, we modify the path constructed in (B) to
obtain a path in $\Gamma_{\V_\varepsilon^d}$ along which $E_{\V_\varepsilon^d}$ attains
its maximum at $u_\varepsilon$.
Moreover, the compactness argument used in the local minimization,
together with the sharp Gagliardo--Nirenberg inequality on $\R^d$, enables us to choose
$u_\varepsilon$ so that, up to translations,
$\hat{\mathcal A}u_\varepsilon\rightarrow\varphi_\mu$ in $H^1(\R^d)$
as $\varepsilon\rightarrow0$.

In extending the above results to $\mathcal G_\varepsilon^d$, we first observe
that, in the mass-critical case, the restriction of $q_{\omega,a}$ to
an edge parallel to $e_j$ need not satisfy the differential equation
in \eqref{eq:metric}, since $\partial_{jj}q_{\omega,a}$ need not
coincide with $\Delta q_{\omega,a}/d$. To approximate the equation
on each edge without changing the vertex values, we add a suitable
multiple of $z(\varepsilon-z)$ to the restriction of $q_{\omega,a}$, where
$z\in[0,\varepsilon]$ denotes the distance from one endpoint of the edge.
This accounts for the replacement of $D_1$ in \eqref{eq:lattice-mass-omega}
by $D_2$ in \eqref{eq:grid-mass-omega}.

Another difficulty arises from the fact that the vertex values alone
do not determine the derivatives along the edges. In order to apply
the arguments on $\V_\varepsilon^d$,
we need to estimate the difference between the derivative of a function
on each edge and that of its affine interpolation between the endpoints.
In the mass-critical case, we use the sharp Gagliardo--Nirenberg
inequality on $\R^d$ to obtain this estimate in the proof of
Theorem~\ref{thm:critical-metric}\textup{(i)}. To deduce \eqref{eq:grid-mass-omega}
from \eqref{eq:grid-limit-omega}, we sum the first equation in \eqref{eq:metric}
over the edges incident to each vertex and use the Kirchhoff condition.
In the mass-supercritical case, we use the
convergence of the action ground-state level proved by Dovetta
\cite[Theorem~2.1\textup{(i)}]{Dovetta} together with the sharp
Gagliardo--Nirenberg inequality on $\R^d$.

The rest of the paper is organized as follows. In
Section~\ref{sec:preliminaries}, we establish the restriction and
extension estimates and study energy ground states in the mass-critical case.
Sections~\ref{sec:critical} and~\ref{sec:levels} are devoted to the
proofs of Theorems~\ref{thm:critical-lattice} and~\ref{thm:lattice},
respectively. In Section~\ref{sec:metric}, we prove
Theorems~\ref{thm:critical-metric} and~\ref{thm:metric}. Finally, in
Appendix~\ref{app:lane-emden}, we study the singular limit of solutions
of the Sobolev critical Lane--Emden equation on $\Z_\varepsilon^d$.

Throughout the paper, we use the following conventions.
\begin{itemize}
\item Unless otherwise indicated, constants (including those in
$O(\cdot)$) depend only on $d,p,\mu$ and may vary from line to line.
Further dependencies are specified in the text or by subscripts.
\item Unless otherwise indicated, $o(1)$ and $o_k(1)$ tend to zero
as $\varepsilon\rightarrow0$ and as $k\rightarrow\infty$ with $\varepsilon$ fixed,
respectively.
\item For convergence in a normed space, $\rightarrow$ and
$\rightharpoonup$ denote strong and weak convergence, respectively.
\item For $X_\varepsilon=\V_\varepsilon^d$ or $\mathcal G_\varepsilon^d$, we denote the extension
operator from $H^1(X_\varepsilon)$ to $H^1(\R^d)$
by $\mathcal A_{X_\varepsilon}$, writing $\mathcal A_{\V_\varepsilon^d}=\hat{\mathcal A}_\varepsilon$
and $\mathcal A_{\mathcal G_\varepsilon^d}=\mathcal A_\varepsilon$. When the edge length is clear from the context, we omit the
subscript $\varepsilon$ on these two operators.
\end{itemize}

\section{Preliminaries}\label{sec:preliminaries}
In this section, we first recall the properties of $Q_*$ and $\varphi_\mu$ on $\R^d$
and then establish the restriction and extension estimates needed to compare
solutions on $\V_\varepsilon^d$ and $\mathcal G_\varepsilon^d$ with those on $\R^d$.
Finally, for $p=2+4/d$, we give a sufficient condition for the existence
of positive energy ground states $g_\varepsilon$ and establish uniform upper and lower
bounds for $\varepsilon\|\nabla\mathcal A_{X_\varepsilon}g_\varepsilon\|_2$.

Throughout this section, let $d\ge1$, $2+4/d\le p<2^*$ and $\mu>0$.
For $X=\V_\varepsilon^d$, $\mathcal G_\varepsilon^d$ or $\R^d$, let $m_X$ be the measure
introduced in Section~\ref{subsec:main-results}. We assume in addition
that $d\ge2$ whenever $X=\mathcal G_\varepsilon^d$.
For $2\le r<\infty$ and $u\in L^r(X,m_X)$, we write
\[
 B_{X,r}(u)=\int_X |u|^r\,dm_X=\|u\|_{L^r(X,m_X)}^r .
\]
In particular, $M_X=B_{X,2}$ and $E_X=A_X/2-B_{X,p}/p$.
On $\R^d$, denote the $L^r$ norm by $\|\cdot\|_r$ and the real $L^2$
inner product by $(\cdot,\cdot)_2$. On $X_\varepsilon=\V_\varepsilon^d$ or $\mathcal G_\varepsilon^d$, set
\[
 Y_\varepsilon=H^1(X_\varepsilon),\qquad M_\varepsilon=M_{X_\varepsilon},\quad A_\varepsilon=A_{X_\varepsilon},\quad
 B_\varepsilon=B_{X_\varepsilon,p},\quad E_\varepsilon=E_{X_\varepsilon}.
\]
Let $a_\varepsilon$ denote the symmetric bilinear form associated with $A_\varepsilon$.
The inner product on $L^2(X_\varepsilon,m_{X_\varepsilon})$ and the norm on $Y_\varepsilon$ are
given, respectively, by
\[
 (u,v)_\varepsilon=\int_{X_\varepsilon}uv\,dm_{X_\varepsilon},\qquad
 \|u\|_\varepsilon^2=(u,u)_\varepsilon+a_\varepsilon(u,u).
\]
We denote the dual of $Y_\varepsilon$ by $Y_\varepsilon'$ and set $u^-=\max\{-u,0\}$.

For $\omega>0$, let $J_{\omega,X}=E_X+\omega M_X/2$ be the action
functional on $H^1(X)$. We denote the associated Nehari manifold
and the action ground-state level by
\[
 \mathcal N_{\omega,X}=\{u\in H^1(X)\setminus\{0\}:J_{\omega,X}'(u)[u]=0\},
 \qquad
 \mathcal J_X(\omega)=\inf_{u\in\mathcal N_{\omega,X}}J_{\omega,X}(u),
\]
respectively, and write $J_{\omega,\varepsilon}=J_{\omega,X_\varepsilon}$ and
$\mathcal J_\varepsilon(\omega)=\mathcal J_{X_\varepsilon}(\omega)$.

\subsection{Ground states and scaling on \texorpdfstring{$\R^d$}{R\textasciicircum d}}

In this subsection, we first recall the sharp Gagliardo--Nirenberg
inequality on $\R^d$ at $p=2+4/d$. For $2+4/d<p<2^*$, we then relate
the maximum of $E_{\R^d}$ along the mass-preserving scalings of $\varphi_\mu$
to the action ground-state level at frequency $\omega_\mu$.

For $p=2+4/d$, set $T=\|\nabla Q_*\|_2^2$. Since $Q_*$ is a
constrained critical point of $E_{\R^d}$ and
$\|t^{d/2}Q_*(t\,\cdot)\|_2^2=\mu_*$ for all $t>0$, we have
\[
 0=\left.\frac{d}{dt}E_{\R^d}(t^{d/2}Q_*(t\,\cdot))\right|_{t=1}
 =T-\frac2p\|Q_*\|_p^p .
\]
Testing $-\Delta Q_*+Q_*=Q_*^{p-1}$ with $Q_*$, we obtain
\[
 \|Q_*\|_p^p=pT/2=T+\mu_*,\qquad T=d\mu_*/2 .
\]
Since $Q_*$ attains the best constant in the Gagliardo--Nirenberg
inequality on $\R^d$, it follows that
\begin{equation}\label{eq:critical-sharp}
 \|f\|_p^p\le\frac p2
 \left(\frac{\|f\|_2^2}{\mu_*}\right)^{2/d}\|\nabla f\|_2^2
 \qquad(f\in H^1(\R^d)),
\end{equation}
with equality for $Q_*$ and its translates, scalings and scalar
multiples (see \cite[Theorems~1.1 and~1.2]{Frank}).

We next consider the mass-supercritical case $2+4/d<p<2^*$.
Throughout the remainder of this subsection, let $\alpha=d(p-2)/2$,
so that $2<\alpha<p$, and write
\[
 \varphi_{\mu,t}(x)=t^{d/2}\varphi_\mu(tx)\quad(t>0),\qquad \omega=\omega_\mu,\qquad
 A_*=\|\nabla \varphi_\mu\|_2^2,\qquad B_*=\|\varphi_\mu\|_p^p.
\]
Since $\varphi_\mu$ attains the best constant in the Gagliardo--Nirenberg
inequality on $\R^d$ (see \cite[Theorems~1.1 and~1.2]{Frank}), we have
\begin{equation}\label{eq:sharp-gn}
 \frac{\|f\|_p^p}{B_*}
 \leq \left(\frac{\|f\|_2^2}{\mu}\right)^{(p-\alpha)/2}
       \left(\frac{\|\nabla f\|_2^2}{A_*}\right)^{\alpha/2},
 \qquad f\in H^1(\R^d).
\end{equation}
The nonzero real functions attaining equality are exactly
$f(x)=b\varphi_\mu(t(x-y))$, where $b\neq0$, $t>0$ and $y\in\R^d$.

Since $\varphi_\mu(x)=\omega^{1/(p-2)}P(\sqrt\omega\,x)$, it follows from
\cite[Section~5.6 and Appendix~A]{Frank} that
\begin{equation}\label{eq:ground-state-decay}
 |\partial^\beta \varphi_\mu(x)|\leq Ce^{-b|x|}
 \qquad (x\in\R^d,\ |\beta|\leq3),
\end{equation}
where $C,b>0$ depend only on $d,p,\mu$ and $\beta$ is a multi-index.
Differentiating $\varphi_{\mu,t}(x)=t^{d/2}\varphi_\mu(tx)$, we obtain, for every compact
interval $K\subset(0,\infty)$ and $m=0,1,2$,
\begin{equation}\label{eq:profile-decay}
 \sup_{t\in K}\big(|\partial_t^m \varphi_{\mu,t}(x)|+|\nabla\partial_t^m \varphi_{\mu,t}(x)|\big)
 \leq C_K(1+|x|^2)e^{-b(\min K)|x|}
 \leq C_K' e^{-b_K|x|},
\end{equation}
where $b_K=b\min K/2$ and the constants $C_K,C_K'$ depend only on
$d,p,\mu$ and $K$.

To compare the mountain-pass level at mass $\mu$ with the action
ground-state level at frequency $\omega$, set, for $f\in H^1(\R^d)$,
\[
 N_\omega(f)=J_{\omega,\R^d}'(f)[f]
            =\|\nabla f\|_2^2+\omega\|f\|_2^2-\|f\|_p^p .
\]
The following lemma shows that $\varphi_\mu$ maximizes $E_{\R^d}$ along
the path $t\mapsto\varphi_{\mu,t}$ and minimizes $J_{\omega,\R^d}$ on
$\mathcal N_{\omega,\R^d}$.

\begin{lemma}\label{lem:euclidean}
Let $\varphi_\mu$ be the unique positive radial solution of
\eqref{eq:euclidean-equation} and set $\omega=\omega_\mu$.
\begin{enumerate}
\item[\textup{(i)}] $B_*=A_*+\omega\mu=pA_*/\alpha$. For $t>0$,
\begin{equation}\label{eq:dilation-energy}
 e(t):=E_{\R^d}(\varphi_{\mu,t})
 =A_*\left(\frac{t^2}{2}-\frac{t^\alpha}{\alpha}\right).
\end{equation}
The function $e$ attains its unique maximum at $t=1$, with $e(1)>0$ and
$e''(1)=(2-\alpha)A_*<0$.
\item[\textup{(ii)}] At frequency $\omega=\omega_\mu$,
\[
 \mathcal J_{\R^d}(\omega)=J_{\omega,\R^d}(\varphi_\mu)
 =E_{\R^d}(\varphi_\mu)+\frac{\omega\mu}{2}.
\]
\end{enumerate}
\end{lemma}

\begin{proof}
To prove \textup{(i)}, we test \eqref{eq:euclidean-equation} with
$\varphi_\mu$ and obtain $B_*=A_*+\omega\mu$. By the change of variables
$y=tx$ in the integrals defining $M_{\R^d}$ and $E_{\R^d}$, we have
\[
 M_{\R^d}(\varphi_{\mu,t})=\mu,\qquad E_{\R^d}(\varphi_{\mu,t})=\tfrac12t^2A_*-\tfrac1p t^\alpha B_* .
\]
By \eqref{eq:profile-decay}, the curve $t\mapsto \varphi_{\mu,t}$ is differentiable
in $H^1(\R^d)$, and \eqref{eq:euclidean-equation} gives
\[
 A_*-\frac{\alpha}{p}B_*=e'(1)
 =-\frac{\omega}{2}\left.\frac{d}{dt}\|\varphi_{\mu,t}\|_2^2\right|_{t=1}=0 .
\]
Substituting $B_*=pA_*/\alpha$ into $E_{\R^d}(\varphi_{\mu,t})$, we obtain
\eqref{eq:dilation-energy}, from which it follows that
\[
 e'(t)=A_*t(1-t^{\alpha-2}),\qquad
 e(1)=\left(\tfrac12-\tfrac1\alpha\right)A_*>0,\qquad
 e''(1)=(2-\alpha)A_*<0 .
\]
Since $\alpha>2$, $e$ is increasing on $(0,1)$ and decreasing on $(1,\infty)$.

By \cite[Section~1, after (1.2)]{HeJi}, $\varphi_\mu$ is an action
ground state on $\R^d$ at frequency $\omega_\mu$.
Since $\|\varphi_\mu\|_2^2=\mu$, we have
$J_{\omega_\mu,\R^d}(\varphi_\mu)=E_{\R^d}(\varphi_\mu)+\omega_\mu\mu/2$, which proves \textup{(ii)}.
This completes the proof.
\end{proof}

\subsection{Restriction and extension estimates}\label{subsec:restriction-extension}
In this subsection, we first compare $A_{X_\varepsilon}(u)$ with
$\|\nabla\mathcal A_{X_\varepsilon}u\|_2^2$ and then establish an $L^2$
estimate to compare $B_{X_\varepsilon,r}(u)$ with $\|\mathcal A_{X_\varepsilon}u\|_r^r$
in the next subsection. For $k\in\V_\varepsilon^d$ and $1\leq j\leq d$, set
\[
 C_{\varepsilon,k}=k+[0,\varepsilon)^d,\qquad \e_{k,j}=[k,k+\varepsilon e_j].
\]
The cubes $C_{\varepsilon,k}$ partition $\R^d$, and summing over $(k,j)$ counts
each edge of $\mathcal G_\varepsilon^d$ once. We use $s$ for arclength and
parametrize $\e_{k,j}$ by $k+\tau \varepsilon e_j$, $0\leq\tau\leq1$, so that
$ds=\varepsilon\,d\tau$.

For $f\in C(\R^d)$, set $R_\varepsilon f=f|_{X_\varepsilon}$. To describe the extension
operator
$\hat{\mathcal A}_\varepsilon$ on $\overline{C_{\varepsilon,k}}$, fix a permutation $\pi$ of
$\{1,\ldots,d\}$ and set $x_0=k$, $x_i=x_{i-1}+\varepsilon e_{\pi(i)}$
for $1\le i\le d$. The $d!$ sets
\[
 T_{k,\pi}=\left\{\sum_{i=0}^d\theta_i x_i:
       \theta_i\ge0,\ \sum_{i=0}^d\theta_i=1\right\}
\]
are simplices with pairwise disjoint interiors, and their union is
$\overline{C_{\varepsilon,k}}$.
For $f:\V_\varepsilon^d\rightarrow\R$, we set
$(\hat{\mathcal A}_\varepsilon f)(\sum_i\theta_i x_i)=\sum_i\theta_i f(x_i)$ on $T_{k,\pi}$.
When $d\geq2$, we define the affine extension $\tilde f$ of $f$ to the edges of $\mathcal G_\varepsilon^d$ by
\[
 \tilde f(k+\tau\varepsilon e_j)=(1-\tau)f(k)+\tau f(k+\varepsilon e_j),
 \qquad 0\leq\tau\leq1 .
\]
For $u\in C(\mathcal G_\varepsilon^d)$, set $\hat u=u|_{\V_\varepsilon^d}$ and
$\mathcal A_\varepsilon u=\hat{\mathcal A}_\varepsilon\hat u$. Then
$(\mathcal A_\varepsilon u)|_{\mathcal G_\varepsilon^d}=\widetilde{\hat u}$ and
$\mathcal A_\varepsilon\tilde f=\hat{\mathcal A}_\varepsilon f$.
Moreover, by \cite[Lemma~2.3]{HeJi}, $\hat u\in H^1(\V_\varepsilon^d)$
whenever $u\in H^1(\mathcal G_\varepsilon^d)$.
For translations, we write $T_yu=u(\cdot-y)$,
with $y\in\R^d$ on $\R^d$ and $y\in \V_\varepsilon^d$ for $X_\varepsilon=\V_\varepsilon^d$ or $\mathcal G_\varepsilon^d$. Since
translation by $y\in \V_\varepsilon^d$ sends $T_{k,\pi}$ to $T_{k+y,\pi}$ and $\e_{k,j}$ to $\e_{k+y,j}$, we have
$\mathcal A_{X_\varepsilon}(T_yu)=T_y(\mathcal A_{X_\varepsilon} u)$ and $E_{X_\varepsilon}(T_yu)=E_{X_\varepsilon}(u)$.

To recover convergence on the edges from convergence of the piecewise-affine
extensions in Section~\ref{sec:metric}, we need the precise value of
$A_{\mathcal G_\varepsilon^d}(u)-\|\nabla \mathcal A_\varepsilon u\|_2^2$.

\begin{lemma}\label{lem:kinetic}
For every $\varepsilon>0$, the following identities hold.
\begin{enumerate}
\item[\textup{(i)}] Every $u\in H^1(\V_\varepsilon^d)$ satisfies
\[
 \|\nabla \hat{\mathcal A}_\varepsilon u\|_2^2=A_{\V_\varepsilon^d}(u).
\]
\item[\textup{(ii)}] Every $u\in H^1(\mathcal G_\varepsilon^d)$ satisfies
\begin{equation}\label{eq:edge-defect}
 A_{\mathcal G_\varepsilon^d}(u)
 =\|\nabla \mathcal A_\varepsilon u\|_2^2+
 \varepsilon^{d-1}\int_{\mathcal G_\varepsilon^d}|(u-\widetilde{\hat u})'|^2\,ds .
\end{equation}
\end{enumerate}
\end{lemma}

\begin{proof}
To prove \textup{(i)}, we integrate $|\nabla \hat{\mathcal A}_\varepsilon u|^2$ over each
simplex $T_{k,\pi}$ as in the proof of \cite[Lemma~4.4, (39)]{Dovetta}.

Since $\hat{\mathcal A}_\varepsilon u$ is affine on $T_{k,\pi}$,
\begin{equation}\label{eq:simplex-difference}
 \partial_{\pi(i)} \hat{\mathcal A}_\varepsilon u=\frac{u(x_i)-u(x_{i-1})}{\varepsilon}
 \qquad(1\le i\le d).
\end{equation}
For fixed $\pi$ and $i$, the map $k\mapsto x_{i-1}$ is a translation of
$\V_\varepsilon^d$. Thus, summing over $k$ and using $|T_{k,\pi}|=\varepsilon^d/d!$, we obtain
\[
 \sum_{k\in\V_\varepsilon^d}\int_{T_{k,\pi}}|\nabla \hat{\mathcal A}_\varepsilon u|^2\,dx
 =\frac{\varepsilon^{d-2}}{d!}\sum_{j=1}^d\sum_{k\in\V_\varepsilon^d}|u(k+\varepsilon e_j)-u(k)|^2
 =\frac{A_{\V_\varepsilon^d}(u)}{d!},
\]
which gives \textup{(i)} upon summing over all permutations $\pi$.

For $u\in H^1(\mathcal G_\varepsilon^d)$, by \textup{(i)} and
\cite[(2.3) and Lemma~2.3]{HeJi}, we have
\[
 \|\nabla \mathcal A_\varepsilon u\|_2^2=A_{\V_\varepsilon^d}(\hat u)
 =\varepsilon^{d-1}\int_{\mathcal G_\varepsilon^d}|(\widetilde{\hat u})'|^2\,ds .
\]
On each edge $\e=[x,y]$ oriented from $x$ to $y$, we have
\[
 \int_\e(\widetilde{\hat u})'(u-\widetilde{\hat u})'\,ds
 =\frac{u(y)-u(x)}\varepsilon\big[(u-\widetilde{\hat u})(y)-(u-\widetilde{\hat u})(x)\big]=0.
\]
Expanding $|u'|^2=|(\widetilde{\hat u})'+(u-\widetilde{\hat u})'|^2$ and summing over
$\e$ gives \eqref{eq:edge-defect}. This completes the proof.
\end{proof}

To estimate $\mathcal A_{X_\varepsilon} R_\varepsilon f-f$ for $f\in C^1(\R^d)$, let
$x=\sum_{i=0}^d\theta_i x_i$ be in the interior of $T_{k,\pi}$.
By \eqref{eq:simplex-difference},
\[
 \mathcal A_{X_\varepsilon} R_\varepsilon f(x)=\sum_{i=0}^d\theta_i f(x_i),\qquad
 \partial_{\pi(i)} \mathcal A_{X_\varepsilon} R_\varepsilon f(x)
 =\int_0^1\partial_{\pi(i)} f(x_{i-1}+\tau \varepsilon e_{\pi(i)})\,d\tau .
\]
Since $\theta_i\ge0$ and $\sum_i\theta_i=1$, for $|\alpha|\le1$ we obtain
\begin{equation}\label{eq:affine-approximation}
 |\partial^\alpha(\mathcal A_{X_\varepsilon} R_\varepsilon f-f)(x)|
 \le\sup_{|z-x|\le\sqrt d\,\varepsilon}|\partial^\alpha f(z)-\partial^\alpha f(x)|.
\end{equation}

In order to compare $B_{X_\varepsilon,r}(u)$ with $\|\mathcal A_{X_\varepsilon} u\|_r^r$, we first
write both quantities as integrals over the same space. For this
purpose, let
\[
 \Omega=\R^d\times\{1,\ldots,d\}\times(0,1),
\]
where $j$ specifies the direction of the edge and $\tau$ determines
the point $k+\tau \varepsilon e_j$ on $\e_{k,j}$. We equip $\Omega$ with Lebesgue
measure in $x$ and $\tau$ and assign weight $1/d$ to each $j$.
We identify each function $f$ on $\R^d$ with the function
$(x,j,\tau)\mapsto f(x)$ on $\Omega$. For $x\in C_{\varepsilon,k}$, let
$P_\varepsilon u(x)=u(k)$ and set
\[
 U_\varepsilon u(x,j,\tau)=
 \begin{cases}
 u(k), & X_\varepsilon=\V_\varepsilon^d,\\
 u(k+\tau \varepsilon e_j), & X_\varepsilon=\mathcal G_\varepsilon^d .
 \end{cases}
\]
Since $|C_{\varepsilon,k}|=\varepsilon^d$ and $ds=\varepsilon\,d\tau$ on $\e_{k,j}$, we have
\begin{equation}\label{eq:power-product}
 \|U_\varepsilon u\|_{L^r(\Omega)}^r=
 \begin{cases}
 \varepsilon^d\sum_k |u(k)|^r, & X_\varepsilon=\V_\varepsilon^d,\\[3pt]
 \tfrac{\varepsilon^{d-1}}d\sum_{k,j}\int_{\e_{k,j}} |u|^r\,ds,
     & X_\varepsilon=\mathcal G_\varepsilon^d
 \end{cases}
 =B_{X_\varepsilon,r}(u).
\end{equation}

We next estimate $\|U_\varepsilon u-\mathcal A_{X_\varepsilon} u\|_{L^2(\Omega)}$ in terms of $A_{X_\varepsilon}(u)$.

\begin{lemma}\label{lem:l2-extension}
Every $u\in H^1(X_\varepsilon)$ satisfies
\begin{equation}\label{eq:extension-l2}
 \|U_\varepsilon u-\mathcal A_{X_\varepsilon} u\|_{L^2(\Omega)}\leq C \varepsilon A_{X_\varepsilon}(u)^{1/2},
\end{equation}
where $C=\sqrt d$ on $\V_\varepsilon^d$ and $C=\sqrt d+d^{-1/2}$ on
$\mathcal G_\varepsilon^d$. In both cases,
$\|\mathcal A_{X_\varepsilon} u\|_{H^1(\R^d)}\le(1+\sqrt d+d^{-1/2})\|u\|_\varepsilon$ for $0<\varepsilon\le1$.
\end{lemma}

\begin{proof}
For $x\in T_{k,\pi}^{\circ}$, the definition of $\mathcal A_{X_\varepsilon} u$ on $T_{k,\pi}$
gives $\nabla \mathcal A_{X_\varepsilon} u(k+t(x-k))=\nabla \mathcal A_{X_\varepsilon} u(x)$ for $0<t\le1$.
Integrating along the segment from $k$ to $x$, we obtain
\[
 |\mathcal A_{X_\varepsilon} u(x)-P_\varepsilon u(x)|
 =|\nabla \mathcal A_{X_\varepsilon} u(x)\cdot(x-k)|\leq\sqrt d\,\varepsilon|\nabla \mathcal A_{X_\varepsilon} u(x)|.
\]
On $\V_\varepsilon^d$ we have $U_\varepsilon u=P_\varepsilon u$, while on $\mathcal G_\varepsilon^d$ the fundamental
theorem of calculus and the Cauchy--Schwarz inequality on $\e_{k,j}$ give
\[
 \begin{aligned}
 \|U_\varepsilon u-P_\varepsilon u\|_{L^2(\Omega)}^2
 &=\frac{\varepsilon^d}{d}\sum_{k,j}\int_0^1|u(k+\tau \varepsilon e_j)-u(k)|^2\,d\tau\\
 &\leq\frac{\varepsilon^{d+1}}{d}\sum_{k,j}\int_{\e_{k,j}}|u'|^2\,ds
 =\frac{\varepsilon^2}{d}A_{\mathcal G_\varepsilon^d}(u).
 \end{aligned}
\]
Hence, by the triangle inequality and Lemma~\ref{lem:kinetic},
\[
 \begin{aligned}
 \|U_\varepsilon u-\mathcal A_{X_\varepsilon} u\|_{L^2(\Omega)}
 &\le \|U_\varepsilon u-P_\varepsilon u\|_{L^2(\Omega)}+\sqrt d\,\varepsilon\|\nabla \mathcal A_{X_\varepsilon} u\|_2\\
 &\le \varepsilon A_{X_\varepsilon}(u)^{1/2}
 \begin{cases}
 \sqrt d,& X_\varepsilon=\V_\varepsilon^d,\\
 \sqrt d+d^{-1/2},& X_\varepsilon=\mathcal G_\varepsilon^d .
 \end{cases}
 \end{aligned}
\]
Since $\|U_\varepsilon u\|_{L^2(\Omega)}^2=M_{X_\varepsilon}(u)$ by \eqref{eq:power-product}
and $\|\nabla \mathcal A_{X_\varepsilon} u\|_2^2\le A_{X_\varepsilon}(u)$ by Lemma~\ref{lem:kinetic},
for $0<\varepsilon\le1$ we obtain
\[
 \|\mathcal A_{X_\varepsilon} u\|_{H^1(\R^d)}\le\|u\|_\varepsilon+\|\mathcal A_{X_\varepsilon} u-U_\varepsilon u\|_{L^2(\Omega)}
 \le(1+\sqrt d+d^{-1/2})\|u\|_\varepsilon.
\]
This completes the proof.
\end{proof}

To estimate $\|u\|_\varepsilon$ in terms of its piecewise-affine extension, we first
obtain from \eqref{eq:power-product} and \eqref{eq:extension-l2} that
\[
 M_\varepsilon(u)^{1/2}\le\|\mathcal A_{X_\varepsilon} u\|_2+C_d\varepsilon A_\varepsilon(u)^{1/2}.
\]
Applying the triangle inequality in $\R^2$ and using
Lemma~\ref{lem:kinetic}, we obtain
\begin{equation}\label{eq:reverse-extension}
 \begin{aligned}
 \|u\|_\varepsilon
 &\le (1+C_d\varepsilon)\big(\|\mathcal A_{X_\varepsilon} u\|_2^2+A_\varepsilon(u)\big)^{1/2}\\
 &=(1+C_d\varepsilon)
 \begin{cases}
 \|\hat{\mathcal A}_\varepsilon u\|_{H^1(\R^d)},& X_\varepsilon=\V_\varepsilon^d,\\
 \big(\|\mathcal A_\varepsilon u\|_{H^1(\R^d)}^2+A_\varepsilon(u-\widetilde{\hat u})\big)^{1/2},
     & X_\varepsilon=\mathcal G_\varepsilon^d .
 \end{cases}
 \end{aligned}
\end{equation}
In particular, for $u_\varepsilon\in H^1(\mathcal G_\varepsilon^d)$ with
$\mathcal A_\varepsilon u_\varepsilon\rightarrow0$ in $H^1(\R^d)$ as $\varepsilon\rightarrow0$,
\eqref{eq:edge-defect} and \eqref{eq:reverse-extension} give
\[
 \|u_\varepsilon\|_\varepsilon\rightarrow0
 \quad\Longleftrightarrow\quad A_\varepsilon(u_\varepsilon-\widetilde{\hat u_\varepsilon})\rightarrow0
 \qquad\text{as }\varepsilon\rightarrow0 .
\]

\subsection{Gagliardo--Nirenberg inequalities and comparison estimates}
In this subsection, we first establish a Gagliardo--Nirenberg inequality
on $X_\varepsilon$ with a constant independent of $\varepsilon$, and then use it together
with \eqref{eq:extension-l2} to compare $B_{X_\varepsilon,r}(u)$ with $\|\mathcal A_{X_\varepsilon} u\|_r^r$
on bounded subsets of $Y_\varepsilon$.

\begin{lemma}
Let $2<r<\infty$ if $d=1,2$ and $2<r\leq 2^*$ if $d\geq3$, and set
$\alpha_r=d(r-2)/2$. There exists $C_{d,r}>0$ such
that, for every $\varepsilon>0$ and every $u\in H^1(X_\varepsilon)$,
\begin{equation}\label{eq:graph-gn}
 B_{X_\varepsilon,r}(u)
 \leq C_{d,r} M_{X_\varepsilon}(u)^{(r-\alpha_r)/2} A_{X_\varepsilon}(u)^{\alpha_r/2}.
\end{equation}
\end{lemma}

\begin{proof}
For $\varepsilon=1$, \eqref{eq:graph-gn} on $\V_1^d$ follows from
\cite[(2.7)]{HeJi} for $2<r<2^*$ and, if $d\ge3$, from
\cite[(2.10)]{HeJi} and the density of finitely supported functions
in $H^1(\V_1^d)$ for $r=2^*$. On $\mathcal G_1^d$, it follows from
\cite[(16)]{Dovetta} since $dm_{\mathcal G_1^d}=ds/d$.
For $\varepsilon>0$, setting $w(y)=u(\varepsilon y)$ on $X_1$, we have
\[
 B_{X_1,r}(w)=\varepsilon^{-d}B_{X_\varepsilon,r}(u),\qquad
 M_{X_1}(w)=\varepsilon^{-d}M_{X_\varepsilon}(u),\qquad
 A_{X_1}(w)=\varepsilon^{2-d}A_{X_\varepsilon}(u).
\]
Since $d(r-\alpha_r)+(d-2)\alpha_r=2d$, by \eqref{eq:graph-gn} on $X_1$
we obtain
\[
 B_{X_\varepsilon,r}(u)=\varepsilon^dB_{X_1,r}(w)
 \le C_{d,r}M_{X_\varepsilon}(u)^{(r-\alpha_r)/2}A_{X_\varepsilon}(u)^{\alpha_r/2}.
\]
This completes the proof.
\end{proof}

For the local minimization arguments in
Sections~\ref{sec:critical}--\ref{sec:metric}, we shall also need
an estimate for $E_\varepsilon''(u)-E_\varepsilon''(v)$ which is uniform in $\varepsilon$.
For this purpose, fix $L>0$, set $\theta=\min\{1,p-2\}$ and let
$u,v\in Y_\varepsilon$ satisfy $\|u\|_\varepsilon,\|v\|_\varepsilon\le L$. Since
\[
 \big||a|^{p-2}-|b|^{p-2}\big|
 \le C_p(|a|+|b|)^{p-2-\theta}|a-b|^\theta\qquad(a,b\in\R),
\]
by H\"older's inequality on $X_\varepsilon$ and \eqref{eq:graph-gn}, we obtain
\begin{equation}\label{eq:hessian-continuity}
 \begin{aligned}
 \|E_\varepsilon''(u)-E_\varepsilon''(v)\|_{\mathcal L(Y_\varepsilon,Y_\varepsilon')}
 &\le (p-1)\sup_{\|f\|_\varepsilon,\|g\|_\varepsilon\le1}
       \int_{X_\varepsilon}\big||u|^{p-2}-|v|^{p-2}\big||fg|\,dm_{X_\varepsilon}\\
 &\le C_{d,p} L^{p-2-\theta}\|u-v\|_\varepsilon^\theta .
 \end{aligned}
\end{equation}

We next estimate $\big|B_{X_\varepsilon,r}(u)-\|\mathcal A_{X_\varepsilon} u\|_r^r\big|$.
To this end, we combine \eqref{eq:extension-l2} with the
Gagliardo--Nirenberg inequality \eqref{eq:graph-gn}.

\begin{lemma}\label{lem:power-comparison}
Let $2\leq r<2^*$ and take $\beta(d,r)$ as in
Section~\ref{subsec:main-results}. For $X_\varepsilon=\V_\varepsilon^d$ or $\mathcal G_\varepsilon^d$,
$0<\varepsilon\leq1$ and $L>0$,
\[
 \sup_{\|u\|_\varepsilon\leq L}\big|B_{X_\varepsilon,r}(u)-\|\mathcal A_{X_\varepsilon} u\|_r^r\big|
 \leq C_{d,r}L^r \varepsilon^{\beta(d,r)} .
\]
\end{lemma}

\begin{proof}
Let $u\in Y_\varepsilon$ with $\|u\|_\varepsilon\leq L$ and set $F=U_\varepsilon u$, $G=\mathcal A_{X_\varepsilon} u$ on
$\Omega$. For $d=1,2$ take $s=2(r-1)$, and for $d\geq3$ take $s=2^*$.
By \eqref{eq:power-product}, \eqref{eq:graph-gn},
Lemma~\ref{lem:l2-extension} and the Sobolev embedding on $\R^d$, we have
\[
 \|F-G\|_{L^2(\Omega)}\leq C_d \varepsilon L,\qquad
 \|F\|_{L^t(\Omega)}+\|G\|_{L^t(\Omega)}\leq C_{d,r}L
 \quad(2\leq t\leq s).
\]
If $2(r-1)\leq s$, then $\beta(d,r)=1$ and we take $q=2$.
Otherwise $d\geq3$, and we take
$1/q=1-(r-1)/s$, so that $2<q<s$ and
\[
 \frac1q=\frac{\beta(d,r)}2+\frac{1-\beta(d,r)}s,\qquad
 \beta(d,r)=d-\frac{d-2}{2}r .
\]
Thus in both cases $2\leq(r-1)q/(q-1)\leq s$ and, by interpolation,
$\|F-G\|_{L^q(\Omega)}\leq C_{d,r}L\varepsilon^{\beta(d,r)}$.
By H\"older's inequality on $\Omega$ and \eqref{eq:power-product}, we obtain
\[
 \begin{aligned}
 \big|B_{X_\varepsilon,r}(u)-\|\mathcal A_{X_\varepsilon} u\|_r^r\big|
 &\leq r\int_\Omega (|F|+|G|)^{r-1}|F-G|\\
 &\leq C_{d,r}L^{r-1}\|F-G\|_{L^q(\Omega)}
 \leq C_{d,r}L^r \varepsilon^{\beta(d,r)} .
 \end{aligned}
\]
This completes the proof.
\end{proof}

\subsection{Scaling and restriction to the graphs}
In this subsection, we first show that, at $p=2+4/d$, scaling
transfers solutions of a given mass from $X_\varepsilon$ to $X_{\varepsilon/\ell}$
for every $\ell>0$. For $2+4/d<p<2^*$, we instead keep $\varepsilon$ fixed
and use the restrictions of $\varphi_{\mu,t}$ to construct a path in $H^1_\mu(X_\varepsilon)$.

For $u\in H^1_\mu(X_\varepsilon)$, $\ell>0$ and $y\in\V_\varepsilon^d$, set
\[
 v(x)=\ell^{d/2}u(y+\ell x),\qquad x\in X_{\varepsilon/\ell}.
\]
Then, by a change of variables in the sums on $\V_\varepsilon^d$ or the integrals
on $\mathcal G_\varepsilon^d$, we obtain
\begin{equation}\label{eq:mesh-scaling}
 M_{\varepsilon/\ell}(v)=M_\varepsilon(u),\qquad A_{\varepsilon/\ell}(v)=\ell^2A_\varepsilon(u),\qquad
 B_{\varepsilon/\ell}(v)=\ell^{d(p-2)/2}B_\varepsilon(u).
\end{equation}
The map $u\mapsto v$ is a homeomorphism from $H^1_\mu(X_\varepsilon)$ onto
$H^1_\mu(X_{\varepsilon/\ell})$.
When $p=2+4/d$, we also have $E_{\varepsilon/\ell}(v)=\ell^2E_\varepsilon(u)$, and if $u$
solves \eqref{eq:lattice} or \eqref{eq:metric} with multiplier $\lambda$, testing with
$\psi(y+\ell x)=\ell^{-d/2}\varphi(x)$ gives
\begin{equation}\label{eq:rescaled-equation}
 a_{\varepsilon/\ell}(v,\varphi)+\ell^2\lambda(v,\varphi)_{\varepsilon/\ell}
 =\int_{X_{\varepsilon/\ell}}|v|^{p-2}v\varphi\,dm_{X_{\varepsilon/\ell}}
 \qquad(\varphi\in Y_{\varepsilon/\ell}).
\end{equation}
To express $\mathcal A_{X_{\varepsilon/\ell}}v$ in terms of $\mathcal A_{X_\varepsilon} u$, fix $k\in\V_{\varepsilon/\ell}^d$
and a permutation $\pi$ of $\{1,\ldots,d\}$ and set, for $0\le i\le d$,
\[
 x_i=k+\frac \varepsilon\ell\sum_{j=1}^i e_{\pi(j)},\qquad
 y+\ell x_i=y+\ell k+\varepsilon\sum_{j=1}^i e_{\pi(j)}.
\]
Since $\mathcal A_{X_\varepsilon} u$ is affine on the simplex with vertices $y+\ell x_i$,
for $x=\sum_i\theta_i x_i$, $\theta_i\ge0$ and $\sum_i\theta_i=1$, we have
\begin{equation}\label{eq:rescaled-extension}
 \mathcal A_{X_{\varepsilon/\ell}}v(x)=\sum_i\theta_i v(x_i)
 =\ell^{d/2}\sum_i\theta_i u(y+\ell x_i)
 =\ell^{d/2}(\mathcal A_{X_\varepsilon} u)(y+\ell x).
\end{equation}

For $2+4/d<p<2^*$, the restriction $R_\varepsilon \varphi_{\mu,t}$ need not have mass
$\mu$. To obtain a path in $H^1_\mu(X_\varepsilon)$, set
\begin{equation}\label{eq:path-qt}
 s_\varepsilon(t)=\left(\frac{\mu}{M_{X_\varepsilon}(R_\varepsilon \varphi_{\mu,t})}\right)^{1/2}R_\varepsilon \varphi_{\mu,t}
 \qquad(t>0).
\end{equation}
To estimate $c_{X_\varepsilon}(\mu)$ from above, we compare $E_\varepsilon(s_\varepsilon(t))$
with $e(t)$ uniformly for $t$ in a compact interval $K\subset(0,\infty)$.
Moreover, the convergence in $C^2(K)$ will be used in
Section~\ref{subsubsec:path-through-point} to show that $E_\varepsilon$ attains
its maximum at the constrained critical point $u_\varepsilon$ along the modified path.

\begin{lemma}\label{lem:sampled-dilation}
Let $2+4/d<p<2^*$ and $X_\varepsilon=\V_\varepsilon^d$ or $\mathcal G_\varepsilon^d$.
For every compact interval $K\subset(0,\infty)$, the following hold
with constants depending only on $d,p,\mu$ and $K$.
\begin{enumerate}
\item[\textup{(i)}] As $\varepsilon\rightarrow0$, $E_{X_\varepsilon}(s_\varepsilon(\cdot))\rightarrow e$
in $C^2(K)$. Moreover, for all sufficiently small $\varepsilon>0$,
\[
 \sup_{t\in K}\Big(\big|A_{X_\varepsilon}(s_\varepsilon(t))-t^2 A_*\big|
       +\big|B_{X_\varepsilon,p}(s_\varepsilon(t))-t^\alpha B_*\big|\Big)\leq C_K\varepsilon .
\]
\item[\textup{(ii)}] The piecewise-affine extensions satisfy
\[
 \sup_{t\in K}\|\mathcal A_{X_\varepsilon} s_\varepsilon(t)-\varphi_{\mu,t}\|_{H^1(\R^d)}\rightarrow0
 \qquad\text{as }\varepsilon\rightarrow0 .
\]
\end{enumerate}
\end{lemma}

\begin{proof}
To prove \textup{(i)} and \textup{(ii)}, we first establish an
estimate for Riemann sums which is uniform in $t\in K$.
For $g\in C(K\times\R^d)$ satisfying $|g(t,x)|\leq D e^{-b'|x|}$ on
$K\times\R^d$ for some $D,b'>0$, uniform continuity on compact sets and Lebesgue's dominated
convergence theorem give, for $q=1,2$,
\begin{equation}\label{eq:cell-continuity}
 \int_{\R^d}\sup_{\substack{t\in K\\|z-x|\leq\sqrt d\,\varepsilon}}
 |g(t,z)-g(t,x)|^q\,dx\rightarrow0\qquad\text{as }\varepsilon\rightarrow0 ,
\end{equation}
since the integrand is bounded by $D^q(1+e^{b'\sqrt d})^q e^{-qb'|x|}$
for $\varepsilon\leq1$. For $1\leq j\leq d$ and $0\leq\tau\leq1$, integrating
over $C_{\varepsilon,k}$ and summing over $k$ yields
\begin{equation}\label{eq:sample-sum-difference}
 \left|\varepsilon^d\sum_{k\in \V_\varepsilon^d}g(t,k+\tau \varepsilon e_j)-\int_{\R^d}g(t,x)\,dx\right|
 \leq\int_{\R^d}\sup_{|z-x|\leq\sqrt d\,\varepsilon}|g(t,z)-g(t,x)|\,dx .
\end{equation}
For $r\in\{2,p\}$, differentiating twice in $t$ gives
\[
 \begin{aligned}
 \partial_t^2(\varphi_{\mu,t}^r)
 &=r(r-1)\varphi_{\mu,t}^{r-2}(\partial_t\varphi_{\mu,t})^2+r\varphi_{\mu,t}^{r-1}\partial_t^2\varphi_{\mu,t},\\
 \partial_t^2|\partial_j\varphi_{\mu,t}|^2
 &=2|\partial_j\partial_t \varphi_{\mu,t}|^2+2\partial_j\varphi_{\mu,t}\,\partial_j\partial_t^2\varphi_{\mu,t} .
 \end{aligned}
\]
By \eqref{eq:profile-decay}, $\varphi_{\mu,t}^r$, $|\partial_j\varphi_{\mu,t}|^2$ and their first
two $t$-derivatives are bounded by $C_K'e^{-b_K|x|}$, so termwise
differentiation and \eqref{eq:cell-continuity} with $q=1$ give, in
$C^2(K)$ as $\varepsilon\rightarrow0$,
\begin{equation}\label{eq:sample-integrals}
 \begin{aligned}
 B_{\V_\varepsilon^d,r}(R_\varepsilon \varphi_{\mu,t})
 &=\varepsilon^d\sum_k \varphi_{\mu,t}(k)^r
   \rightarrow \|\varphi_{\mu,t}\|_r^r,\\
 B_{\mathcal G_\varepsilon^d,r}(R_\varepsilon \varphi_{\mu,t})
 &=\frac{\varepsilon^d}{d}\sum_{k,j}\int_0^1 \varphi_{\mu,t}(k+\tau \varepsilon e_j)^r\,d\tau
   \rightarrow \|\varphi_{\mu,t}\|_r^r,\\
 A_{\mathcal G_\varepsilon^d}(R_\varepsilon \varphi_{\mu,t})
 &=\varepsilon^d\sum_{k,j}\int_0^1|\partial_j \varphi_{\mu,t}(k+\tau \varepsilon e_j)|^2\,d\tau
   \rightarrow \|\nabla \varphi_{\mu,t}\|_2^2 .
 \end{aligned}
\end{equation}

Since $\mathcal A_{X_\varepsilon}$ is linear and its coefficients are independent of $t$,
we have $\partial_t^m \mathcal A_{X_\varepsilon} R_\varepsilon \varphi_{\mu,t}=\mathcal A_{X_\varepsilon} R_\varepsilon(\partial_t^m \varphi_{\mu,t})$ for $0\le m\le2$.
Applying \eqref{eq:affine-approximation} to $f=\partial_t^m \varphi_{\mu,t}$
and \eqref{eq:cell-continuity} with $q=2$ to $\partial^\alpha f$
for $|\alpha|\le1$, we obtain
\begin{equation}\label{eq:sampled-profile}
 \max_{0\leq m\leq2}\sup_{t\in K}
 \|\partial_t^m(\mathcal A_{X_\varepsilon} R_\varepsilon \varphi_{\mu,t}-\varphi_{\mu,t})\|_{H^1(\R^d)}
 \rightarrow0\qquad\text{as }\varepsilon\rightarrow0 .
\end{equation}
By Lemma~\ref{lem:kinetic} and \eqref{eq:sampled-profile},
$A_{\V_\varepsilon^d}(R_\varepsilon \varphi_{\mu,t})=\|\nabla \hat{\mathcal A}_\varepsilon R_\varepsilon \varphi_{\mu,t}\|_2^2\rightarrow t^2A_*$ in $C^2(K)$
as $\varepsilon\rightarrow0$.

By \eqref{eq:sample-integrals} with $r=2$, as $\varepsilon\rightarrow0$ we have
$M_{X_\varepsilon}(R_\varepsilon \varphi_{\mu,t})\rightarrow\mu>0$ in $C^2(K)$, so that
\begin{equation}\label{eq:normalized-integrals}
 \begin{aligned}
 A_{X_\varepsilon}(s_\varepsilon(t))
 &=\frac{\mu}{M_{X_\varepsilon}(R_\varepsilon \varphi_{\mu,t})}A_{X_\varepsilon}(R_\varepsilon \varphi_{\mu,t})\rightarrow t^2A_*,\\
 B_{X_\varepsilon,p}(s_\varepsilon(t))
 &=\left(\frac{\mu}{M_{X_\varepsilon}(R_\varepsilon \varphi_{\mu,t})}\right)^{p/2}
   B_{X_\varepsilon,p}(R_\varepsilon \varphi_{\mu,t})\rightarrow t^\alpha B_*
 \end{aligned}
 \qquad\text{in }C^2(K).
\end{equation}
Hence, by \eqref{eq:dilation-energy} and \eqref{eq:normalized-integrals},
$E_{X_\varepsilon}(s_\varepsilon(\cdot))\rightarrow e$ in $C^2(K)$ as $\varepsilon\rightarrow0$.
Moreover, \textup{(ii)} follows from \eqref{eq:path-qt},
\eqref{eq:sample-integrals} with $r=2$ and \eqref{eq:sampled-profile} with $m=0$.

For later use in Section~\ref{subsubsec:path-through-point}, we also estimate
$\|\partial_t^m s_\varepsilon(t)\|_\varepsilon$ uniformly for $t\in K$ and $m=0,1,2$.
For $0<\varepsilon\le1$, $k\in\V_\varepsilon^d$ and $0\le m\le2$, \eqref{eq:profile-decay} gives
\[
 \sup_{t\in K,\,x\in\overline{C_{\varepsilon,k}}}
 \left(|\partial_t^m \varphi_{\mu,t}(x)|+\max_{1\le j\le d}
       |\partial_j\partial_t^m \varphi_{\mu,t}(x)|\right)\le C_K e^{-b_K|k|}.
\]
By \eqref{eq:sample-integrals} with $r=2$, there exists $\varepsilon_K\in(0,1]$,
depending only on $d,p,\mu,K$, such that for $0<\varepsilon<\varepsilon_K$,
\[
 \inf_{t\in K}M_\varepsilon(R_\varepsilon \varphi_{\mu,t})\ge\mu/2,\qquad
 \left\|\big(\mu/M_\varepsilon(R_\varepsilon \varphi_{\mu,\cdot})\big)^{1/2}\right\|_{C^2(K)}\le C_K .
\]
For $1\le j\le d$ we also have
\[
 \frac{\partial_t^m \varphi_{\mu,t}(k+\varepsilon e_j)-\partial_t^m \varphi_{\mu,t}(k)}{\varepsilon}
 =\int_0^1\partial_j\partial_t^m \varphi_{\mu,t}(k+\theta \varepsilon e_j)\,d\theta .
\]
Applying the product rule to $s_\varepsilon(t)=(\mu/M_\varepsilon(R_\varepsilon \varphi_{\mu,t}))^{1/2}R_\varepsilon \varphi_{\mu,t}$
and summing over $k,j$, we obtain
\begin{equation}\label{eq:sampled-path-bound}
 \max_{0\leq m\leq2}\sup_{t\in K}\|\partial_t^m s_\varepsilon(t)\|_\varepsilon^2
 \leq C_K \varepsilon^d\sum_{k\in \V_\varepsilon^d}e^{-2b_K|k|}
 \leq C_K'\int_{\R^d}e^{-2b_K|x|}\,dx .
\end{equation}

It remains to prove the estimate in \textup{(i)}.
For $g(t,\cdot)=\varphi_{\mu,t}^2,\varphi_{\mu,t}^p,\partial_j\varphi_{\mu,t}$ or $|\partial_j\varphi_{\mu,t}|^2$,
the chain rule and \eqref{eq:ground-state-decay} with $|\beta|\le2$
give $|\nabla g(t,x)|\le C_Ke^{-b_K|x|}$ for $t\in K$. Hence, for
$0<\varepsilon\le1$,
\[
 \sup_{t\in K,\,|z-x|\leq\sqrt d\,\varepsilon}|g(t,z)-g(t,x)|
 \le \sqrt d\,\varepsilon\sup_{t\in K,\,|y-x|\le\sqrt d\,\varepsilon}|\nabla g(t,y)|
 \leq C_K \varepsilon e^{-b_K|x|}.
\]
For the sum defining $A_{\V_\varepsilon^d}(R_\varepsilon \varphi_{\mu,t})$, the fundamental theorem
of calculus gives, for $x\in C_{\varepsilon,k}$,
\[
 \left|\frac{\varphi_{\mu,t}(k+\varepsilon e_j)-\varphi_{\mu,t}(k)}\varepsilon-\partial_j\varphi_{\mu,t}(x)\right|
 \le\int_0^1|\partial_j\varphi_{\mu,t}(k+\theta \varepsilon e_j)-\partial_j\varphi_{\mu,t}(x)|\,d\theta
 \le C_K\varepsilon e^{-b_K|x|}.
\]
Integrating over $C_{\varepsilon,k}$, summing over $k$ and using
\eqref{eq:profile-decay} and \eqref{eq:sample-sum-difference}, we obtain
\begin{equation}\label{eq:sample-rate}
 \sup_{t\in K}\Big(\big|M_\varepsilon(R_\varepsilon \varphi_{\mu,t})-\mu\big|
 +\big|B_\varepsilon(R_\varepsilon \varphi_{\mu,t})-t^\alpha B_*\big|
 +\big|A_\varepsilon(R_\varepsilon \varphi_{\mu,t})-t^2A_*\big|\Big)\leq C_K\varepsilon .
\end{equation}
Since $M_\varepsilon(R_\varepsilon \varphi_{\mu,t})\ge\mu/2$ for $t\in K$ and $0<\varepsilon<\varepsilon_K$, the desired
estimate follows from \eqref{eq:path-qt} and \eqref{eq:sample-rate}.
This completes the proof.
\end{proof}

\pagebreak[3]
\subsection{Positivity of solutions and existence of energy ground states}
In both the mass-critical and the mass-supercritical cases, we shall
first obtain nonnegative solutions. The following lemma shows that
each such solution of positive mass is strictly positive on $X_\varepsilon$.

\begin{lemma}\label{lem:positive}
Let $p>2$, $\lambda\in\R$ and $\varepsilon>0$. If $u\in Y_\varepsilon$ is a nonnegative,
nonzero weak solution of the equation in \eqref{eq:lattice} or
\eqref{eq:metric}, then $u>0$ on $X_\varepsilon$.
\end{lemma}
\begin{proof}
Suppose first that $X_\varepsilon=\V_\varepsilon^d$ and $u(x)=0$ at some vertex $x$.
Testing \eqref{eq:lattice} with $\varepsilon^{-d}\mathbf1_{\{x\}}$ and using $u\ge0$, we obtain
\[
 0=\sum_{y\sim x}u(y),\qquad u(y)=0\quad(y\sim x).
\]
Since $\Z_\varepsilon^d$ is connected, this contradicts $u\not\equiv0$.

On $\mathcal G_\varepsilon^d$, multiplying the weak formulation of
\eqref{eq:metric} by $d/\varepsilon^{d-1}$, we obtain
\begin{equation}\label{eq:metric-weak-edge}
 d\int_{\mathcal G_\varepsilon^d}u'\varphi'\,ds
 +\lambda\int_{\mathcal G_\varepsilon^d}u\varphi\,ds
 =\int_{\mathcal G_\varepsilon^d}u^{p-1}\varphi\,ds
 \qquad(\varphi\in H^1(\mathcal G_\varepsilon^d)).
\end{equation}
Taking $\varphi\in C_c^\infty(\e^\circ)$ in \eqref{eq:metric-weak-edge},
we obtain $d u''=\lambda u-u^{p-1}$ on $\e$ and hence
$u|_\e\in C^2(\overline \e)$ by the continuity of $u$ on $\overline \e$.

For $x\in\V_\varepsilon^d$, taking $\varphi=\widetilde{\mathbf{1}_{\{x\}}}$ in
\eqref{eq:metric-weak-edge} and integrating by parts on each edge
incident to $x$, we obtain
\begin{equation}\label{eq:vertex-flux}
 \sum_{\e\succ x}\frac{du}{dx_\e}(x)=0.
\end{equation}

If $u(x_0)=0$ at an interior point of $\e$, then $u'(x_0)=0$ since
$u\ge0$, and uniqueness for the initial value problem gives $u|_\e=0$.
At a vertex $x$ with $u(x)=0$, by \eqref{eq:vertex-flux},
\[
 0\le\frac{du}{dx_\e}(x)\le\sum_{\e'\succ x}\frac{du}{dx_{\e'}}(x)=0
 \qquad(\e\succ x).
\]
By uniqueness for the initial value problem, $u$ is identically zero
on every edge incident to $x$. In either case, the connectedness of
$\mathcal G_\varepsilon^d$ implies $u\equiv0$, which contradicts $u\not\equiv0$.
This completes the proof.
\end{proof}

\begin{samepage}
We next consider the existence of positive energy ground states in the
mass-critical case $p=2+4/d$. For $m>0$, we denote by
\[
 \mathcal E_\varepsilon(m)=\inf_{u\in H^1_m(X_\varepsilon)}E_\varepsilon(u)
\]
the energy ground-state level at mass $m$.
Since $\mathcal E_1(m)=\varepsilon^2\mathcal E_\varepsilon(m)$ by \eqref{eq:mesh-scaling},
it suffices to consider the problem on $X_1$. For a positive energy ground state
$g$ of mass $m$, we seek a lower bound for $\|\nabla \mathcal A_{X_1}g\|_2$ independent
of $m$ near $\mu_*$. To this end, we first establish compactness up to
translations at fixed mass and then allow the mass to vary.
\end{samepage}

\begin{samepage}
\begin{lemma}\label{lem:critical-minimizers}
Let $p=2+4/d$ and suppose that $\mathcal E_1(\mu_*)<0$.
There exist $\delta\in(0,\mu_*)$ and $c,C>0$, depending only on $d$
and the choice of graph, such that for every $\varepsilon>0$ and every
$m\in[\mu_*-\delta,\mu_*]$, there exists a positive energy ground state
at mass $m$ on $X_\varepsilon$. Moreover, every positive energy ground state $g_\varepsilon$ with Lagrange
multiplier $\nu_\varepsilon$ satisfies
\begin{equation}\label{eq:minimizer-bounds}
 \varepsilon^2 E_\varepsilon(g_\varepsilon)\le -c,\qquad
 c\le \varepsilon\|\nabla \mathcal A_{X_\varepsilon} g_\varepsilon\|_2\le C,\qquad c\le \varepsilon^2\nu_\varepsilon\le C .
\end{equation}
\end{lemma}
\end{samepage}

\begin{proof}
For each $d$ and $X_1$, fix $w\in H^1_{\mu_*}(X_1)$ with $E_1(w)<0$.
By the continuity of $m\mapsto E_1(\sqrt{m/\mu_*}\,w)$, there exist
$\delta\in(0,\mu_*/2)$ and $\kappa>0$, depending only on $d$ and
the choice of graph, such that
\begin{equation}\label{eq:negative-interval}
 \mathcal E_1(m)\le E_1\big(\sqrt{m/\mu_*}\,w\big)\le-\kappa
 \qquad(\mu_*-\delta\le m\le\mu_*).
\end{equation}
Fix $m\in[\mu_*-\delta,\mu_*]$ and let $f\in H^1_m(X_1)$.
For $X_1=\V_1^d$, we have
\[
 A_1(f)\le4dm,\qquad B_1(f)\le m\|f\|_\infty^{p-2}\le m^{p/2}.
\]
On $\mathcal G_1^d$, where $d\ge2$, integrating $(f^2)'$ along a half-line from
each point of the grid and using $\int_{\mathcal G_1^d}f^2\,ds=dm$,
we obtain
\[
 \|f\|_\infty^2\le2\sqrt{dm}\,A_1(f)^{1/2},\qquad
 B_1(f)\le m\|f\|_\infty^{4/d}\le C_d A_1(f)^{1/d}.
\]
Thus, in both cases, $\mathcal E_1(m)>-\infty$ and
$E_1(f)\le0$ implies $A_1(f)+B_1(f)\le C_d$.

As $E_1(|f|)\le E_1(f)$, we may choose a nonnegative minimizing
sequence $(f_n)$ for $\mathcal E_1(m)$. By \eqref{eq:negative-interval},
for all sufficiently large $n$,
\[
 m\|f_n\|_\infty^{p-2}\ge B_1(f_n)\ge-pE_1(f_n)\ge p\kappa/2.
\]
Since $(f_n)$ is bounded in $Y_1$, after translations by vectors in
$\V_1^d$ and passage to a subsequence, we may assume that
\[
 f_n(x_n)\ge\tfrac12\|f_n\|_\infty,\qquad x_n\in X_1\cap[0,1]^d,
\]
and $f_n\rightharpoonup f$ in $Y_1$ as $n\rightarrow\infty$.
For $X_1=\V_1^d$, we have $f_n(x)=(f_n,\mathbf1_{\{x\}})_1
\rightarrow(f,\mathbf1_{\{x\}})_1=f(x)$ as $n\rightarrow\infty$
for each $x\in\V_1^d$, while on each edge of $\mathcal G_1^d$ we use
the compact embedding $H^1(0,1)\hookrightarrow C([0,1])$.
Thus $f_n\rightarrow f$ locally uniformly on $X_1$ as $n\rightarrow\infty$,
and $f\not\equiv0$ since $x_n\in X_1\cap[0,1]^d$ and
$f_n(x_n)\ge\tfrac12(p\kappa/(2m))^{1/(p-2)}$ for all large $n$.
Setting $a=M_1(f)$ and $z_n=f_n-f$, by $f_n\rightharpoonup f$ in $Y_1$
as $n\rightarrow\infty$ and the Brezis--Lieb lemma
\cite[Theorem~1]{BrezisLieb}, we obtain
\begin{equation}\label{eq:split-minimum}
 M_1(z_n)=m-a+o(1),\qquad
 \mathcal E_1(m)=E_1(f)+E_1(z_n)+o(1)
 \quad\text{as }n\rightarrow\infty .
\end{equation}
To show that $a=m$, let $g\in Y_1$ satisfy $0<b:=M_1(g)\le m$.
Since $\sqrt{m/b}\,g\in H^1_m(X_1)$, we have
\begin{equation}\label{eq:change-amplitude}
 \frac{b}{m}\mathcal E_1(m)\le\frac{b}{m}E_1\big(\sqrt{m/b}\,g\big)
 =E_1(g)-\frac{(m/b)^{2/d}-1}{p}B_1(g).
\end{equation}
If $0<a<m$, then $0<M_1(z_n)<m$ for all sufficiently large $n$.
Applying \eqref{eq:change-amplitude} to $f$ and $z_n$ in
\eqref{eq:split-minimum} and letting $n\rightarrow\infty$, we obtain
\[
 \mathcal E_1(m)\ge\mathcal E_1(m)
 +\frac{(m/a)^{2/d}-1}{p}B_1(f)>\mathcal E_1(m).
\]
Thus $a=m$ and \eqref{eq:split-minimum} gives
$B_1(z_n)\le M_1(z_n)\|z_n\|_\infty^{p-2}\rightarrow0$
as $n\rightarrow\infty$ since $\sup_n\|z_n\|_\infty<\infty$.
As $f\in H^1_m(X_1)$, it follows from \eqref{eq:split-minimum} that
\[
 0\le\lim_{n\rightarrow\infty}\tfrac12 A_1(z_n)
 =\mathcal E_1(m)-E_1(f)\le0 .
\]
Hence $f_n\rightarrow f$ in $Y_1$ as $n\rightarrow\infty$ and
$E_1(f)=\mathcal E_1(m)$. By the Lagrange multiplier theorem, $f$ solves
\eqref{eq:lattice} or \eqref{eq:metric} with $\mu=m$, and hence
$f>0$ on $X_1$ by Lemma~\ref{lem:positive}.

To prove the uniform lower bound for $\|\nabla \mathcal A_{X_1}g\|_2$, suppose
that $g_n$ are positive energy ground states of masses $m_n\in[\mu_*-\delta,\mu_*]$
with $\|\nabla \mathcal A_{X_1}g_n\|_2\rightarrow0$ as $n\rightarrow\infty$.
Passing to a subsequence, let $m_n\rightarrow m$ as $n\rightarrow\infty$
and take a positive energy ground state $g$ of mass $m$. Since
$A_1(g_n)+B_1(g_n)\le C_d$, as $n\rightarrow\infty$ we have
\[
 \begin{aligned}
 \mathcal E_1(m)&\le E_1\big(\sqrt{m/m_n}\,g_n\big)
 =\mathcal E_1(m_n)+o(1)\\
 &\le E_1\big(\sqrt{m_n/m}\,g\big)+o(1)=\mathcal E_1(m)+o(1).
 \end{aligned}
\]
Applying the preceding argument to the minimizing sequence
$(\sqrt{m/m_n}\,g_n)$ for $\mathcal E_1(m)$ and using
$m_n/m\rightarrow1$ as $n\rightarrow\infty$, we may choose, along a
subsequence, $y_n\in\V_1^d$ and a positive energy ground state $g_0$ of mass $m$
such that $T_{y_n}g_n\rightarrow g_0$ in $Y_1$ as $n\rightarrow\infty$.
Since $\mathcal A_{X_1}T_{y_n}=T_{y_n}\mathcal A_{X_1}$, by Lemma~\ref{lem:l2-extension} we have
\[
 \|\nabla \mathcal A_{X_1}g_0\|_2=\lim_{n\rightarrow\infty}\|\nabla \mathcal A_{X_1}T_{y_n}g_n\|_2
 =\lim_{n\rightarrow\infty}\|\nabla \mathcal A_{X_1}g_n\|_2=0 .
\]
Since $\mathcal A_{X_1}g_0\in L^2(\R^d)$, this gives $\mathcal A_{X_1}g_0\equiv0$, contrary
to $g_0(0)>0$.

Finally, by \eqref{eq:mesh-scaling}, the map $g_\varepsilon\mapsto G=\varepsilon^{d/2}g_\varepsilon(\varepsilon\,\cdot)$
is a bijection between the positive energy ground states of mass $m$ on $X_\varepsilon$
and those on $X_1$. Thus, by \eqref{eq:rescaled-extension},
\[
 E_1(G)=\mathcal E_1(m)=\varepsilon^2\mathcal E_\varepsilon(m),\qquad
 \varepsilon\|\nabla \mathcal A_{X_\varepsilon} g_\varepsilon\|_2=\|\nabla \mathcal A_{X_1}G\|_2\le A_1(G)^{1/2}.
\]
Testing \eqref{eq:rescaled-equation} with $G$ and using
\eqref{eq:negative-interval}, we obtain
\[
 p\kappa\le\frac{p-2}{2}A_1(G)-p\mathcal E_1(m)
 =\varepsilon^2\nu_\varepsilon m=B_1(G)-A_1(G)\le C_d .
\]
Since $\mu_*/2\le m\le\mu_*$, this proves \eqref{eq:minimizer-bounds}.
This completes the proof.
\end{proof}

\section{The mass-critical problem on lattice graphs}\label{sec:critical}
In this section, we prove Theorem~\ref{thm:critical-lattice}.
Since $E_{\R^d}(q_{\tau,a})=0$, we first determine the term of order
$\varepsilon^2$ in $E_\varepsilon(R_\varepsilon q_{\tau,a})$. This enables us to verify the assumption
$\mathcal E_1(\mu_*)<0$ in Lemma~\ref{lem:critical-minimizers} and hence
to obtain a positive energy ground state for every mass sufficiently close to
$\mu_*$ from below. To obtain a second positive solution at the same
mass, we use a finite-dimensional reduction and show that the
mountain-pass level of the reduced functional coincides with that
of $E_\varepsilon$ under the mass constraint. Finally, we determine under what
conditions \eqref{eq:lattice-limit-omega} holds and compare the limiting
behavior of the two solutions.

Throughout this section, we take $d\ge1$, $X_\varepsilon=\V_\varepsilon^d$, $p=2+4/d$,
$K=[1/2,11]$ and $T=\|\nabla Q_*\|_2^2$. Unless otherwise indicated,
the estimates are uniform for $\tau\in K$ and $a\in\R^d$.

\subsection{Second-order expansion on the lattice}\label{subsec:lattice-expansion}
For $\tau\in K$ and $a\in\R^d$, let $q=q_{\tau,a}$ be as in
Section~\ref{subsec:main-results} and set $b=b_{\varepsilon,\tau,a}=R_\varepsilon q$.
By Plancherel's identity for the unitary Fourier transform,
\[
 D_1=\sum_{j=1}^d\|\partial_{jj}Q_*\|_2^2
 =\int_{\R^d}\sum_{j=1}^d\xi_j^4|\widehat Q_*(\xi)|^2\,d\xi>0 .
\]
For the local minimization in Section~\ref{subsec:lattice-reduction},
we shall need estimates for $M_\varepsilon(b)$, $J_{\tau,\varepsilon}(b)$ and
$J_{\tau,\varepsilon}'(b)$, together with their first derivatives with respect
to $\tau$.

\begin{lemma}\label{lem:critical-trial}
There exist $C_d,\varepsilon_d>0$, depending only on $d$, such that for $0<\varepsilon<\varepsilon_d$,
$\tau\in K$, $a\in\R^d$ and $m=0,1$, the following estimates hold.
\begin{enumerate}
\item[\textup{(i)}] The mass and action of $b=b_{\varepsilon,\tau,a}$ satisfy
\begin{equation}\label{eq:critical-action}
 \big|\partial_\tau^m(M_\varepsilon(b)-\mu_*)\big|
 +\left|\partial_\tau^m\left(J_{\tau,\varepsilon}(b)-\frac{\tau\mu_*}{2}
                    +\frac{\varepsilon^2\tau^2D_1}{24}\right)\right|\le C_d\varepsilon^4 .
\end{equation}
\item[\textup{(ii)}] The functional $\mathcal R=J_{\tau,\varepsilon}'(b)$ satisfies
\begin{equation}\label{eq:critical-residual}
 \|\partial_\tau^m\mathcal R\|_{Y_\varepsilon'}\le C_d\varepsilon^2 .
\end{equation}
\end{enumerate}
\end{lemma}

\begin{proof}
To prove \textup{(i)}, we first show that
$|\partial^\alpha Q_*|\le C_{d,\alpha}Q_*$ for every multi-index
$\alpha$. For this purpose, let $q_0(r)=Q_*(re_1)$ for $r\ge0$.
Since $Q_*$ is radial and $q_0'\le0$, for $r\ge1$ we have
\[
 \frac{d}{dr}\big(e^{-r}(q_0'+d\,q_0)\big)
 =e^{-r}\big((d-1)(1-r^{-1})q_0'-(d-1)q_0-q_0^{p-1}\big)\le0 .
\]
By \cite[Section~5.6 and Appendix~A]{Frank},
$e^{-r}(q_0'(r)+d\,q_0(r))\rightarrow0$ as $r\rightarrow+\infty$,
so $0\le-q_0'\le d\,q_0$ on $[1,\infty)$.

For the induction step, assume that $|q_0^{(j)}|\le C_{d,j}q_0$ on
$[1,\infty)$ for $0\le j\le m+1$. By the chain rule,
$|\partial_r^m(q_0^{p-1})|\le C_{d,m}q_0^{p-1}$, and hence the
equation for $Q_*$ gives
\[
 \big|q_0^{(m+2)}\big|
 =\big|\partial_r^m(q_0-q_0^{p-1}-(d-1)r^{-1}q_0')\big|
 \le C_{d,m+2}q_0
 \qquad(r\ge1).
\]
By induction, $|q_0^{(m)}|\le C_{d,m}q_0$ on $[1,\infty)$ for every
$m\ge0$. Since $Q_*$ is smooth and positive on $\{|x|\le1\}$ and
decays exponentially, we obtain, for every multi-index $\alpha$,
\begin{equation}\label{eq:critical-profile-decay}
 |\partial^\alpha Q_*(x)|\le C_{d,\alpha} Q_*(x)
 \le C_{d,\alpha}'e^{-c_d|x|}
 \qquad(x\in\R^d).
\end{equation}

To estimate the sums over $\V_\varepsilon^d$, let $F$ be a Schwartz function
on $\R^d$. By the Poisson summation formula
(see \cite[Section~5.1]{Cohn}), for $\zeta\in\R^d$ we have
\[
 \varepsilon^d\sum_{k\in\V_\varepsilon^d}F(k+\zeta)-\int_{\R^d}F(x)\,dx
 =(2\pi)^{d/2}\sum_{m\in\Z^d\setminus\{0\}}
 e^{2\pi i m\cdot\zeta/\varepsilon}\widehat F(2\pi m/\varepsilon).
\]
For $N=\max\{4,d+2\}$ and $\xi\ne0$, integration by parts gives
$|\xi|^N|\widehat F(\xi)|\le C_d\sum_{j=1}^d\|\partial_j^N F\|_1$.
Since $\sum_{m\in\Z^d\setminus\{0\}}|m|^{-N}<\infty$, we obtain
\begin{equation}\label{eq:critical-quadrature}
 \sup_{\zeta\in\R^d}\left|\varepsilon^d\sum_{k\in\V_\varepsilon^d}F(k+\zeta)
    -\int_{\R^d}F(x)\,dx\right|
 \le C_d \varepsilon^N\sum_{j=1}^d\|\partial_j^N F\|_1 .
\end{equation}
For $g=q^2,q^p,|\partial_jq|^2$ or $\partial_jq\,\partial_{jjj}q$,
the chain rule and
\eqref{eq:critical-profile-decay} give, for every multi-index $\gamma$,
\[
 |\partial_x^\gamma\partial_\tau^m g(x)|
 \le C_{d,\gamma,m}e^{-c_d|x-a|}\qquad(m=0,1).
\]
Since $N\ge4$, applying \eqref{eq:critical-quadrature} to
$F=\partial_\tau^m g$ gives, for $m=0,1$ and $0<\varepsilon\le1$,
\begin{equation}\label{eq:critical-sum}
 \sup_{\zeta\in[0,\varepsilon]^d}
 \left|\varepsilon^d\sum_{k\in \V_\varepsilon^d}\partial_\tau^m g(k+\zeta)
       -\int_{\R^d}\partial_\tau^m g(x)\,dx\right|\le C_d \varepsilon^4 .
\end{equation}

For an edge parallel to $e_j$ with midpoint $c$, Taylor's formula
and \eqref{eq:critical-profile-decay} give, for $m=0,1$,
\[
 \partial_\tau^m\frac{q(c+\varepsilon e_j/2)-q(c-\varepsilon e_j/2)}\varepsilon
 =\partial_\tau^m\left(\partial_j q(c)+\frac{\varepsilon^2}{24}\partial_{jjj}q(c)\right)
 +O_d(\varepsilon^4\vartheta_a(c)),
\]
where $\vartheta_a(x)=C_de^{-c_d|x-a|}$ with $C_d,c_d>0$.
Since $\int_{\R^d}\partial_jq\,\partial_{jjj}q\,dx
=-\|\partial_{jj}q\|_2^2$ and
$\sum_{j=1}^d\|\partial_{jj}q\|_2^2=\tau^2D_1$,
applying \eqref{eq:critical-sum} at the midpoints gives
\[
 \begin{aligned}
 \partial_\tau^m A_\varepsilon(b)
 &=\partial_\tau^m\sum_{j=1}^d\int_{\R^d}
 \left(|\partial_j q|^2+\frac{\varepsilon^2}{12}\partial_jq\,\partial_{jjj}q\right)dx
 +O_d(\varepsilon^4)\\
 &=\partial_\tau^m\left(\|\nabla q\|_2^2-\frac{\varepsilon^2\tau^2D_1}{12}\right)+O_d(\varepsilon^4).
 \end{aligned}
\]
Applying \eqref{eq:critical-sum} to $q^2$ and $q^p$ and using
$M_{\R^d}(q)=\mu_*$ and $E_{\R^d}(q)=0$, we obtain
\eqref{eq:critical-action} for $m=0,1$.

To prove \textup{(ii)}, we use $-\Delta q+\tau q=q^{p-1}$ at the
vertices and obtain, for $\psi\in Y_\varepsilon$ and $m=0,1$,
\[
 \partial_\tau^m\mathcal R[\psi]
 =\big(R_\varepsilon\Delta\partial_\tau^m q-\Delta_\varepsilon R_\varepsilon\partial_\tau^m q,\psi\big)_\varepsilon .
\]
By Taylor's formula and \eqref{eq:critical-profile-decay},
\[
 \big|R_\varepsilon\Delta\partial_\tau^m q(x)-\Delta_\varepsilon R_\varepsilon\partial_\tau^m q(x)\big|
 \le C_d\varepsilon^2\max_{1\le j\le d}\sup_{|z-x|\le \varepsilon}
       |\partial_j^4\partial_\tau^m q(z)|
 \le C_d\varepsilon^2\vartheta_a(x) \qquad(x\in\V_\varepsilon^d).
\]
Hence, by the Cauchy--Schwarz inequality on $\V_\varepsilon^d$,
\[
 |\partial_\tau^m\mathcal R[\psi]|
 \le C_d\varepsilon^2 M_\varepsilon(R_\varepsilon\vartheta_a)^{1/2}M_\varepsilon(\psi)^{1/2}\le C_d\varepsilon^2\|\psi\|_\varepsilon,
\]
which gives \eqref{eq:critical-residual}. This completes the proof.
\end{proof}

By \eqref{eq:critical-profile-decay} and the mean value theorem, for
$0<\varepsilon\le1$ and $|\alpha|\le1$,
\[
 \sup_{|z-x|\le\sqrt d\,\varepsilon}
 |\partial^\alpha q_{\tau,a}(z)-\partial^\alpha q_{\tau,a}(x)|
 \le C_d \varepsilon e^{-c_d|x-a|}.
\]
Since $\mathcal A_{X_\varepsilon}R_\varepsilon q_{\tau,a}$ depends only on the vertex
values of $q_{\tau,a}$, \eqref{eq:affine-approximation} gives, for
$X_\varepsilon=\V_\varepsilon^d$ or, when $d\ge2$, $X_\varepsilon=\mathcal G_\varepsilon^d$,
\begin{equation}\label{eq:critical-interpolation}
 \sup_{\tau\in K,\,a\in\R^d}
 \|\mathcal A_{X_\varepsilon} R_\varepsilon q_{\tau,a}-q_{\tau,a}\|_{H^1(\R^d)}\le C_d \varepsilon .
\end{equation}

\subsection{Finite-dimensional reduction}\label{subsec:lattice-reduction}
In this subsection, we reduce the problem of finding constrained
critical points of $E_\varepsilon$ near $R_\varepsilon q_{\tau,a}$ to that of finding
critical points of a function $F$ of $\tau$ and $a$. Moreover, to
determine when \eqref{eq:lattice-limit-omega} can hold, we shall need
an expansion of $\partial_\tau F(\tau,a)$.

For this purpose, fix $\tau$ and $a$ and let $m=\mu_*-\delta$ with
$|\delta|$ small. For $b=b_{\varepsilon,\tau,a}$ as in
Lemma~\ref{lem:critical-trial}, set $w=w_{\tau,a}=(m/M_\varepsilon(b))^{1/2}b$,
so that $M_\varepsilon(w)=m$. To study the local minimization of $E_\varepsilon$
under the constraint $M_\varepsilon(u)=m$, let $N_{\tau,a}$ consist of
the functions in $Y_\varepsilon$ orthogonal to $w,\partial_\tau w,
\partial_{a_1}w,\ldots,\partial_{a_d}w$ with respect to $(\cdot,\cdot)_\varepsilon$.
For $v\in N_{\tau,a}$ with $M_\varepsilon(v)<m$, set
\begin{equation}\label{eq:critical-chart}
 \Phi_{\tau,a}(v)=(1-M_\varepsilon(v)/m)^{1/2}w+v,\qquad
 M_\varepsilon(\Phi_{\tau,a}(v))=m .
\end{equation}

The following lemma gives the existence and uniqueness of the local
minimizer $v_{\tau,a}$ of $E_\varepsilon\circ\Phi_{\tau,a}$ near $0$ and the
expansions of $F(\tau,a)$ and $\partial_\tau F(\tau,a)$. Moreover, it
shows that \eqref{eq:critical-chart} provides local coordinates on
$H^1_m(\V_\varepsilon^d)$ near $w_{\tau,a}$ for $\tau\in K^\circ$.

\begin{lemma}\label{lem:critical-reduction}
For $\varepsilon+|\delta|$ sufficiently small in terms of $d$, the following hold uniformly for
$\tau\in K$ and $a\in\R^d$, with $\eta=|\delta|+\varepsilon^2$.
\begin{enumerate}
\item[\textup{(i)}] There exist $r,c_d>0$, depending only on $d$, such
that $E_\varepsilon\circ\Phi_{\tau,a}$ has a unique critical point $v_{\tau,a}$
in $\{v\in N_{\tau,a}:\|v\|_\varepsilon<r\}$ and $\|v_{\tau,a}\|_\varepsilon\le C_d\eta$.
Moreover, $F(\tau,a):=E_\varepsilon(\Phi_{\tau,a}(v_{\tau,a}))$ satisfies
\begin{equation}\label{eq:critical-excess}
 E_\varepsilon(\Phi_{\tau,a}(v))\ge F(\tau,a)+c_d\|v-v_{\tau,a}\|_\varepsilon^2,
                  \qquad v\in N_{\tau,a},\quad \|v\|_\varepsilon<r .
\end{equation}
\item[\textup{(ii)}] The function $F$ is $C^1$ and $\V_\varepsilon^d$-periodic in $a$, and
\begin{align}
 F(\tau,a)&=\frac{\delta\tau}{2}-\frac{\varepsilon^2\tau^2D_1}{24}
                      +O_d(\eta^2),\label{eq:critical-value}\\
 \partial_\tau F(\tau,a)&=\frac{\delta}{2}-\frac{\varepsilon^2\tau D_1}{12}
                       +o(\eta)\quad\text{as }\eta\rightarrow0^+ .
                       \label{eq:critical-derivative}
\end{align}
\item[\textup{(iii)}] For $\tau\in K^\circ$, the map $(\tau,a,v)\mapsto\Phi_{\tau,a}(v)$,
with $v\in N_{\tau,a}$ and $M_\varepsilon(v)<m$, gives local coordinates on
$H^1_m(\V_\varepsilon^d)$ near $w_{\tau,a}$. Moreover, for each compact subinterval
$K_0\subset K^\circ$, the map is injective for $\tau\in K_0$, $a\in\R^d$
and $\eta+\|v\|_\varepsilon$ sufficiently small in terms of $d$ and $K_0$.
\end{enumerate}
\end{lemma}

\begin{proof}
To prove \textup{(i)}, we first estimate $\langle L_{\tau,a}f,f\rangle$
for $f\in H^1(\R^d)$ with $f\perp q,\partial_\tau q,\nabla_a q$,
where $q=q_{\tau,a}$ and
$L_{\tau,a}=-\Delta+\tau-(p-1)q^{p-2}$.
We denote orthogonality in $L^2(\R^d)$ by $\perp$, the duality between
$H^{-1}(\R^d)$ and $H^1(\R^d)$ by $\langle\cdot,\cdot\rangle$,
and set $z=\partial_\tau q$.

To apply the result of Carlen, Frank and Lieb, set
$s=\|q\|_p^{-p/2}$, $D_su=s^{d/2}u(s\,\cdot)$ and
$\psi=D_sq/\sqrt{\mu_*}$. Since $p=2+4/d$ and
$\|q\|_p^p=\tau\|Q_*\|_p^p$, we have
$\|\psi\|_2=1$ and $\|\psi\|_p^p=\mu_*^{-p/2}$.
Thus, by \eqref{eq:critical-sharp}, for $u\in H^1(\R^d)$ with $\|u\|_2=1$,
\[
 \|\nabla u\|_2^2-\|u\|_p^2
 \ge \frac2p\mu_*^{2/d}\|u\|_p^p-\|u\|_p^2
 \ge -\frac{p-2}{p\mu_*}=-s^2\tau ,
\]
with equality throughout for $u=\psi$.

Differentiating $-\Delta q+\tau q=q^{p-1}$ and $\|q\|_2^2=\mu_*$
with respect to $\tau$ and using the radial symmetry of $q$ about $a$,
we obtain
\[
 L_{\tau,a}z=-q,\qquad z\perp q,\nabla_a q,\qquad
 (q^{p-1},z)_2=\frac1p\partial_\tau\|q\|_p^p
 =\frac1p\|Q_*\|_p^p>0 .
\]
For $f\in H^1(\R^d)$ with $f\perp q,z,\nabla_a q$, set
$g=f-(q^{p-1},f)_2z/(q^{p-1},z)_2$. Then
$g\perp q,q^{p-1},\nabla_a q$ and hence
$D_sg\perp\psi,\psi^{p-1},\nabla\psi$.
Applying \cite[Theorem~5.4 and the proof of Lemma~5.3]{CarlenFrankLieb}
to $D_sg$ at $\psi$ and using
$\|\psi\|_p^{2-p}\psi^{p-2}=s^2q^{p-2}(s\,\cdot)$, we obtain
\[
 s^2\langle L_{\tau,a}g,g\rangle
 \ge c_d\|D_sg\|_{H^1(\R^d)}^2
 = c_d\big(s^2\|\nabla g\|_2^2+\|g\|_2^2\big).
\]
Since $\tau\in K$, we have $0<c_d\le s\le C_d$ and
$\|z\|_{H^1(\R^d)}\le C_d\|z\|_2$. Moreover,
\[
 f=g-\frac{(g,z)_2}{\|z\|_2^2}z,\qquad
 \langle L_{\tau,a}z,g\rangle=-(q,g)_2=0,\qquad
 \langle L_{\tau,a}z,z\rangle=-(q,z)_2=0.
\]
Hence, by the Cauchy--Schwarz inequality on $\R^d$,
\begin{equation}\label{eq:critical-euclidean-form}
 \langle L_{\tau,a}f,f\rangle=\langle L_{\tau,a}g,g\rangle
 \ge c_d\|g\|_{H^1(\R^d)}^2\ge c'_d\|f\|_{H^1(\R^d)}^2 .
\end{equation}

To obtain the analogue of \eqref{eq:critical-euclidean-form} on
$N_{\tau,a}$, we first compare the Gram matrices associated with
the orthogonality conditions on $\V_\varepsilon^d$ and $\R^d$. For this purpose,
set $(b_0,\ldots,b_{d+1})=(w,\partial_\tau w,\nabla_a w)$,
$(g_0,\ldots,g_{d+1})=(q,\partial_\tau q,\nabla_a q)$ and
$H_{ij}=(b_i,b_j)_\varepsilon$. By $b=R_\varepsilon q$ and \eqref{eq:critical-quadrature},
\[
 \max_{0\le i,j\le d+1}\ \sup_{\tau\in K,\,a\in\R^d}
 |H_{ij}-(g_i,g_j)_2|\rightarrow0\qquad\text{as }\eta\rightarrow0^+ .
\]
The $g_i$ are nonzero and pairwise orthogonal by parity about $a$ and
$(q,\partial_\tau q)_2=\tfrac12\partial_\tau\|q\|_2^2=0$.
Since $\tau\in K$ and $\|g_i\|_2$ is independent of $a$, we obtain
\begin{equation}\label{eq:critical-gram}
 c_d|t|^2\le t^\top Ht\le C_d|t|^2
 \qquad(t\in\R^{d+2}).
\end{equation}
Moreover, by \eqref{eq:critical-profile-decay} and \eqref{eq:critical-quadrature},
$\max_{0\le i\le d+1}\|\partial_{\tau,a}^\gamma b_i\|_\varepsilon\le C_{d,\gamma}$
for every multi-index $\gamma$.

Letting $\mathcal F(v)=E_\varepsilon(\Phi_{\tau,a}(v))$ and differentiating
\eqref{eq:critical-chart} at $v=0$, we obtain, for $v\in N_{\tau,a}$,
\begin{equation}\label{eq:critical-normal-form}
 \mathcal F''(0)[v,v]=A_\varepsilon(v)+\lambda_w M_\varepsilon(v)-(p-1)\int_{\V_\varepsilon^d}w^{p-2}v^2\,dm_{\V_\varepsilon^d},
 \qquad \lambda_w=\frac{B_\varepsilon(w)-A_\varepsilon(w)}{m}=\tau+O_d(\eta).
\end{equation}
Indeed, for $\mathcal R=J_{\tau,\varepsilon}'(b)$ and
$\alpha=(m/M_\varepsilon(b))^{1/2}=1+O_d(\eta)$, we have
\[
 \lambda_w-\tau=\frac{(\alpha^{p-2}-1)B_\varepsilon(b)-\mathcal R[b]}{M_\varepsilon(b)}
             =O_d(\eta)
\]
by \eqref{eq:critical-action} and \eqref{eq:critical-residual}.
We claim that $\mathcal F''(0)[v,v]\ge c_d\|v\|_\varepsilon^2$ on $N_{\tau,a}$
for all sufficiently small $\eta$. Otherwise, taking
$\eta_n=|\delta_n|+\varepsilon_n^2\rightarrow0^+$ as $n\rightarrow\infty$
and denoting by $\mathcal F_n,w_n,\lambda_{w_n}$ the values of $\mathcal F,w,\lambda_w$ at
$(\varepsilon_n,\delta_n,\tau_n,a_n)$, we could find
\[
 v_n\in N_{\tau_n,a_n},\qquad \|v_n\|_{\varepsilon_n}=1,\qquad
 \mathcal F_n''(0)[v_n,v_n]\le1/n .
\]
Translating $v_n$ and $w_{\tau_n,a_n}$ by the same vector in
$\V_{\varepsilon_n}^d$, we may assume $a_n\in[0,\varepsilon_n)^d$.
For $R>0$, let $\Omega_R=B_R(0)\times\{1,\ldots,d\}\times(0,1)$.
By \eqref{eq:extension-l2} and the compact embedding
$H^1(B_R(0))\hookrightarrow L^2(B_R(0))$, we obtain along a subsequence,
as $n\rightarrow\infty$,
\[
 \tau_n\rightarrow\tau_0\in K,\qquad
 \hat{\mathcal A}_{\varepsilon_n}v_n\rightharpoonup v\quad\text{in }H^1(\R^d),\qquad
 U_{\varepsilon_n}v_n\rightarrow v\quad\text{in }L^2(\Omega_R)\quad(R>0).
\]
Let $b_{i,n}$ denote $b_i$ at $(\varepsilon_n,\delta_n,\tau_n,a_n)$.
Since $a_n\rightarrow0$ as $n\rightarrow\infty$, by
\eqref{eq:critical-action} and \eqref{eq:critical-quadrature} we obtain,
with $q=q_{\tau_0,0}$, uniformly on $\Omega_R$ for each $R>0$ as $n\rightarrow\infty$,
\[
 U_{\varepsilon_n}b_{0,n}\rightarrow q,\qquad
 U_{\varepsilon_n}b_{1,n}\rightarrow\partial_\tau q,\qquad
 U_{\varepsilon_n}b_{j+1,n}\rightarrow\partial_{a_j}q\quad(1\le j\le d).
\]
By \eqref{eq:critical-profile-decay},
$|U_{\varepsilon_n}b_{i,n}(x,j,t)|\le C_de^{-c_d|x|}$ for $0\le i\le d+1$.
Thus, by \eqref{eq:power-product} and $(v_n,b_{i,n})_{\varepsilon_n}=0$,
\[
 (v,q)_2=(v,\partial_\tau q)_2=(v,\partial_{a_j}q)_2=0
 \qquad(1\le j\le d).
\]
Moreover, since $w_n=b_{0,n}$ and $\|U_{\varepsilon_n}v_n\|_{L^2(\Omega)}\le1$,
for every $R>0$ we have
\begin{equation}\label{eq:weighted-outside}
 \big\|(U_{\varepsilon_n}w_n)^{(p-2)/2}U_{\varepsilon_n}v_n\big\|_{L^2(\Omega\setminus\Omega_R)}^2
 \le C_de^{-c_dR}\|U_{\varepsilon_n}v_n\|_{L^2(\Omega)}^2\le C_de^{-c_dR}.
\end{equation}
Thus, by \eqref{eq:power-product} and \eqref{eq:weighted-outside}, letting
first $n\rightarrow\infty$ and then $R\rightarrow\infty$, we obtain
\[
 \int_{\V_{\varepsilon_n}^d}w_n^{p-2}v_n^2\,dm_{\V_{\varepsilon_n}^d}
 \rightarrow\int_{\R^d}q_{\tau_0,0}^{p-2}v^2\,dx
 \qquad\text{as }n\rightarrow\infty .
\]
By Lemma~\ref{lem:kinetic}, \eqref{eq:extension-l2} and
$\lambda_{w_n}\rightarrow\tau_0>0$ as $n\rightarrow\infty$,
\[
 \|\nabla v\|_2^2+\tau_0\|v\|_2^2
 \le\liminf_{n\rightarrow\infty}
 \big(A_{\varepsilon_n}(v_n)+\lambda_{w_n} M_{\varepsilon_n}(v_n)\big).
\]
Hence, by \eqref{eq:critical-euclidean-form} and
\eqref{eq:critical-normal-form}, we obtain
\[
 c_d\|v\|_{H^1}^2\le\langle L_{\tau_0,0}v,v\rangle
 \le\liminf_{n\rightarrow\infty}\mathcal F_n''(0)[v_n,v_n]\le0 .
\]
With $v=0$, \eqref{eq:critical-normal-form} gives
\[
 0<\min\{1,(\min K)/2\}\le\liminf_{n\rightarrow\infty}
 \big(A_{\varepsilon_n}(v_n)+\lambda_{w_n} M_{\varepsilon_n}(v_n)\big)
 =\liminf_{n\rightarrow\infty}\mathcal F_n''(0)[v_n,v_n]\le0 .
\]
This contradiction gives $\mathcal F''(0)[v,v]\ge c_d\|v\|_\varepsilon^2$ on $N_{\tau,a}$.
Hence, by the Lax--Milgram theorem, $\mathcal F''(0)$ maps $N_{\tau,a}$
isomorphically onto its dual and $\|\mathcal F''(0)^{-1}\|\le1/c_d$.

To find a critical point of $\mathcal F$ near $0$, set $\gamma=\min\{1,p-2\}$ and
\[
 \mathcal T(v)=v-\mathcal F''(0)^{-1}\mathcal F'(v),\qquad v\in N_{\tau,a},\quad M_\varepsilon(v)<m.
\]
Since $(b,z)_\varepsilon=0$ for $z\in N_{\tau,a}$, we have
\[
 \mathcal F'(0)[z]=\alpha\mathcal R[z]+(\alpha-\alpha^{p-1})(b^{p-1},z)_\varepsilon .
\]
Thus \eqref{eq:critical-residual} and $|\alpha-1|\le C_d\eta$
give $\|\mathcal F'(0)\|\le C_d\eta$. By \eqref{eq:hessian-continuity}
and \eqref{eq:critical-chart}, for $\|v\|_\varepsilon\le r$ and $r=r(d)>0$
sufficiently small,
\[
 \|D\mathcal T(v)\|
 \le c_d^{-1}\|\mathcal F''(v)-\mathcal F''(0)\|
 \le C_d(\|v\|_\varepsilon^\gamma+\|v\|_\varepsilon)\le\tfrac12 .
\]
Consequently, after decreasing $c_d$ if necessary,
\begin{equation}\label{eq:critical-contraction}
 \sup_{\|v\|_\varepsilon\le r}\|\mathcal T(v)\|_\varepsilon\le C_d\eta+r/2,\qquad
 \mathcal F''(v)[z,z]\ge c_d\|z\|_\varepsilon^2
 \quad(\|v\|_\varepsilon\le r,\ z\in N_{\tau,a}).
\end{equation}
For $C_d\eta<r/2$, the contraction mapping theorem gives the unique
critical point $v_{\tau,a}$ in this ball, with $\|v_{\tau,a}\|_\varepsilon\le2C_d\eta$.
For $z=v-v_{\tau,a}$, we have $\mathcal F'(v_{\tau,a})=0$ and
\[
 \mathcal F(v)-\mathcal F(v_{\tau,a})
 =\int_0^1(1-s)\mathcal F''(v_{\tau,a}+sz)[z,z]\,ds
 \ge \tfrac12 c_d\|z\|_\varepsilon^2,
\]
which gives \eqref{eq:critical-excess} after decreasing $c_d$.

To prove \textup{(ii)}, we first observe that the space $N_{\tau,a}$
depends on $(\tau,a)$. In order to apply the implicit function theorem
on a fixed space, we fix $(\tau_0,a_0)\in K\times\R^d$ and consider
the projections onto $N_{\tau,a}$ and $N_{\tau_0,a_0}$ given by
\[
 P=\Pi_{\tau,a},\quad P_0=\Pi_{\tau_0,a_0},\qquad
 \Pi_{\tau,a}z=z-\sum_{i,j=0}^{d+1}b_i(H^{-1})_{ij}(b_j,z)_\varepsilon .
\]
By \eqref{eq:critical-gram} and $\|\partial_{\tau,a}^\gamma b_i\|_\varepsilon\le C_{d,\gamma}$
for $|\gamma|\le1$, we have
$\|P-P_0\|_{\mathcal L(Y_\varepsilon)}\le C_d(|\tau-\tau_0|+|a-a_0|)$.
For $U=PP_0+(I-P)(I-P_0)$, direct multiplication gives
\[
 PU=UP_0,\qquad U-I=(P-P_0)(2P_0-I).
\]
Thus $\|U-I\|_{\mathcal L(Y_\varepsilon)}\le1/2$ for $(\tau,a)$ sufficiently
close to $(\tau_0,a_0)$, so that $U$ is invertible and
\[
 U|_{N_{\tau_0,a_0}}=P|_{N_{\tau_0,a_0}},\qquad U(N_{\tau_0,a_0})=N_{\tau,a}.
\]
For $z\in N_{\tau_0,a_0}$ with $\|Pz\|_\varepsilon<r$, set
\begin{equation}\label{eq:critical-G}
 G(\tau,a,z)=E_\varepsilon(\Phi_{\tau,a}(Pz)),\qquad z_*=U^{-1}v_{\tau,a}.
\end{equation}
By \textup{(i)}, \eqref{eq:critical-contraction} and
$\|Pz\|_\varepsilon=\|Uz\|_\varepsilon\ge\|z\|_\varepsilon/2$ on $N_{\tau_0,a_0}$,
\[
 D_zG(\tau,a,z_*)=0,\qquad
 D_z^2G(\tau,a,z_*)[z,z]\ge c_d\|Pz\|_\varepsilon^2\ge\tfrac{c_d}{4}\|z\|_\varepsilon^2 .
\]
Hence, by the implicit function theorem, $z_*$ and
$F(\tau,a)=G(\tau,a,z_*)$ are of class $C^1$ in $(\tau,a)$.
Moreover, by \eqref{eq:critical-chart}, for $k\in\V_\varepsilon^d$,
\[
 w_{\tau,a+k}=T_kw_{\tau,a},\qquad N_{\tau,a+k}=T_kN_{\tau,a},\qquad
 \Phi_{\tau,a+k}(T_kv)=T_k\Phi_{\tau,a}(v).
\]
Since $E_\varepsilon(T_ku)=E_\varepsilon(u)$ and $\|T_kv\|_\varepsilon=\|v\|_\varepsilon$, the uniqueness
in \textup{(i)} implies $v_{\tau,a+k}=T_kv_{\tau,a}$ and
$F(\tau,a+k)=F(\tau,a)$.

To prove \eqref{eq:critical-value} and \eqref{eq:critical-derivative},
let $\alpha=(m/M_\varepsilon(b))^{1/2}$. By \eqref{eq:critical-action},
\eqref{eq:critical-sum} and $\|Q_*\|_p^p=pT/2=T+\mu_*$, we obtain
\begin{equation}\label{eq:critical-g-zero}
 \begin{aligned}
 G(\tau,a,0)&=\alpha^2 E_\varepsilon(b)+(\alpha^2-\alpha^p)B_\varepsilon(b)/p\\
 &=\frac{\delta\tau}{2}-\frac{\varepsilon^2\tau^2D_1}{24}+O_d(\eta^2),
 \end{aligned}
\end{equation}
where, for $j=0,1$,
\begin{equation}\label{eq:critical-g-terms}
 \left|\partial_\tau^j\!\left(\alpha^2-1+\delta/\mu_*\right)\right|\le C_d\varepsilon^4,
 \qquad
 \left|\partial_\tau^j\!\left(B_\varepsilon(b)-\tau\|Q_*\|_p^p\right)\right|\le C_d\varepsilon^2 .
\end{equation}
Differentiating the first equality in \eqref{eq:critical-g-zero}
with respect to $\tau$ and using \eqref{eq:critical-action} and
\eqref{eq:critical-g-terms}, we obtain
\[
 \partial_\tau G(\tau,a,0)
 =\alpha^2\partial_\tau E_\varepsilon(b)
 +\frac{\alpha^2-\alpha^p}{p}\partial_\tau B_\varepsilon(b)+O_d(\varepsilon^4)
 =\frac\delta2-\frac{\varepsilon^2\tau D_1}{12}+O_d(\eta^2).
\]
For $G(z)=G(\tau,a,z)$ we have $D_zG(z_*)=0$ and
$\|D_z^2G\|\le C_d$ near $0$. Thus, by Taylor's formula,
\[
 |F(\tau,a)-G(0)|\le C_d\|z_*\|_\varepsilon^2
 \le 4C_d\|v_{\tau,a}\|_\varepsilon^2\le C'_d\eta^2,
\]
which together with \eqref{eq:critical-g-zero} proves \eqref{eq:critical-value}.

By \eqref{eq:critical-chart} and $(b,\Pi_{\tau,a}z)_\varepsilon=0$, we have
\[
 D_zG(0)[z]=\alpha\mathcal R[\Pi_{\tau,a}z]
       +(\alpha-\alpha^{p-1})(b^{p-1},\Pi_{\tau,a}z)_\varepsilon,
\]
so $|\alpha-1|\le C_d\eta$, $|\partial_\tau\alpha|\le C_d\varepsilon^4$ and
\eqref{eq:critical-residual} give $\|\partial_\tau D_zG(0)\|\le C_d\eta$.
Applying \eqref{eq:hessian-continuity} and differentiating \eqref{eq:critical-chart},
we obtain
\[
 \|D_z\partial_\tau G(z)-D_z\partial_\tau G(0)\|
 \le C_d(\|z\|_\varepsilon^\gamma+\|z\|_\varepsilon).
\]
Using $D_zG(z_*)=0$ and $\|z_*\|_\varepsilon\le C_d\eta$, we conclude that
\begin{equation}\label{eq:critical-integrate}
 |\partial_\tau F-\partial_\tau G(0)|
 \le \int_0^1\|D_z\partial_\tau G(sz_*)\|\,\|z_*\|_\varepsilon\,ds
 \le C_d(\eta^2+\eta^{1+\gamma}),
\end{equation}
which proves \eqref{eq:critical-derivative}.

Finally, to prove \textup{(iii)}, write $\xi=(\tau,a)$ and set
$\Psi(u,\xi)=((u,\partial_{\xi_i}w_\xi)_\varepsilon)_{i=1}^{d+1}$.
For $\xi_0=(\tau_0,a_0)$, differentiating $M_\varepsilon(w_\xi)=m$ gives
\[
 \Psi(w_{\xi_0},\xi_0)=0,\qquad
 -D_\xi\Psi(w_{\xi_0},\xi_0)
 =\big(H_{ij}(\xi_0)\big)_{1\le i,j\le d+1}=:B .
\]
By \eqref{eq:critical-gram} and $\|\partial_{\tau,a}^\gamma w_{\tau,a}\|_\varepsilon
\le C_d$ for $|\gamma|\le3$, we have $\|B^{-1}\|\le C_d$ and
\[
 \begin{aligned}
 |\Psi(u,\xi_0)|&\le C_d\|u-w_{\xi_0}\|_\varepsilon,\\
 \|D_\xi\Psi(u,\xi)+B\|&\le C_d\big(\|u-w_{\xi_0}\|_\varepsilon+|\xi-\xi_0|\big).
 \end{aligned}
\]
For $\tau_0$ in a compact subinterval $K_0$ of $K^\circ$, we may thus
choose $r_0,r_1>0$, depending only on $d,K_0$, so that
for $\|u-w_{\xi_0}\|_\varepsilon<r_1$,
\[
 |B^{-1}\Psi(u,\xi_0)|\le r_0/2,\qquad
 \sup_{|\xi-\xi_0|\le r_0}\|I+B^{-1}D_\xi\Psi(u,\xi)\|\le 1/2 .
\]
Hence $\xi\mapsto\xi+B^{-1}\Psi(u,\xi)$ is a contraction of
$\overline B_{r_0}(\xi_0)$ into itself, and its unique fixed point
satisfies $|\xi-\xi_0|\le2|B^{-1}\Psi(u,\xi_0)|$.
By the implicit function theorem, $\xi$ is a $C^1$ function of $u$.
For $u\in H^1_m(\V_\varepsilon^d)$, taking $r_1$ smaller if necessary,
we have $(u,w_\xi)_\varepsilon>0$. Thus, by $\Psi(u,\xi)=0$ and
\eqref{eq:critical-chart},
\[
 v=u-\frac{(u,w_\xi)_\varepsilon}{m}w_\xi\in N_{\tau,a},\qquad
 u=\Phi_{\tau,a}(v),\qquad
 |\xi-\xi_0|+\|v\|_\varepsilon\le C_d\|u-w_{\xi_0}\|_\varepsilon .
\]

It remains to prove the uniqueness of the representation in
\eqref{eq:critical-chart} for $\tau\in K_0$ and $\|v\|_\varepsilon$ sufficiently
small. Suppose, by contradiction, that for each $n$ there exists
$u_n\in H^1_{\mu_*-\delta_n}(\V_{\varepsilon_n}^d)$ admitting two different representations
\[
 u_n=\Phi_{\xi_n}(v_n)=\Phi_{\widetilde\xi_n}(\widetilde v_n),
 \qquad \xi_n=(\tau_n,a_n),\quad
 \widetilde\xi_n=(\widetilde\tau_n,\widetilde a_n),
\]
where $\tau_n,\widetilde\tau_n\in K_0$ and
$|\delta_n|+\varepsilon_n^2+\|v_n\|_{\varepsilon_n}+\|\widetilde v_n\|_{\varepsilon_n}\rightarrow0$
as $n\rightarrow\infty$. By \eqref{eq:critical-action},
\eqref{eq:critical-sum} and \eqref{eq:critical-chart}, we have
\[
 \|u_n-w_{\xi_n}\|_{\varepsilon_n}+\|u_n-w_{\widetilde\xi_n}\|_{\varepsilon_n}
 \le C_d(\|v_n\|_{\varepsilon_n}+\|\widetilde v_n\|_{\varepsilon_n})
 \rightarrow0\qquad\text{as }n\rightarrow\infty .
\]
Hence, by \eqref{eq:critical-profile-decay}, as $n\rightarrow\infty$,
\[
 \mu_*+o(1)=\mu_*-\delta_n-\tfrac12M_{\varepsilon_n}(w_{\xi_n}-w_{\widetilde\xi_n})
 =(w_{\xi_n},w_{\widetilde\xi_n})_{\varepsilon_n}
 \le C_de^{-c_d|a_n-\widetilde a_n|}.
\]
Thus $|a_n-\widetilde a_n|\le C_d$. Moreover, by translation invariance
of the $L^2$-norm, Lemma~\ref{lem:l2-extension}, \eqref{eq:critical-action}
and \eqref{eq:critical-interpolation},
\[
 \begin{aligned}
 \|q_{\tau_n,0}-q_{\widetilde\tau_n,\widetilde a_n-a_n}\|_2
 &=\|q_{\tau_n,a_n}-q_{\widetilde\tau_n,\widetilde a_n}\|_2\\
 &\le C_d\big(\|w_{\xi_n}-w_{\widetilde\xi_n}\|_{\varepsilon_n}+\varepsilon_n+|\delta_n|\big)
 \rightarrow0\qquad\text{as }n\rightarrow\infty .
 \end{aligned}
\]
Since $K_0$ is compact and $(\widetilde a_n-a_n)$ is bounded, the
continuity and injectivity of $(\tau,a)\mapsto q_{\tau,a}$ give
$|\xi_n-\widetilde\xi_n|\rightarrow0$ as $n\rightarrow\infty$.
Thus, for all sufficiently large $n$, both $\xi_n$ and $\widetilde\xi_n$
solve $\Psi(u_n,\xi)=0$ in $\overline B_{r_0}(\xi_n)$.
By uniqueness, $\xi_n=\widetilde\xi_n$ and hence $v_n=\widetilde v_n$,
a contradiction.
This completes the proof.
\end{proof}

\subsection{Existence and singular limit of normalized solutions}
\label{subsec:critical-attainment}
In this subsection, we prove Theorem~\ref{thm:critical-lattice}.
For $\delta=\mu_*-m>0$, we take $\theta=(\delta/D_1)^{1/2}$ so
that $\delta\tau/2-\theta^2\tau^2D_1/24
=\delta(\tau/2-\tau^2/24)$ in \eqref{eq:critical-value}.
By \eqref{eq:mesh-scaling}, it suffices to prove \textup{(i)} on
$\V_\theta^d$.

In order to compare the mountain-pass levels of $E_\theta$ and
$F$, we shall apply Lemma~\ref{lem:critical-reduction}\textup{(iii)}
to a suitable part of each of the paths considered below.
For this purpose, we first
give a sufficient condition for a nonnegative function $f$ to admit
the representation in \eqref{eq:critical-chart}. Moreover, since
$A_{\R^d}(q_{\tau,a})=\tau T$, we estimate the difference between
$\tau$ and $A_\theta(f)/T$.

\begin{lemma}\label{lem:critical-crossing}
Let $\delta_n\rightarrow0^+$ as $n\rightarrow\infty$,
$\theta_n=(\delta_n/D_1)^{1/2}$ and
$0\le f_n\in H^1_{\mu_*-\delta_n}(\V_{\theta_n}^d)$. If
\[
 5/2\le A_{\theta_n}(f_n)/T\le19/2,\qquad
 E_{\theta_n}(f_n)\le C_0\delta_n
\]
for some $C_0>0$ independent of $n$, then for all sufficiently large $n$
there exist $\tau_n\in K^\circ$, $a_n\in\R^d$ and $v_n\in N_{\tau_n,a_n}$
such that $f_n=\Phi_{\tau_n,a_n}(v_n)$ and
\[
 \|v_n\|_{\theta_n}
 +|\tau_n-A_{\theta_n}(f_n)/T|\rightarrow0
 \qquad\text{as }n\rightarrow\infty .
\]
\end{lemma}

\begin{proof}
Given any subsequence of $(f_n)$, we may pass to a further subsequence
such that
\[
 A_{\theta_n}(f_n)/T\rightarrow\tau_0\in[5/2,19/2]
 \qquad\text{as }n\rightarrow\infty .
\]
Writing $g_n=\hat{\mathcal A}_{\theta_n}f_n$, we obtain from Lemmas~\ref{lem:kinetic}
and~\ref{lem:power-comparison} that $\|g_n\|_2^2\rightarrow\mu_*$
as $n\rightarrow\infty$. Since
$B_{\theta_n}(f_n)=pA_{\theta_n}(f_n)/2-pE_{\theta_n}(f_n)$
and $E_{\theta_n}(f_n)\le C_0\delta_n$, the sharp
Gagliardo--Nirenberg inequality \eqref{eq:critical-sharp} on $\R^d$ gives
\[
 \frac p2 A_{\theta_n}(f_n)-o(1)
 \le\|g_n\|_p^p
 \le\frac p2\left(\frac{\|g_n\|_2^2}{\mu_*}\right)^{2/d}
       \|\nabla g_n\|_2^2
 \le\frac p2 A_{\theta_n}(f_n)+o(1).
\]
Since $g_n\ge0$ and, as $n\rightarrow\infty$,
\[
 \|g_n\|_2^2\rightarrow\mu_*,\qquad
 \|\nabla g_n\|_2^2\rightarrow\tau_0 T,\qquad
 \|g_n\|_p^p\rightarrow p\tau_0T/2,
\]
by \cite[Theorems~1.1 and~3.5]{Frank}, after passing to a further
subsequence, there exist $b_n,t_n>0$ and $x_n\in\R^d$ such that
\[
 \|g_n-b_nq_{t_n,x_n}\|_{H^1(\R^d)}\rightarrow 0
 \qquad\text{as }n\rightarrow\infty .
\]
Since, as $n\rightarrow\infty$,
\[
 b_n^2\mu_*\rightarrow\mu_*,\qquad b_n^2t_n T\rightarrow\tau_0T,
\]
we have $b_n\rightarrow1$ and $t_n\rightarrow\tau_0$ as $n\rightarrow\infty$.
Thus,
$\|g_n-q_{\tau_0,x_n}\|_{H^1(\R^d)}\rightarrow0$ as $n\rightarrow\infty$.
Choosing $y_n\in\V_{\theta_n}^d$ with
$|y_n-x_n|\le\sqrt d\,\theta_n$ and using continuity of translations
in $H^1(\R^d)$, we obtain
\[
 \|g_n-q_n\|_{H^1(\R^d)}\rightarrow0\quad\text{as }n\rightarrow\infty,
 \qquad q_n(x)=q_{\tau_0,y_n}(x).
\]
For $z_n=f_n-R_{\theta_n}q_n$, by \eqref{eq:reverse-extension}
on $\V_{\theta_n}^d$ and \eqref{eq:critical-interpolation}, we have
\[
 \|z_n\|_{\theta_n}\le C_d\|\hat{\mathcal A}_{\theta_n}z_n\|_{H^1(\R^d)}
 \le C_d\big(\|g_n-q_n\|_{H^1(\R^d)}+\theta_n\big)
 \rightarrow0\qquad\text{as }n\rightarrow\infty .
\]
By \eqref{eq:critical-action},
$\|w_{\tau_0,y_n}-R_{\theta_n}q_n\|_{\theta_n}
\le C_d(\theta_n^4+|\delta_n|)$. Since $A_{\theta_n}(f_n)/T\rightarrow\tau_0$
as $n\rightarrow\infty$, by Lemma~\ref{lem:critical-reduction}\textup{(iii)}
we may write $f_n=\Phi_{\tau_n,a_n}(v_n)$ with
\[
 \|v_n\|_{\theta_n}
 +|\tau_n-A_{\theta_n}(f_n)/T|\rightarrow0
 \qquad\text{as }n\rightarrow\infty
\]
along this subsequence. If the conclusion failed, there would exist
$c>0$ and a subsequence along which no representation
$f_n=\Phi_{\tau_n,a_n}(v_n)$ satisfies
$\|v_n\|_{\theta_n}+|\tau_n-A_{\theta_n}(f_n)/T|<c$.
Applying the preceding argument to this subsequence gives a contradiction.
This completes the proof.
\end{proof}

We are now in a position to prove Theorem~\ref{thm:critical-lattice}.\par\nopagebreak
\begin{proof}[Proof of Theorem~\ref{thm:critical-lattice}]
To prove \textup{(i)}, we first establish the existence of a positive
energy ground state. Taking
$b=R_\varepsilon Q_*$ and $\alpha=(\mu_*/M_\varepsilon(b))^{1/2}$, by
\eqref{eq:critical-action} and \eqref{eq:critical-sum} we have
$\alpha=1+O_d(\varepsilon^4)$ and $B_\varepsilon(b)=O_d(1)$ as $\varepsilon\rightarrow0$. Hence
\begin{equation}\label{eq:lattice-negative}
 \mathcal E_\varepsilon(\mu_*)\le E_\varepsilon(\alpha b)
 =\alpha^2E_\varepsilon(b)+\frac{\alpha^2-\alpha^p}{p}B_\varepsilon(b)
 =-\frac{\varepsilon^2D_1}{24}+O_d(\varepsilon^4)
 \quad\text{as }\varepsilon\rightarrow0 .
\end{equation}
Since $\mathcal E_1(\mu_*)=\varepsilon^2\mathcal E_\varepsilon(\mu_*)<0$ for small $\varepsilon>0$
by \eqref{eq:mesh-scaling} and \eqref{eq:lattice-negative},
Lemma~\ref{lem:critical-minimizers} gives
a positive energy ground state $g_\varepsilon$ with $E_\varepsilon(g_\varepsilon)<0$ for every $\varepsilon>0$ and
every $m<\mu_*$ sufficiently close to $\mu_*$.

We next prove the existence of a positive normalized mountain-pass
solution at the same mass. Since $F$ is $\V_\theta^d$-periodic
in $a$ by Lemma~\ref{lem:critical-reduction}\textup{(ii)}, we may
regard $F$ as a function on
\[
 P=[3,9]\times(\R^d/\V_\theta^d).
\]
In order to compare the mountain-pass level of $E_\theta$ on
$H^1_m(\V_\theta^d)$ with that of $F$ on $P$, we set
\begin{equation}\label{eq:critical-paths}
 \begin{aligned}
 c_m&=\inf_{\substack{\gamma\in C([0,1],H^1_m(\V_\theta^d))\\
          \gamma(0)=w_{2,0},\ \gamma(1)=w_{10,0}}}
            \max_{s\in[0,1]}E_\theta(\gamma(s)),\\
 L_m&=\inf_{\substack{\xi=(\tau,a)\in C([0,1],P)\\
               \tau(0)=3,\ \tau(1)=9}}
            \max_{s\in[0,1]}F(\xi(s)).
 \end{aligned}
\end{equation}
By \eqref{eq:critical-value} and $\theta^2D_1=\delta$,
\begin{equation}\label{eq:critical-caps}
 \frac{F(\tau,a)}{\delta}=\frac{\tau}{2}-\frac{\tau^2}{24}+O_d(\delta)
 =\frac32-\frac{(\tau-6)^2}{24}+O_d(\delta)
 \qquad(2\le\tau\le10).
\end{equation}
Every path defining $L_m$ crosses $\tau=6$, while $s\mapsto(3+6s,0)$
is admissible, so that
\[
 \min_a F(6,a)\le L_m\le\max_{3\le\tau\le9}F(\tau,0).
\]
By \eqref{eq:critical-caps}, we obtain
\begin{equation}\label{eq:lattice-reduced-level}
 \frac{L_m}{\delta}=\frac32+O_d(\delta),\qquad
 \max_{\partial P}\frac{F}{\delta}=\frac98+O_d(\delta).
\end{equation}
Fix $\delta>0$ so small that $\max_{\partial P}F<L_m$ and suppose
that $F$ has no critical point at level $L_m$. By the compactness of
$P$, there exist $t,b>0$, depending on $d$ and $\delta$, such that
\[
 \{|F-L_m|\le2t\}\subset P^\circ,\qquad
 |\nabla F|\ge b\quad\text{on }\{|F-L_m|\le2t\}.
\]
By a partition of unity, choose a smooth vector field $V$ on $P$
such that $V=0$ for $|F-L_m|\ge2t$, $\nabla F\cdot V\le0$ on $P$
and $\nabla F\cdot V\le-1$ for $|F-L_m|\le t$.
The flow $\Psi_s$ of $V$ satisfies
\begin{equation}\label{eq:critical-deformation}
 \Psi_{2t}|_{\partial P}=\mathrm{id},\qquad
 \Psi_{2t}(\{F\le L_m+t\})\subset\{F\le L_m-t\},
\end{equation}
so that, for an admissible path $\xi$ with $\max_s F(\xi(s))<L_m+t$,
\[
 L_m\le\max_s F(\Psi_{2t}(\xi(s)))\le L_m-t .
\]
Thus there exists $(\tau,a)\in P^\circ$ such that
\begin{equation}\label{eq:lattice-critical-point}
 \nabla F(\tau,a)=0,\qquad F(\tau,a)=L_m .
\end{equation}

To prove $c_m\le L_m$, let $\xi=(\tau,a)$ be admissible for $L_m$
in \eqref{eq:critical-paths}. Taking a continuous lift of $a$ to $\R^d$, set
\[
 u(s)=\Phi_{\tau(s),a(s)}(v_{\tau(s),a(s)}),\qquad
 E_\theta(u(s))=F(\xi(s))\quad(0\le s\le1).
\]
To join $u(0)$ to $w_{2,0}$ and $u(1)$ to $w_{10,0}$, we first
vary $(\tau,a)$ along the following curves, with $0\le t\le1$,
\[
 (3,(1-t)a(0)),\quad (3-t,0),\qquad
 (9,(1-t)a(1)),\quad (9+t,0).
\]
By \eqref{eq:critical-caps} and \eqref{eq:lattice-reduced-level},
\begin{equation}\label{eq:critical-join}
 \max_{\tau\in[2,3]\cup[9,10],\,a\in\R^d} F(\tau,a)
 \le9\delta/8+C_d\delta^2<L_m .
\end{equation}
It remains to join $\Phi_{\tau,0}(v_{\tau,0})$ to $w_{\tau,0}$ for
$\tau=2,10$. Since $\mathcal F=E_\theta\circ\Phi_{\tau,0}$ satisfies
$\mathcal F'(v_{\tau,0})=0$ and $\sup_{\|v\|_\theta\le r}\|\mathcal F''(v)\|\le C_d$
by \eqref{eq:hessian-continuity} and \eqref{eq:critical-chart}, Taylor's formula gives
\begin{equation}\label{eq:critical-endpoints}
 \max_{0\le s\le1}E_\theta(\Phi_{\tau,0}(sv_{\tau,0}))
 \le F(\tau,0)+C_d\|v_{\tau,0}\|_\theta^2
 \le 5\delta/6+C_d\delta^2<L_m .
\end{equation}
By \eqref{eq:critical-join} and \eqref{eq:critical-endpoints},
the resulting path $\gamma$ from $w_{2,0}$ to $w_{10,0}$ satisfies
\[
 c_m\le\max_{0\le s\le1}E_\theta(\gamma(s))
     =\max_{0\le s\le1}F(\xi(s)),
\]
which gives $c_m\le L_m$ upon taking the infimum over $\xi$.

To prove the reverse inequality, suppose, by contradiction, that
$c_m<L_m$ along a sequence $\delta\rightarrow0^+$. Then, by
\eqref{eq:critical-paths}, we may choose a path $\gamma$ such that
\[
 \gamma(0)=w_{2,0},\qquad \gamma(1)=w_{10,0},\qquad
 \max_{s\in[0,1]} E_\theta(\gamma(s))<L_m .
\]
Since $u\mapsto|u|$ is continuous in $Y_\theta$ for fixed
$\theta>0$ and $E_\theta(|u|)\le E_\theta(u)$, we may
replace $\gamma(s)$ by $|\gamma(s)|$ without changing the endpoints.

For $k(s)=A_\theta(\gamma(s))/T$, by \eqref{eq:critical-action}
and \eqref{eq:critical-sum} we have $k(0)\rightarrow2$ and
$k(1)\rightarrow10$ as $\delta\rightarrow0^+$. Thus, for small
$\delta>0$, there exist $s_0<s_1$ such that
\[
 k(s_0)=5/2,\qquad k(s_1)=19/2,\qquad
 5/2\le k(s)\le19/2\quad(s_0\le s\le s_1).
\]
Since $E_\theta(\gamma(s))<L_m\le 2\delta$ for all sufficiently
small $\delta>0$ by \eqref{eq:lattice-reduced-level}, we may apply
Lemma~\ref{lem:critical-crossing} to any sequence of points $\gamma(s)$
with $s\in[s_0,s_1]$. Thus, for all sufficiently small $\delta>0$ and
every $s\in[s_0,s_1]$, we may write
\[
 \gamma(s)=\Phi_{\tau(s),a(s)}(v(s)),\qquad 2<\tau(s)<10,
\]
with $\|v(s)\|_\theta$ sufficiently small. By Lemma~\ref{lem:critical-reduction}\textup{(iii)}
with $K_0=[2,10]$, the parameters $\tau(s)$, $a(s)$ and $v(s)$
are uniquely determined and depend continuously on
$s\in[s_0,s_1]$. Moreover,
\begin{equation}\label{eq:critical-path-coordinates}
 \sup_{s_0\le s\le s_1}\big(\|v(s)\|_\theta+|\tau(s)-k(s)|\big)
 \rightarrow0\qquad\text{as }\delta\rightarrow0^+ .
\end{equation}
Indeed, if \eqref{eq:critical-path-coordinates} failed, applying
Lemma~\ref{lem:critical-crossing} at points attaining the supremum
would give two different representations of the same function,
contrary to the uniqueness proved above.
Since $\tau(s_0)<3$ and $\tau(s_1)>9$ for small $\delta$, set
\begin{equation}\label{eq:critical-times}
 s_3=\min\{s\in[s_0,s_1]:\tau(s)=9\},\qquad
 s_2=\max\{s\in[s_0,s_3]:\tau(s)=3\}.
\end{equation}
Since $3\le\tau(s)\le9$ for $s\in[s_2,s_3]$, setting $s(t)=(1-t)s_2+ts_3$,
we obtain an admissible path $t\mapsto(\tau(s(t)),a(s(t))\bmod\V_\theta^d)$
for $L_m$. Thus, by \eqref{eq:critical-excess} and \eqref{eq:critical-paths},
we obtain
\[
 L_m\le\max_{s_2\le s\le s_3}F(\tau(s),a(s))
 \le\max_{0\le s\le1}E_\theta(\gamma(s))<L_m .
\]
Thus $c_m=L_m>0$ for all sufficiently small $\delta>0$.

For $(\tau,a)$ satisfying \eqref{eq:lattice-critical-point}, set
$u=\Phi_{\tau,a}(v_{\tau,a})$. Since
$D_v(E_\theta\circ\Phi_{\tau,a})(v_{\tau,a})=0$ and
$D_{(\tau,a)}F(\tau,a)=0$, Lemma~\ref{lem:critical-reduction}\textup{(iii)}
gives $(E_\theta|_{H^1_m(\V_\theta^d)})'(u)=0$.
Moreover, by Lemma~\ref{lem:critical-reduction}\textup{(i)},
\eqref{eq:critical-chart} and \eqref{eq:critical-normal-form}, we obtain
\begin{equation}\label{eq:lattice-solution-scale}
 \|u-w\|_\theta\le C_d\delta,\qquad
 \lambda=\frac{B_\theta(u)-A_\theta(u)}m=\tau+O_d(\delta)\ge1 .
\end{equation}
Since $0\le u^-\le|u-w|$, \eqref{eq:graph-gn} gives
$B_\theta(u^-)^{1/p}\le C_d\delta$.
Testing \eqref{eq:lattice} with $-u^-$ and using
$(x-y)(y^--x^-)\ge|x^--y^-|^2$ for $x,y\in\R$, we obtain
\[
 \|u^-\|_\theta^2\le B_\theta(u^-)
 \le C_d B_\theta(u^-)^{(p-2)/p}\|u^-\|_\theta^2 .
\]
For small $\delta>0$, $C_d B_\theta(u^-)^{(p-2)/p}<1$, so that
$u\ge0$ and hence $u>0$ by Lemma~\ref{lem:positive}.

To return to the prescribed edge length $\varepsilon>0$, set
$\ell=\theta/\varepsilon$ and
$u_\varepsilon(x)=\ell^{d/2}u(\ell x)$. By \eqref{eq:mesh-scaling}, the map
$\gamma\mapsto\gamma_\varepsilon$ defined by
\begin{equation}\label{eq:critical-path-scaling}
 \gamma_\varepsilon(s)(x)=\ell^{d/2}\gamma(s)(\ell x),\qquad
 \gamma_\varepsilon(i)=\ell^{d/2}w_{2+8i,0}(\ell\,\cdot)\quad(i=0,1)
\end{equation}
is a bijection between the paths defining $c_m$ and those in
$H^1_m(\V_\varepsilon^d)$ joining these endpoints.

Since $p=2+4/d$,
by \eqref{eq:mesh-scaling} and \eqref{eq:rescaled-equation},
$u_\varepsilon$ solves \eqref{eq:lattice} and
\[
 M_\varepsilon(u_\varepsilon)=m,\qquad
 \inf_{\gamma_\varepsilon}\max_s E_\varepsilon(\gamma_\varepsilon(s))
 =\ell^2\inf_\gamma\max_s E_\theta(\gamma(s))
 =\ell^2 c_m=E_\varepsilon(u_\varepsilon)>0 .
\]
Thus $E_\varepsilon(g_\varepsilon)<0<E_\varepsilon(u_\varepsilon)$, so that $g_\varepsilon$ and $u_\varepsilon$ are distinct.
Taking $\delta_d>0$ sufficiently small in terms of $d$ gives \textup{(i)}.

To prove \textup{(ii)}, let $u_n$ be positive solutions of \eqref{eq:lattice}
with masses $m_n$ and Lagrange multipliers $\lambda_n$. Suppose first
that \eqref{eq:lattice-limit-omega} holds with $\omega=1$. For
$\sigma_n=\varepsilon_n/\ell_n\rightarrow0$ as $n\rightarrow\infty$, let
\[
 f_n(x)=\ell_n^{d/2}u_n(y_n+\ell_n x),\qquad x\in\V_{\sigma_n}^d .
\]
By \eqref{eq:mesh-scaling} and \eqref{eq:rescaled-equation},
$f_n$ solves \eqref{eq:lattice} with mass $m_n$ and multiplier
$\ell_n^2\lambda_n$. Moreover, by \eqref{eq:rescaled-extension},
\[
 \hat{\mathcal A}_{\sigma_n}f_n=\ell_n^{d/2}(\hat{\mathcal A}_{\varepsilon_n}u_n)(y_n+\ell_n\,\cdot)
 \rightarrow Q_*\quad\text{in }H^1(\R^d)
 \quad\text{as }n\rightarrow\infty .
\]

Applying \eqref{eq:reverse-extension} and \eqref{eq:critical-interpolation}
with $q_{1,0}=Q_*$, we obtain
\[
 \|f_n-R_{\sigma_n}Q_*\|_{\sigma_n}
 \le C_d\big(\|\hat{\mathcal A}_{\sigma_n}f_n-Q_*\|_{H^1(\R^d)}+\sigma_n\big)
 \rightarrow0\qquad\text{as }n\rightarrow\infty .
\]
Hence, by \eqref{eq:critical-quadrature},
\[
 |\sqrt{m_n}-\sqrt{\mu_*}|
 \le \|f_n-R_{\sigma_n}Q_*\|_{\sigma_n}
    +\big|M_{\sigma_n}(R_{\sigma_n}Q_*)^{1/2}-\sqrt{\mu_*}\big|
 \rightarrow0\qquad\text{as }n\rightarrow\infty .
\]
For $\delta_n=\mu_*-m_n$, by \eqref{eq:critical-action} at $(1,0)$,
\[
 \|w_{1,0}-R_{\sigma_n}Q_*\|_{\sigma_n}
 \le C_d(\sigma_n^4+|\delta_n|)\rightarrow0\qquad\text{as }n\rightarrow\infty .
\]
Let $F_n$ denote $F$ at $\varepsilon=\sigma_n$ and $m=m_n$.
Since $\|f_n-w_{1,0}\|_{\sigma_n}\rightarrow0$ as
$n\rightarrow\infty$ and $f_n$ is a constrained critical point,
Lemma~\ref{lem:critical-reduction}\textup{(i), (iii)} gives
\[
 f_n=\Phi_{\tau_n,a_n}(v_{\tau_n,a_n}),\qquad
 \partial_\tau F_n(\tau_n,a_n)=0,\qquad
 (\tau_n,a_n)\rightarrow(1,0)\quad\text{as }n\rightarrow\infty .
\]
Applying \eqref{eq:critical-derivative} at $(\tau_n,a_n)$, we obtain
\begin{equation}\label{eq:critical-scale-equation}
 \frac{\delta_n}{2}
 =\frac{\sigma_n^2\tau_n D_1}{12}+o(|\delta_n|+\sigma_n^2)
 \qquad\text{as }n\rightarrow\infty .
\end{equation}
Since $\tau_n\rightarrow1$ as $n\rightarrow\infty$,
\eqref{eq:critical-scale-equation} gives, for all sufficiently large $n$,
\[
 \frac{|\delta_n|}{2}\le C_d\sigma_n^2+\frac{|\delta_n|}{4},
 \qquad |\delta_n|\le4C_d\sigma_n^2 .
\]
Dividing \eqref{eq:critical-scale-equation} by $\sigma_n^2/2$
and using $\sigma_n=\varepsilon_n/\ell_n$, we obtain
\begin{equation}\label{eq:critical-deficit}
 \frac{\mu_*-m_n}{(\varepsilon_n/\ell_n)^2}
 =\frac{\tau_nD_1}{6}+o(1)\rightarrow\frac{D_1}{6}>0
 \qquad\text{as }n\rightarrow\infty .
\end{equation}

To treat the general case $\omega>0$, set
$\widetilde\ell_n=\ell_n/\sqrt\omega$. Since
$\omega^{-d/4}q_{\omega,0}(\cdot/\sqrt\omega)=Q_*$, it follows from
\eqref{eq:lattice-limit-omega} that
\[
 \widetilde\ell_n^{d/2}(\hat{\mathcal A}_{\varepsilon_n}u_n)(y_n+\widetilde\ell_n\,\cdot)
 \rightarrow Q_*\quad\text{in }H^1(\R^d)\quad\text{as }n\rightarrow\infty .
\]
Applying \eqref{eq:critical-deficit} with $\widetilde\ell_n$ in place of
$\ell_n$, we have
\[
 \frac{\mu_*-m_n}{(\varepsilon_n/\ell_n)^2}
 =\omega\frac{\mu_*-m_n}{(\varepsilon_n/\widetilde\ell_n)^2}
 \rightarrow\frac{\omega D_1}{6}\qquad\text{as }n\rightarrow\infty ,
\]
which proves \eqref{eq:lattice-mass-omega}. Since $\omega D_1/6>0$
and $\varepsilon_n/\ell_n\rightarrow0$ as $n\rightarrow\infty$,
\eqref{eq:lattice-mass-omega} implies that $m_n\rightarrow\mu_*$
as $n\rightarrow\infty$ and $m_n<\mu_*$ for all sufficiently large $n$.
Thus \eqref{eq:lattice-limit-omega} is impossible at fixed mass, which
proves \textup{(ii)}.

Finally, to prove \textup{(iii)}, suppose that the masses $m_n$
satisfy \eqref{eq:lattice-mass-omega} and set $\delta_n=\mu_*-m_n$.
Then $\delta_n\rightarrow0^+$ as $n\rightarrow\infty$, so that for all
sufficiently large $n$ we may apply the construction in \textup{(i)}
with $m=m_n$ and $\theta=\theta_n=(\delta_n/D_1)^{1/2}$.
Let $F_n$ now denote the reduced functional at mass $m_n$ and edge length
$\theta_n$. By \eqref{eq:lattice-critical-point} and the
$\V_{\theta_n}^d$-periodicity of $F_n$ in $a$, we may choose
$(\tau_n,a_n)$ such that
\[
 \nabla F_n(\tau_n,a_n)=0,\qquad F_n(\tau_n,a_n)=L_{m_n},\qquad
 a_n\in[0,\theta_n)^d.
\]
Hence, by \eqref{eq:critical-caps} and \eqref{eq:lattice-reduced-level},
\begin{equation}\label{eq:critical-selected-scale}
 \frac32-\frac{(\tau_n-6)^2}{24}+O_d(\delta_n)
 =\frac{F_n(\tau_n,a_n)}{\delta_n}
 =\frac{L_{m_n}}{\delta_n}=\frac32+O_d(\delta_n).
\end{equation}
Thus $|\tau_n-6|\le C_d\sqrt{\delta_n}$. Moreover, by
\eqref{eq:lattice-critical-point} and \eqref{eq:lattice-solution-scale},
the corresponding positive solution $U_n$ on $\V_{\theta_n}^d$
and its multiplier $\nu_n$ satisfy
\begin{equation}\label{eq:critical-selected-solution}
 E_{\theta_n}(U_n)=L_{m_n},\qquad
 \|U_n-w_{\tau_n,a_n}\|_{\theta_n}+|\nu_n-\tau_n|\le C_d\delta_n .
\end{equation}
Since $w_{\tau_n,a_n}=(1+O_d(\delta_n))R_{\theta_n}q_{\tau_n,a_n}$
by \eqref{eq:critical-action}, it follows from \eqref{eq:critical-selected-solution},
Lemma~\ref{lem:l2-extension} and \eqref{eq:critical-interpolation} that
\begin{equation}\label{eq:critical-selected-profile}
 \|\hat{\mathcal A}_{\theta_n}U_n-q_{\tau_n,a_n}\|_{H^1(\R^d)}
 \le C_d(\delta_n+\theta_n).
\end{equation}

To return to $\V_{\varepsilon_n}^d$, set $\rho_n=\theta_n/\varepsilon_n$ and
$u_n(x)=\rho_n^{d/2}U_n(\rho_n x)$. By \eqref{eq:mesh-scaling},
\eqref{eq:rescaled-equation} and \eqref{eq:critical-path-scaling},
$u_n$ is a positive normalized mountain-pass solution of mass $m_n$ with
$\lambda_n=\rho_n^2\nu_n$ and $E_{\varepsilon_n}(u_n)=\rho_n^2 L_{m_n}$.
Setting $s_n=\rho_n\ell_n$ and using \eqref{eq:lattice-mass-omega},
\eqref{eq:critical-selected-scale} and \eqref{eq:critical-selected-solution},
we obtain, as $n\rightarrow\infty$,
\begin{equation}\label{eq:critical-return-scale}
 s_n^2=\frac{\delta_n}{D_1(\varepsilon_n/\ell_n)^2}\rightarrow\frac{\omega}{6},
 \qquad s_n^2\tau_n\rightarrow\omega,\qquad
 \frac{a_n}{s_n}\rightarrow0,\qquad
 \ell_n^2\lambda_n=s_n^2\nu_n\rightarrow\omega .
\end{equation}
By \eqref{eq:critical-profile-decay} and the mean value theorem,
\[
 \|q_{\tau,a}-q_{\omega,0}\|_{H^1(\R^d)}
 \le C_{d,\omega}(|\tau-\omega|+|a|)
 \qquad(\omega/2\le\tau\le2\omega).
\]
Since $s_n^{d/2}q_{\tau_n,a_n}(s_n\,\cdot)=q_{s_n^2\tau_n,a_n/s_n}$,
it follows from \eqref{eq:rescaled-extension}, \eqref{eq:critical-selected-profile}
and \eqref{eq:critical-return-scale} that
\begin{equation}\label{eq:critical-return-profile}
 \begin{aligned}
 &\|\ell_n^{d/2}(\hat{\mathcal A}_{\varepsilon_n}u_n)(\ell_n\,\cdot)-q_{\omega,0}\|_{H^1(\R^d)}\\
 &\quad\le \max\{1,s_n\}\|\hat{\mathcal A}_{\theta_n}U_n-q_{\tau_n,a_n}\|_{H^1(\R^d)}
       +\|q_{s_n^2\tau_n,a_n/s_n}-q_{\omega,0}\|_{H^1(\R^d)}\\
 &\quad\le C_{d,\omega}\big(\theta_n+|s_n^2\tau_n-\omega|+|a_n|\big)
 \rightarrow0\qquad\text{as }n\rightarrow\infty .
 \end{aligned}
\end{equation}
Thus \eqref{eq:lattice-limit-omega} holds with $y_n=0$.
On the other hand, if $g_n$ is a positive energy ground state at the same
mass $m_n$, then it follows from \eqref{eq:minimizer-bounds} that
\begin{equation}\label{eq:scaled-minimizer}
 \begin{aligned}
 \big\|\nabla\big[\ell_n^{d/2}(\hat{\mathcal A}_{\varepsilon_n}g_n)(y_n+\ell_n\,\cdot)\big]\big\|_2
 &=\ell_n\|\nabla \hat{\mathcal A}_{\varepsilon_n}g_n\|_2\\
 &\ge c_d\,\ell_n/\varepsilon_n\rightarrow+\infty
 \qquad\text{as }n\rightarrow\infty
 \end{aligned}
\end{equation}
for every $y_n\in\V_{\varepsilon_n}^d$. This completes the proof.
\end{proof}

In particular, for a suitable choice of the masses $m_n$, we can also
obtain a rate of convergence in \eqref{eq:lattice-limit-omega}.
Indeed, taking $\ell_n=1$ and
\[
 m_n=\mu_*-\frac{\omega D_1}{6}\varepsilon_n^2,
\]
where $\varepsilon_n>0$ and $\varepsilon_n\rightarrow0$ as $n\rightarrow\infty$, we have $s_n^2=\omega/6$ and
$|\tau_n-6|+|a_n|\le C_{d,\omega}\varepsilon_n$ for all sufficiently large $n$.
By \eqref{eq:lattice-reduced-level} and
\eqref{eq:critical-selected-scale}--\eqref{eq:critical-return-profile},
the solutions in Theorem~\ref{thm:critical-lattice}\textup{(iii)}
can be chosen so that
\begin{equation}\label{eq:lattice-exact-mass}
 \begin{aligned}
 \|\hat{\mathcal A}_{\varepsilon_n}u_n-q_{\omega,0}\|_{H^1(\R^d)}+|\lambda_n-\omega|
 &\le C_{d,\omega}\varepsilon_n,\\
 E_{\varepsilon_n}(u_n)=\frac{\omega}{6}L_{m_n}
 &=\frac{\omega^2D_1}{24}\varepsilon_n^2+O_{d,\omega}(\varepsilon_n^4)
 \qquad\text{as }n\rightarrow\infty .
 \end{aligned}
\end{equation}

\section{The mass-supercritical problem on lattice graphs}\label{sec:levels}
In this section, we prove Theorem~\ref{thm:lattice}. Firstly, we obtain
upper bounds for the mountain-pass levels on $\R^d$ and $\V_\varepsilon^d$
and compare the action ground-state levels on these two spaces at frequency $\omega_\mu$.
We then use a local minimization argument to obtain a constrained
critical point $u_\varepsilon$ at the mountain-pass level on $\V_\varepsilon^d$.
Finally, we estimate the difference between the two mountain-pass levels
and prove that $u_\varepsilon$ can be chosen so that $u_\varepsilon>0$ and
$\hat{\mathcal A}_\varepsilon u_\varepsilon\rightarrow\varphi_\mu$ in $H^1(\R^d)$
as $\varepsilon\rightarrow0$.

Throughout this section, $d\ge1$, $X_\varepsilon=\V_\varepsilon^d$, $2+4/d<p<2^*$, $\mu>0$ and
$0<a\le a_0(d,p,\mu)$. We use $\varphi_\mu,\omega=\omega_\mu,\alpha,A_*,B_*$
as in Section~\ref{sec:preliminaries}.

\subsection{Estimates for the mountain-pass level}

To prove Theorem~\ref{thm:lattice}\textup{(i)}, we first obtain upper
bounds for $c_{\R^d}(\mu)$ and $c_{\V_\varepsilon^d}(\mu)$ by considering the
paths $t\mapsto \varphi_{\mu,t}$ and $t\mapsto s_\varepsilon(t)$, respectively.
By \eqref{eq:dilation-energy}, we may choose $0<t_-<1<t_+$ such that
\begin{equation}\label{eq:path-extremes}
 t_-^2A_*<a/2,\qquad e(t_+)<-\omega\mu/2.
\end{equation}
With $t_-,t_+$ fixed in terms of $d,p,\mu,a$, let $K=[t_-,t_+]$
and set $t(s)=(1-s)t_-+st_+$ for $0\leq s\leq1$.
By \eqref{eq:profile-decay} and Lebesgue's dominated convergence theorem, the maps
$s\mapsto \varphi_{\mu,t(s)}$ and $s\mapsto s_\varepsilon(t(s))$ are continuous in
$H^1(\R^d)$ and $H^1(\V_\varepsilon^d)$, respectively. By Lemma~\ref{lem:sampled-dilation},
\begin{equation}\label{eq:endpoint-limits}
 A_{\V_\varepsilon^d}(s_\varepsilon(t_-))\rightarrow t_-^2 A_*<a/2,\qquad
 E_{\V_\varepsilon^d}(s_\varepsilon(t_+))\rightarrow e(t_+)<-\omega\mu/2
 \qquad\text{as }\varepsilon\rightarrow0 .
\end{equation}
Since $M_{\R^d}(\varphi_{\mu,t})=M_\varepsilon(s_\varepsilon(t))=\mu$, it follows from
\eqref{eq:mp-path-class}, \eqref{eq:path-extremes} and
\eqref{eq:endpoint-limits} that $(s\mapsto \varphi_{\mu,t(s)})\in\Gamma_{\R^d}$
and $(s\mapsto s_\varepsilon(t(s)))\in\Gamma_{\V_\varepsilon^d}$ for all sufficiently
small $\varepsilon>0$. Hence, by Lemmas~\ref{lem:euclidean}
and~\ref{lem:sampled-dilation}, we obtain
\begin{equation}\label{eq:levels-upper}
 \begin{aligned}
 c_{\R^d}(\mu)&\leq\max_{t\in K} e(t)=E_{\R^d}(\varphi_\mu),\\
 c_{\V_\varepsilon^d}(\mu)&\leq\max_{t\in K} E_{\V_\varepsilon^d}(s_\varepsilon(t))
      \leq E_{\R^d}(\varphi_\mu)+C_{d,p,\mu,a}\varepsilon .
 \end{aligned}
\end{equation}

In order to obtain a lower bound for $c_{\V_\varepsilon^d}(\mu)$, we shall make
use of the variational characterization of $\varphi_\mu$ on the Nehari manifold
(see Lemma~\ref{lem:euclidean}\textup{(ii)}). For this purpose, we first
compare the action ground-state level on $\V_\varepsilon^d$ with that on $\R^d$ at the same
frequency $\omega=\omega_\mu$. For $u\in H^1(\V_\varepsilon^d)$, set
\[
 N_\varepsilon(u)=J_{\omega,\varepsilon}'(u)[u]
 =A_\varepsilon(u)+\omega M_\varepsilon(u)-B_\varepsilon(u).
\]

\begin{lemma}\label{lem:nehari-level}
For all sufficiently small $\varepsilon>0$,
$\big|\mathcal J_\varepsilon(\omega)-J_{\omega,\R^d}(\varphi_\mu)\big|\leq C_{d,p,\mu}\varepsilon^{\beta(d,p)}$.
\end{lemma}

\begin{proof}
In the notation of He and Ji \cite[Section~1, (1.5)--(1.6)]{HeJi}, we have
$A_\varepsilon(u)=\varepsilon^{d-1}\|\nabla_\varepsilon^d u\|_{\ell^2(\V_\varepsilon^d)}^2$ and hence
\[
 J_{\omega,\varepsilon}(u)=\varepsilon^{d-1}\widehat J_{\omega,\V_\varepsilon^d}(u),\qquad
 \mathcal J_\varepsilon(\omega)=\varepsilon^{d-1}\widehat{\mathcal J}_{\V_\varepsilon^d}(\omega).
\]
Since $\mathcal J_{\R^d}(\omega)=J_{\omega,\R^d}(\varphi_\mu)$ by
Lemma~\ref{lem:euclidean}\textup{(ii)}, the estimate follows from
\cite[Theorem~1.1\textup{(i)}]{HeJi} with $\omega=\omega_\mu$.
This completes the proof.
\end{proof}

\begin{samepage}
To apply Lemma~\ref{lem:nehari-level}, we next show that every path in
$\Gamma_{\V_\varepsilon^d}$ intersects the Nehari manifold. To this end, it
suffices to show that $N_\varepsilon$ has opposite signs at the two endpoints
of the path.

\begin{lemma}\label{lem:endpoint-signs}
There are $a_0,\delta,\varepsilon_0>0$, depending only on $d,p,\mu$, such that
for $0<a\leq a_0$, $0<\varepsilon<\varepsilon_0$ and $u\in H^1_\mu(\V_\varepsilon^d)$,
\begin{enumerate}
\item[\textup{(i)}] if $A_\varepsilon(u)\le a$, then $N_\varepsilon(u)\ge\omega\mu/2$,
\item[\textup{(ii)}] if $E_\varepsilon(u)<0$, then $N_\varepsilon(u)\le-\delta$.
\end{enumerate}
On $H^1_\mu(\R^d)$ the same conclusions hold with
$(A_{\R^d},E_{\R^d},N_\omega)$ in place of $(A_\varepsilon,E_\varepsilon,N_\varepsilon)$.
\end{lemma}
\end{samepage}

\begin{proof}
To prove \textup{(i)}, let $X=\V_\varepsilon^d$ or $\R^d$ and
$u\in H^1_\mu(X)$. By \eqref{eq:graph-gn} and \eqref{eq:sharp-gn},
$B_{X,p}(u)\le C_{d,p,\mu} A_X(u)^{\alpha/2}$. Choosing $C_{d,p}$
in \eqref{eq:graph-gn} so that the inequality holds on $\V_\varepsilon^d$ and,
for $d\ge2$, also on $\mathcal G_\varepsilon^d$, we set
\[
 C_{d,p,\mu}=\max\{C_{d,p}\mu^{(p-\alpha)/2},\,B_*A_*^{-\alpha/2}\},\qquad
 a_0=\min\{e(1)/2,\,(\omega\mu/(2C_{d,p,\mu}))^{2/\alpha}\}.
\]
For $A_X(u)\leq a\leq a_0$, we have
\[
 A_X(u)+\omega\mu-B_{X,p}(u)\geq\omega\mu-C_{d,p,\mu} a^{\alpha/2}
 \geq\omega\mu/2 .
\]

To prove \textup{(ii)}, suppose that $E_X(u)<0$, so that
\begin{equation}\label{eq:negative-lower}
 \frac p2 A_X(u)< B_{X,p}(u)\leq C_{d,p,\mu} A_X(u)^{\alpha/2},\qquad
 A_X(u)>b:=\left(\frac{p}{2C_{d,p,\mu}}\right)^{2/(\alpha-2)} .
\end{equation}
Since $\omega\mu=(p/\alpha-1)A_*$, in order to prove \textup{(ii)},
it suffices to show that $A_X(u)>A_*$. Suppose, by contradiction,
that $A_X(u)\le A_*$. For $X=\V_\varepsilon^d$, applying
Lemma~\ref{lem:power-comparison} with $r=2,p$ and
$L=(\mu+A_*)^{1/2}$, we obtain for $0<\varepsilon\le1$
\[
 \big|\|\hat{\mathcal A}_\varepsilon u\|_2^2-\mu\big|\le C_{d,p,\mu}\varepsilon,\qquad
 \big|B_\varepsilon(u)-\|\hat{\mathcal A}_\varepsilon u\|_p^p\big|\le C_{d,p,\mu}\varepsilon^{\beta(d,p)} .
\]
By Lemma~\ref{lem:kinetic}, \eqref{eq:sharp-gn} and $\varepsilon\le \varepsilon^{\beta(d,p)}$,
we obtain, for all sufficiently small $\varepsilon>0$,
\[
 \begin{aligned}
 B_\varepsilon(u)
 &\le B_*\left(\frac{\|\hat{\mathcal A}_\varepsilon u\|_2^2}{\mu}\right)^{(p-\alpha)/2}
         \left(\frac{\|\nabla \hat{\mathcal A}_\varepsilon u\|_2^2}{A_*}\right)^{\alpha/2}
       +C_{d,p,\mu}\varepsilon^{\beta(d,p)}\\
 &\le B_*\left(\frac{A_\varepsilon(u)}{A_*}\right)^{\alpha/2}
       +C_{d,p,\mu}\varepsilon^{\beta(d,p)} .
 \end{aligned}
\]
On $\R^d$, \eqref{eq:sharp-gn} gives
$B_{\R^d,p}(u)\le B_*(A_{\R^d}(u)/A_*)^{\alpha/2}$.
Since $b<A_X(u)\le A_*$ and $B_*/A_*=p/\alpha$, division by $A_X(u)$ gives
\[
 \frac p2<\frac{B_{X,p}(u)}{A_X(u)}
 \le
 \begin{cases}
 p/\alpha, & X=\R^d,\\
 p/\alpha+C_{d,p,\mu}\varepsilon^{\beta(d,p)}, & X=\V_\varepsilon^d .
 \end{cases}
\]
As $p/\alpha<p/2$ and $\beta(d,p)>0$, we obtain $A_X(u)>A_*$
on $\R^d$ and, for all sufficiently small $\varepsilon>0$, on $\V_\varepsilon^d$.
Hence, by \eqref{eq:negative-lower}, we obtain
\postdisplaypenalty=10000
\[
 A_X(u)+\omega\mu-B_{X,p}(u)
 <\omega\mu-\Big(\frac p2-1\Big)A_*
 =-\Big(\frac p2-\frac p\alpha\Big)A_* .
\]
Thus $N_\varepsilon(u)\leq-\delta$ on $\V_\varepsilon^d$ and $N_\omega(u)\leq-\delta$
on $\R^d$, with $\delta=(p/2-p/\alpha)A_*>0$. This completes the proof.
\end{proof}

\subsection{Attainment of the mountain-pass level}
To prove that $c_{\V_\varepsilon^d}(\mu)$ is attained, we first study the
compactness, up to translations, of sequences $(w_\varepsilon)$ in $H^1_\mu(\V_\varepsilon^d)$
satisfying $N_\varepsilon(w_\varepsilon)=0$ and $E_\varepsilon(w_\varepsilon)\le c_{\V_\varepsilon^d}(\mu)+o(1)$ as
$\varepsilon\rightarrow0$. We then obtain a constrained critical point $u_\varepsilon$
by local minimization and construct a path in $\Gamma_{\V_\varepsilon^d}$ along
which $E_\varepsilon$ attains its maximum at $u_\varepsilon$.

\subsubsection{Compactness on the Nehari manifold}

Set $q_\varepsilon=s_\varepsilon(1)$ and $c=E_{\R^d}(\varphi_\mu)$, and let
$\gamma_\varepsilon\in\Gamma_{\V_\varepsilon^d}$ satisfy
$\max_s E_\varepsilon(\gamma_\varepsilon(s))\le c_{\V_\varepsilon^d}(\mu)+o(1)$ as $\varepsilon\rightarrow0$.
By Lemma~\ref{lem:endpoint-signs}, the continuous function
$N_\varepsilon\circ\gamma_\varepsilon$ has opposite signs at $0$ and $1$.
Hence, in view of \eqref{eq:levels-upper}, there exists $\theta_\varepsilon\in(0,1)$ such that
\[
 w_\varepsilon=\gamma_\varepsilon(\theta_\varepsilon),\qquad N_\varepsilon(w_\varepsilon)=0,\qquad
 E_\varepsilon(w_\varepsilon)\le c+o(1)\quad\text{as }\varepsilon\rightarrow0 .
\]
To estimate the distance from $w_\varepsilon$ to the translates of $\pm q_\varepsilon$, set
\begin{equation}\label{eq:distance-translates}
 d_\varepsilon(u)=\inf_{y\in\V_\varepsilon^d,\,\sigma=\pm1}\|u-\sigma T_yq_\varepsilon\|_\varepsilon
 \qquad(u\in Y_\varepsilon).
\end{equation}

\begin{lemma}\label{lem:crossing-compact}
If $w_\varepsilon\in H^1_\mu(X_\varepsilon)$, $N_\varepsilon(w_\varepsilon)=0$ and $E_\varepsilon(w_\varepsilon)\leq c+o(1)$,
then $d_\varepsilon(w_\varepsilon)\rightarrow0$ as $\varepsilon\rightarrow0$.
\end{lemma}
\begin{proof}
By Lemmas~\ref{lem:euclidean} and~\ref{lem:nehari-level}, we have
\[
 \mathcal J_\varepsilon(\omega)\leq J_{\omega,\varepsilon}(w_\varepsilon)=\Big(\frac12-\frac1p\Big)(A_\varepsilon(w_\varepsilon)+\omega\mu)
 \leq c+\frac{\omega\mu}{2}+o(1)=J_{\omega,\R^d}(\varphi_\mu)+o(1).
\]
Since $J_{\omega,\R^d}(\varphi_\mu)=(1/2-1/p)B_*$ and $\mathcal J_\varepsilon(\omega)\rightarrow J_{\omega,\R^d}(\varphi_\mu)$ as $\varepsilon\rightarrow0$,
we obtain
\[
 B_\varepsilon(w_\varepsilon)=A_\varepsilon(w_\varepsilon)+\omega\mu\rightarrow B_*,\qquad A_\varepsilon(w_\varepsilon)\rightarrow A_*
 \qquad\text{as }\varepsilon\rightarrow0 .
\]
Setting $f_\varepsilon=\hat{\mathcal A}_\varepsilon w_\varepsilon$, we obtain from Lemmas~\ref{lem:kinetic}\textup{(i)}
and~\ref{lem:power-comparison}, as $\varepsilon\rightarrow0$,
\[
 \|f_\varepsilon\|_2^2\rightarrow\mu,\qquad
 \|\nabla f_\varepsilon\|_2^2=A_\varepsilon(w_\varepsilon)\rightarrow A_*,\qquad
 \|f_\varepsilon\|_p^p\rightarrow B_* .
\]
It follows that $(f_\varepsilon)$ is an optimizing sequence for the
Gagliardo--Nirenberg inequality \eqref{eq:sharp-gn} on $\R^d$.
Hence, by \cite[Theorem~3.5]{Frank} and the characterization of the
extremal functions in \eqref{eq:sharp-gn}, every sequence of edge lengths tending
to zero has a subsequence along which, for suitable $b_\varepsilon\ne0$,
$t_\varepsilon>0$ and $x_\varepsilon\in\R^d$,
\[
 b_\varepsilon f_\varepsilon(x_\varepsilon+t_\varepsilon\,\cdot)\rightarrow \varphi_\mu\quad\text{in }H^1(\R^d)
 \qquad\text{as }\varepsilon\rightarrow0 .
\]
Taking the $L^2$ norms of the functions and their gradients, we obtain,
as $\varepsilon\rightarrow0$,
\[
 b_\varepsilon^2t_\varepsilon^{-d}\|f_\varepsilon\|_2^2\rightarrow\mu,\qquad
 t_\varepsilon^2\frac{\|\nabla f_\varepsilon\|_2^2}{\|f_\varepsilon\|_2^2}\rightarrow\frac{A_*}{\mu},
 \qquad t_\varepsilon\rightarrow1,\quad |b_\varepsilon|\rightarrow1 .
\]
Choose $y_\varepsilon\in\V_\varepsilon^d$ with $|y_\varepsilon-x_\varepsilon|\le\sqrt d\,\varepsilon$ and set
$\sigma_\varepsilon=\operatorname{sgn}(b_\varepsilon)$, $v_\varepsilon=w_\varepsilon-\sigma_\varepsilon T_{y_\varepsilon}q_\varepsilon$.
By continuity of translations and scaling in $H^1(\R^d)$ and
Lemma~\ref{lem:sampled-dilation}, along this subsequence,
\[
 \begin{aligned}
 \|\hat{\mathcal A}_\varepsilon v_\varepsilon\|_{H^1(\R^d)}
 &\le\|\sigma_\varepsilon f_\varepsilon(\cdot+x_\varepsilon)-\varphi_\mu\|_{H^1(\R^d)}
       +\|\varphi_\mu(\cdot+x_\varepsilon-y_\varepsilon)-\varphi_\mu\|_{H^1(\R^d)}\\
 &\quad+\|\hat{\mathcal A}_\varepsilon q_\varepsilon-\varphi_\mu\|_{H^1(\R^d)}
 \rightarrow0\qquad\text{as }\varepsilon\rightarrow0 .
 \end{aligned}
\]
Hence, by \eqref{eq:reverse-extension},
\[
 d_\varepsilon(w_\varepsilon)\le\|v_\varepsilon\|_\varepsilon
 \le (1+C_d\varepsilon)\|\hat{\mathcal A}_\varepsilon v_\varepsilon\|_{H^1(\R^d)}
 \rightarrow0\qquad\text{as }\varepsilon\rightarrow0
\]
along this subsequence. Since every sequence of edge lengths tending
to zero admits such a subsequence, we obtain $d_\varepsilon(w_\varepsilon)\rightarrow0$
as $\varepsilon\rightarrow0$.
This completes the proof.
\end{proof}

\subsubsection{Local minimization under an additional constraint}
In view of Lemma~\ref{lem:crossing-compact}, it is natural to seek a
constrained critical point of $E_\varepsilon$ in a neighborhood of the translates
of $\pm q_\varepsilon$. To this end, we minimize $E_\varepsilon$ on $H^1_\mu(X_\varepsilon)$ in this neighborhood
under the additional constraint
\[
 \left.\frac{d}{ds}E_\varepsilon(\Phi_su)\right|_{s=0}=0,
\]
where $\Phi_s$ is a flow on $H^1_\mu(X_\varepsilon)$. In order to ensure that a critical
point of $E_\varepsilon$ under this additional constraint is also a critical
point of $E_\varepsilon$ on $H^1_\mu(X_\varepsilon)$, we choose $\Phi_s$ such that
\[
 \left.\frac{d^2}{ds^2}E_\varepsilon(\Phi_su)\right|_{s=0}<0 .
\]

On $\R^d$, the scaling $t\mapsto \varphi_{\mu,t}$ satisfies $e'(1)=0$ and
$e''(1)<0$ (see Lemma~\ref{lem:euclidean}). However, since scaling
changes the edge length, the same construction cannot be applied
directly on $\V_\varepsilon^d$. Instead, we approximate $\partial_t\varphi_{\mu,t}|_{t=1}$
by finite linear combinations of translates of $\varphi_\mu$ and then choose
the translation vectors in $\V_\varepsilon^d$.

For $v\in Y_\varepsilon\setminus\{0\}$, set $L_\varepsilon v=(\mu/M_\varepsilon(v))^{1/2}v$.
The following lemma gives a flow $\Phi_s$ on $H^1_\mu(X_\varepsilon)$ such that both
$N_\varepsilon(\Phi_su)$ and $\frac{d}{ds}E_\varepsilon(\Phi_su)$ are strictly decreasing
with respect to $s$ as long as $d_\varepsilon(\Phi_su)$ is sufficiently small.

\begin{lemma}\label{lem:flow}
For $u\in H^1_\mu(X_\varepsilon)$ and a finite linear combination $\mathcal K_\varepsilon$ of the
translations $T_y$, $y\in\V_\varepsilon^d$, set
\begin{equation}\label{eq:graph-flow}
 \Phi_su=L_\varepsilon(e^{s\mathcal{K}_\varepsilon}u),\qquad
 W_\varepsilon(u)=\mathcal{K}_\varepsilon u-\frac{(u,\mathcal{K}_\varepsilon u)_\varepsilon}{\mu}u,\qquad
 H_\varepsilon(u)=E_\varepsilon'(u)[W_\varepsilon(u)],
\end{equation}
where the formulas for $W_\varepsilon$ and $H_\varepsilon$ also define them on $Y_\varepsilon$.
There exist $R,\kappa,C>0$ depending only on $d,p,\mu$ such that,
for every sufficiently small $\varepsilon>0$, one can choose $\mathcal K_\varepsilon$
so that the following hold for all $u\in H^1_\mu(X_\varepsilon)$ with $d_\varepsilon(u)<R$.
\begin{enumerate}
\item[\textup{(i)}] The derivatives of $N_\varepsilon(\Phi_su)$ and $H_\varepsilon(\Phi_su)$ at $s=0$ satisfy
\begin{equation}\label{eq:flow-signs}
 N_\varepsilon'(u)[W_\varepsilon(u)]\le-\kappa,\qquad H_\varepsilon'(u)[W_\varepsilon(u)]\le-\kappa .
\end{equation}
\item[\textup{(ii)}] For some $\eta_\varepsilon\ge0$ independent of $u$, with
$\eta_\varepsilon\rightarrow0$ as $\varepsilon\rightarrow0$,
\begin{equation}\label{eq:flow-bounds}
 |N_\varepsilon(u)|+|H_\varepsilon(u)|\le\eta_\varepsilon+C d_\varepsilon(u),\qquad
 \|W_\varepsilon(u)\|_\varepsilon+\|H_\varepsilon'(u)\|_{Y_\varepsilon'}\le C .
\end{equation}
\end{enumerate}
\end{lemma}
\begin{proof}
Differentiating $\|\varphi_{\mu,t}\|_2^2=\mu$ and
$N_\omega(\varphi_{\mu,t})=t^2 A_*+\omega\mu-t^\alpha B_*$ at $t=1$ and using
\eqref{eq:dilation-energy}, we obtain, for
$\dot\varphi_\mu=\partial_t\varphi_{\mu,t}|_{t=1}=d\varphi_\mu/2+x\cdot\nabla \varphi_\mu$,
\[
 (\varphi_\mu,\dot\varphi_\mu)_2=0,\qquad N_\omega'(\varphi_\mu)[\dot\varphi_\mu]=(2-p)A_*,\qquad e''(1)=(2-\alpha)A_*.
\]
If $g(s)$ is a $C^2$ curve in $H^1_\mu(\R^d)$ with $g(0)=\varphi_\mu$ and
$g'(0)=V$, differentiating $\|g(s)\|_2^2=\mu$ twice gives
$(\varphi_\mu,g''(0))_2=-\|V\|_2^2$. By \eqref{eq:euclidean-equation}, we obtain
\begin{equation}\label{eq:second-variation}
 \left.\frac{d^2}{ds^2}E_{\R^d}(g(s))\right|_{s=0}
 =\|\nabla V\|_2^2+\omega\|V\|_2^2-(p-1)\int_{\R^d}\varphi_\mu^{p-2}V^2\,dx .
\end{equation}

To approximate $\dot\varphi_\mu$ by finite linear combinations of translates of
$\varphi_\mu$, we first show that the linear span of $\{T_y\varphi_\mu:y\in\R^d\}$ is dense
in $H^1(\R^d)$. For this purpose, let $f\in H^1(\R^d)$ satisfy
$(f,T_y\varphi_\mu)_{H^1}=0$ for every $y\in\R^d$. By Plancherel's theorem,
\[
 0=(f,T_y\varphi_\mu)_{H^1}
 =\int_{\R^d} e^{iy\cdot\xi}(1+|\xi|^2)
               \widehat f(\xi)\overline{\widehat{\varphi_\mu}(\xi)}\,d\xi ,
 \qquad \widehat{\varphi_\mu}(\xi)=(2\pi)^{-d/2}\int_{\R^d}e^{-ix\cdot\xi}\varphi_\mu(x)\,dx .
\]
By \eqref{eq:profile-decay}, $\widehat{\varphi_\mu}$ is real analytic with
$\widehat{\varphi_\mu}(0)>0$, hence $\widehat{\varphi_\mu}\ne0$ almost everywhere.
Since $(1+|\xi|^2)\widehat f\,\overline{\widehat{\varphi_\mu}}\in L^1(\R^d)$,
uniqueness of the Fourier transform gives
$(1+|\xi|^2)\widehat f\,\overline{\widehat{\varphi_\mu}}=0$ almost everywhere and hence $f=0$.

Thus we may choose $\mathcal{K}=\sum_{i=1}^n b_i T_{a_i}$ with $b_i\in\R$ and
$a_i\in\R^d$ so that $\|\mathcal{K}\varphi_\mu-\dot\varphi_\mu\|_{H^1}$ is arbitrarily small. For
$V=\mathcal{K}\varphi_\mu-\mu^{-1}(\varphi_\mu,\mathcal{K}\varphi_\mu)_2\varphi_\mu$, using $(\varphi_\mu,\dot\varphi_\mu)_2=0$, we have
\[
 \|V-\dot\varphi_\mu\|_{H^1}\leq
 \big(1+\mu^{-1/2}\|\varphi_\mu\|_{H^1}\big)\|\mathcal{K}\varphi_\mu-\dot\varphi_\mu\|_{H^1}.
\]
Taking $g(s)=\varphi_{\mu,1+s}$ in \eqref{eq:second-variation} and using
$e''(1)=(2-\alpha)A_*$, we may therefore choose the $b_i,a_i$ in terms
of $d,p,\mu$ so that, for $\kappa=A_*\min\{p-2,\alpha-2\}/4$,
\[
 N_\omega'(\varphi_\mu)[V]<-2\kappa,\qquad
 \|\nabla V\|_2^2+\omega\|V\|_2^2-(p-1)\int_{\R^d}\varphi_\mu^{p-2}V^2\,dx<-2\kappa .
\]
Take $a_{i,\varepsilon}\in \V_\varepsilon^d$ with $|a_{i,\varepsilon}-a_i|\leq\sqrt d\,\varepsilon$, and set
$\mathcal{K}_\varepsilon=\sum_i b_iT_{a_{i,\varepsilon}}$ on both $Y_\varepsilon$ and
$H^1(\R^d)$. Since $L_\varepsilon(av)=L_\varepsilon v$ for $a>0$, \eqref{eq:graph-flow} gives
$\Phi_s\Phi_tu=\Phi_{s+t}u$ and
\begin{equation}\label{eq:flow-time}
 \partial_s\Phi_su=W_\varepsilon(\Phi_su),\qquad
 \partial_s E_\varepsilon(\Phi_su)=H_\varepsilon(\Phi_su).
\end{equation}

To verify \eqref{eq:flow-signs} at $q_\varepsilon$, let
$g(s)=\sqrt\mu\, e^{s\mathcal{K}}\varphi_\mu/\|e^{s\mathcal{K}}\varphi_\mu\|_2$, so $g'(0)=V$.
Since $R_\varepsilon T_y=T_yR_\varepsilon$ for $y\in\V_\varepsilon^d$, for $i=0,1,2$ we have
\begin{equation}\label{eq:flow-restrictions}
 v_{i,\varepsilon}:=\mathcal{K}_\varepsilon^iq_\varepsilon=\left(\frac{\mu}{M_\varepsilon(R_\varepsilon \varphi_\mu)}\right)^{1/2}R_\varepsilon(\mathcal{K}_\varepsilon^i\varphi_\mu),
 \qquad v_i:=\mathcal{K}^i\varphi_\mu .
\end{equation}
By $|a_{j,\varepsilon}-a_j|\le\sqrt d\,\varepsilon$ for $1\le j\le n$,
the mean value theorem applied to $\varphi_\mu$ and $\partial_l\varphi_\mu$,
$1\le l\le d$, and \eqref{eq:ground-state-decay} give
\begin{equation}\label{eq:flow-translate-bound}
 |(\mathcal{K}_\varepsilon^i-\mathcal{K}^i)\varphi_\mu(x)|+|\nabla(\mathcal{K}_\varepsilon^i-\mathcal{K}^i)\varphi_\mu(x)|
 \leq C \varepsilon e^{-b|x|}\qquad(0\leq i\leq2,\ 0<\varepsilon\leq1).
\end{equation}
Here $C$ depends only on $d,p,\mu$ through $\varphi_\mu$, $a_j$ and $b_j$.
For $0<\varepsilon\le1$ and $f=\mathcal K_\varepsilon^i\varphi_\mu$, we have
\begin{equation}\label{eq:flow-diff}
 \frac{f(k+\varepsilon e_l)-f(k)}\varepsilon=\int_0^1\partial_l f(k+\theta \varepsilon e_l)\,d\theta,\qquad
 \varepsilon^d\sum_{k\in\V_\varepsilon^d}e^{-b|k|}\le e^{b\sqrt d}\int_{\R^d}e^{-b|x|}\,dx .
\end{equation}
By \eqref{eq:sample-integrals} with $r=2$ and $t=1$,
$M_\varepsilon(R_\varepsilon \varphi_\mu)=\mu+o(1)$ as $\varepsilon\rightarrow0$. Hence, by
\eqref{eq:cell-continuity} and \eqref{eq:flow-restrictions}--\eqref{eq:flow-diff},
we obtain for $0\le i,j\le2$, as $\varepsilon\rightarrow0$,
\begin{equation}\label{eq:flow-products}
 \begin{aligned}
 (v_{i,\varepsilon},v_{j,\varepsilon})_\varepsilon&\rightarrow(v_i,v_j)_2, &
 a_\varepsilon(v_{i,\varepsilon},v_{j,\varepsilon})&\rightarrow(\nabla v_i,\nabla v_j)_2,\\
 \int_{X_\varepsilon}q_\varepsilon^{p-1}v_{i,\varepsilon}\,dm_{X_\varepsilon}&\rightarrow\int_{\R^d} \varphi_\mu^{p-1}v_i\,dx, &
 \int_{X_\varepsilon}q_\varepsilon^{p-2}v_{i,\varepsilon}v_{j,\varepsilon}\,dm_{X_\varepsilon}&\rightarrow\int_{\R^d} \varphi_\mu^{p-2}v_iv_j\,dx .
 \end{aligned}
\end{equation}
By \eqref{eq:graph-flow} and \eqref{eq:flow-time},
\[
 W_\varepsilon(q_\varepsilon)=v_{1,\varepsilon}-\frac{(v_{0,\varepsilon},v_{1,\varepsilon})_\varepsilon}{\mu}v_{0,\varepsilon},\qquad
 H_\varepsilon'(q_\varepsilon)[W_\varepsilon(q_\varepsilon)]=
 \left.\frac{d^2}{ds^2}E_\varepsilon(\Phi_s q_\varepsilon)\right|_{s=0}.
\]
Differentiating \eqref{eq:graph-flow} and using
\eqref{eq:flow-products} and \eqref{eq:second-variation}, we obtain,
as $\varepsilon\rightarrow0$,
\begin{equation}\label{eq:flow-derivatives-q}
 \begin{aligned}
 N_\varepsilon(q_\varepsilon)&\rightarrow N_\omega(\varphi_\mu)=0,\qquad
 H_\varepsilon(q_\varepsilon)\rightarrow E_{\R^d}'(\varphi_\mu)[V]=-\omega(\varphi_\mu,V)_2=0,\\
 N_\varepsilon'(q_\varepsilon)[W_\varepsilon(q_\varepsilon)]&\rightarrow N_\omega'(\varphi_\mu)[V]<-2\kappa,\\
 H_\varepsilon'(q_\varepsilon)[W_\varepsilon(q_\varepsilon)]&\rightarrow
 \left.\frac{d^2}{ds^2}E_{\R^d}(g(s))\right|_{s=0}<-2\kappa .
 \end{aligned}
\end{equation}

It remains to prove that \eqref{eq:flow-signs} holds uniformly in a
neighborhood of the translates of $\pm q_\varepsilon$ and to establish
\eqref{eq:flow-bounds}. For this purpose, by \eqref{eq:graph-flow}
and $\|\mathcal K_\varepsilon\|_{\mathcal L(Y_\varepsilon)}\le\sum_i|b_i|$, we have
\[
 \sup_{\|u\|_\varepsilon\le L}\big(\|W_\varepsilon(u)\|_\varepsilon+\|DW_\varepsilon(u)\|+\|D^2W_\varepsilon(u)\|\big)
 \le C_{L,\mu}\sum_i|b_i| ,
\]
where the operator norms are those induced by $Y_\varepsilon$.
By \eqref{eq:hessian-continuity} with $\theta=\min\{1,p-2\}$ and
$H_\varepsilon'(u)[v]=E_\varepsilon''(u)[v,W_\varepsilon(u)]+E_\varepsilon'(u)[W_\varepsilon'(u)[v]]$, we obtain,
for $F=N_\varepsilon,H_\varepsilon$ and $\|u\|_\varepsilon,\|v\|_\varepsilon\le L$,
\[
 |F'(u)[W_\varepsilon(u)]-F'(v)[W_\varepsilon(v)]|
 \leq C_L\big(\|u-v\|_\varepsilon+\|u-v\|_\varepsilon^\theta\big).
\]
Here $C_L$ depends only on $d,p,\mu,L$, since the $b_i$ have been
chosen in terms of $d,p,\mu$.
For $L=2+(\mu+A_*)^{1/2}$, choose $0<R<1$ with $C_L(R+R^\theta)<\kappa/2$.
By \eqref{eq:normalized-integrals} and \eqref{eq:flow-derivatives-q},
for small $\varepsilon$ we have $\|q_\varepsilon\|_\varepsilon<L-1$ and $F'(q_\varepsilon)[W_\varepsilon(q_\varepsilon)]<-3\kappa/2$.
Since $W_\varepsilon(\sigma T_yu)=\sigma T_yW_\varepsilon(u)$ and $F(\sigma T_yu)=F(u)$
for $\sigma=\pm1$ and $y\in\V_\varepsilon^d$, we obtain, for $d_\varepsilon(u)<R$,
\[
 F'(u)[W_\varepsilon(u)]\le F'(q_\varepsilon)[W_\varepsilon(q_\varepsilon)]+C_L(R+R^\theta)\le-\kappa .
\]
For $v=\sigma T_yq_\varepsilon$ with $\|u-v\|_\varepsilon<R$, we have
$\|v+t(u-v)\|_\varepsilon<L$ for $0\le t\le1$. Since $F(v)=F(q_\varepsilon)$ for
$F=N_\varepsilon,H_\varepsilon$,
\[
 F(u)-F(q_\varepsilon)=\int_0^1 F'(v+t(u-v))[u-v]\,dt .
\]
By \eqref{eq:graph-gn}, \eqref{eq:hessian-continuity} and \eqref{eq:graph-flow},
\[
 \|N_\varepsilon'(z)\|_{Y_\varepsilon'}+\|H_\varepsilon'(z)\|_{Y_\varepsilon'}+\|W_\varepsilon(z)\|_\varepsilon
 \le C_L\qquad(\|z\|_\varepsilon\le L).
\]
Hence, for $\sigma=\pm1$ and $y\in\V_\varepsilon^d$ with
$\|u-\sigma T_yq_\varepsilon\|_\varepsilon<R$, we have
\[
 |N_\varepsilon(u)-N_\varepsilon(q_\varepsilon)|
 +|H_\varepsilon(u)-H_\varepsilon(q_\varepsilon)|
 \le C_L\|u-\sigma T_yq_\varepsilon\|_\varepsilon .
\]
Taking the infimum over all such $\sigma$ and $y$ and using \eqref{eq:distance-translates},
we obtain \eqref{eq:flow-bounds} with $C=C_L$ and
$\eta_\varepsilon=|N_\varepsilon(q_\varepsilon)|+|H_\varepsilon(q_\varepsilon)|$.
By \eqref{eq:flow-derivatives-q}, $\eta_\varepsilon\rightarrow0$ as
$\varepsilon\rightarrow0$. This completes the proof.
\end{proof}

We next show that, for $u\in H^1_\mu(X_\varepsilon)$ with $d_\varepsilon(u)$ sufficiently small,
the curve $s\mapsto\Phi_su$ intersects the Nehari manifold and
$s\mapsto E_\varepsilon(\Phi_su)$ attains its maximum at a unique point in a
neighborhood of $s=0$. To this end, fix $R,\kappa,C$ as in
Lemma~\ref{lem:flow} and choose
$s_0>0$ with $Cs_0<R/2$. As long as $d_\varepsilon(\Phi_tu)<R$ for all $t$
between $0$ and $s$, \eqref{eq:flow-bounds} and \eqref{eq:flow-time} give
\begin{equation}\label{eq:flow-distance}
 d_\varepsilon(\Phi_su)\leq d_\varepsilon(u)+\|\Phi_su-u\|_\varepsilon\leq d_\varepsilon(u)+C|s|.
\end{equation}
For $d_\varepsilon(u)<R/2$, the continuity of $s\mapsto d_\varepsilon(\Phi_su)$ and
$Cs_0<R/2$ imply that
\eqref{eq:flow-distance} holds for $|s|\le s_0$. With $\delta$ as in
Lemma~\ref{lem:endpoint-signs}, choose $r>0$ and then $\varepsilon>0$ so small that
\[
 2r<R/2,\qquad
 \eta_\varepsilon+2Cr<\min\{\kappa s_0,\omega\mu/2,\delta\}.
\]
By Lemma~\ref{lem:endpoint-signs} and \eqref{eq:flow-bounds},
for $\gamma\in\Gamma_{\V_\varepsilon^d}$ and $i=0,1$ we have
\[
 |N_\varepsilon(\gamma(i))|\ge\min\{\omega\mu/2,\delta\}>\eta_\varepsilon+2Cr,
 \qquad d_\varepsilon(\gamma(i))>2r .
\]
For $d_\varepsilon(u)\le2r$, by \eqref{eq:flow-signs}, \eqref{eq:flow-time}
and \eqref{eq:flow-distance}, we have, for $F=N_\varepsilon,H_\varepsilon$,
\begin{equation}\label{eq:flow-derivative-interval}
 \frac{d}{ds}F(\Phi_su)=F'(\Phi_su)[W_\varepsilon(\Phi_su)]\le-\kappa
 \qquad(|s|\le s_0).
\end{equation}
Hence, by \eqref{eq:flow-bounds}, there exist unique
$s_N(u),s_H(u)\in(-s_0,s_0)$ such that
\begin{equation}\label{eq:flow-zeros}
 \begin{aligned}
 N_\varepsilon(\Phi_{s_N(u)}u)&=H_\varepsilon(\Phi_{s_H(u)}u)=0,\\
 |s_N(u)|&\leq |N_\varepsilon(u)|/\kappa,\qquad |s_H(u)|\leq |H_\varepsilon(u)|/\kappa .
 \end{aligned}
\end{equation}
Indeed, for $F=N_\varepsilon,H_\varepsilon$, we have $|F(u)|<\kappa s_0$ and
\[
 F(\Phi_{-s_0}u)\geq F(u)+\kappa s_0>0,\qquad
 F(\Phi_{s_0}u)\leq F(u)-\kappa s_0<0 .
\]
By \eqref{eq:flow-signs}, \eqref{eq:flow-time} and \eqref{eq:flow-zeros},
\begin{equation}\label{eq:flow-maximum}
 E_\varepsilon(\Phi_su)-E_\varepsilon(\Phi_{s_H(u)}u)
 =\int_{s_H(u)}^s H_\varepsilon(\Phi_tu)\,dt
 \le-\tfrac{\kappa}{2}(s-s_H(u))^2\qquad (|s|\le s_0).
\end{equation}

To obtain a critical point of $E_\varepsilon$ on $H^1_\mu(X_\varepsilon)$ by local minimization,
we next compare $c_{\V_\varepsilon^d}(\mu)$ with the infimum of $E_\varepsilon$ under
the additional constraints $d_\varepsilon(u)\le r$ and $H_\varepsilon(u)=0$.
For each $\varepsilon>0$, fix $\delta_\varepsilon\in(0,\varepsilon]$.

\begin{lemma}\label{lem:local-level}
Let $Z_\varepsilon=\{u\in H^1_\mu(X_\varepsilon):d_\varepsilon(u)\le r,\ H_\varepsilon(u)=0\}$ and
$m_\varepsilon=\inf_{u\in Z_\varepsilon}E_\varepsilon(u)$. For all sufficiently small $\varepsilon>0$,
\begin{align}
 \textup{(i)}\quad &Z_\varepsilon\ne\varnothing,\qquad m_\varepsilon\le c_{\V_\varepsilon^d}(\mu),\qquad
 m_\varepsilon\rightarrow c\quad\text{as }\varepsilon\rightarrow0,\label{eq:local-level}\\
 \textup{(ii)}\quad &\rho_\varepsilon:=\sup\{d_\varepsilon(z):z\in Z_\varepsilon,\ E_\varepsilon(z)\le m_\varepsilon+\delta_\varepsilon\}
 \rightarrow0\quad\text{as }\varepsilon\rightarrow0 .\label{eq:shrinking-sublevel}
\end{align}
\end{lemma}
\begin{proof}
By \eqref{eq:flow-bounds}, \eqref{eq:flow-distance} and \eqref{eq:flow-zeros},
$\|\Phi_{s_H(q_\varepsilon)}q_\varepsilon-q_\varepsilon\|_\varepsilon\le C|s_H(q_\varepsilon)|\rightarrow0$
as $\varepsilon\rightarrow0$. Hence $\Phi_{s_H(q_\varepsilon)}q_\varepsilon\in Z_\varepsilon$ for small $\varepsilon$ and
\[
 m_\varepsilon\le E_\varepsilon(\Phi_{s_H(q_\varepsilon)}q_\varepsilon)=E_\varepsilon(q_\varepsilon)+o(1)=c+o(1)
 \qquad\text{as }\varepsilon\rightarrow0 .
\]
For $z\in Z_\varepsilon$, since $s_H(z)=0$, \eqref{eq:flow-zeros} and
\eqref{eq:flow-maximum} give, for $v=\Phi_{s_N(z)}z$,
\begin{equation}\label{eq:level-crossing}
 N_\varepsilon(v)=0,\qquad \mathcal J_\varepsilon(\omega)-\omega\mu/2\leq E_\varepsilon(v)\leq E_\varepsilon(z).
\end{equation}
Taking the infimum over $z\in Z_\varepsilon$ gives
$\mathcal J_\varepsilon(\omega)-\omega\mu/2\le m_\varepsilon\le c+o(1)$, and Lemma~\ref{lem:nehari-level}
yields $m_\varepsilon\rightarrow c$ as $\varepsilon\rightarrow0$.

To prove the remaining inequality in \textup{(i)} and the convergence
in \textup{(ii)}, let $u=u(\varepsilon)\in H^1_\mu(X_\varepsilon)$ satisfy
\[
 d_\varepsilon(u)\le2r,\qquad E_\varepsilon(u)\le m_\varepsilon+\delta_\varepsilon,\qquad N_\varepsilon(u)H_\varepsilon(u)\le0 .
\]
Let $v=\Phi_{s_N(u)}u$. Since $s\mapsto N_\varepsilon(\Phi_su)$ is strictly
decreasing by \eqref{eq:flow-derivative-interval}, it follows from
\eqref{eq:flow-zeros} that $N_\varepsilon(v)=0$ and $s_N(u)H_\varepsilon(u)\le0$.
Hence, by \eqref{eq:flow-time} and \eqref{eq:flow-derivative-interval},
\[
 \begin{aligned}
 E_\varepsilon(v)-E_\varepsilon(u)&=\int_0^{s_N(u)}H_\varepsilon(\Phi_su)\,ds\\
 &\le s_N(u)H_\varepsilon(u)-\frac{\kappa}{2}|s_N(u)|^2
 \le-\frac{\kappa}{2}|s_N(u)|^2 .
 \end{aligned}
\]
Since $J_{\omega,\varepsilon}(v)\ge \mathcal J_\varepsilon(\omega)$ and $M_\varepsilon(v)=\mu$, by Lemma~\ref{lem:nehari-level}
and $m_\varepsilon\rightarrow c$ as $\varepsilon\rightarrow0$ we obtain
\[
 0\le\frac{\kappa}{2}|s_N(u)|^2\le E_\varepsilon(u)-E_\varepsilon(v)
 \le m_\varepsilon+\delta_\varepsilon-\mathcal J_\varepsilon(\omega)+\frac{\omega\mu}{2}
 \rightarrow0\qquad\text{as }\varepsilon\rightarrow0 .
\]
Moreover, since $E_\varepsilon(v)\le m_\varepsilon+\delta_\varepsilon=c+o(1)$, it follows from
Lemma~\ref{lem:crossing-compact} and \eqref{eq:flow-distance} that
\begin{equation}\label{eq:local-distance}
 d_\varepsilon(u)\le d_\varepsilon(v)+C|s_N(u)|\rightarrow0
 \qquad\text{as }\varepsilon\rightarrow0 .
\end{equation}

To complete the proof of \textup{(i)}, suppose to the contrary that
$c_{\V_\varepsilon^d}(\mu)<m_\varepsilon$ along a sequence $\varepsilon\rightarrow0$.
Choose $\gamma\in\Gamma_{\V_\varepsilon^d}$ with $\max_s E_\varepsilon(\gamma(s))<m_\varepsilon$ and
$\chi\in C([0,\infty),[0,1])$ such that $\chi=1$ on $[0,r]$ and
$\chi=0$ on $[2r,\infty)$. Since $d_\varepsilon(\gamma(i))>2r$ for $i=0,1$,
by Lemma~\ref{lem:endpoint-signs} and the intermediate value theorem,
there exists $u=\gamma(s)$ with $0<s<1$ such that
\[
 (1-\chi(d_\varepsilon(u)))N_\varepsilon(u)+\chi(d_\varepsilon(u))H_\varepsilon(u)=0 .
\]
If $d_\varepsilon(u)\ge2r$ along a subsequence, then $N_\varepsilon(u)=0$ and
$E_\varepsilon(u)<m_\varepsilon=c+o(1)$. By Lemma~\ref{lem:crossing-compact}, this would
give $d_\varepsilon(u)\rightarrow0$ as $\varepsilon\rightarrow0$ along this subsequence.
Thus $d_\varepsilon(u)<2r$ for small $\varepsilon>0$. Since $0\le\chi\le1$, we have
$N_\varepsilon(u)H_\varepsilon(u)\le0$, and hence $d_\varepsilon(u)\rightarrow0$ as $\varepsilon\rightarrow0$
by \eqref{eq:local-distance}. Consequently, $\chi(d_\varepsilon(u))=1$ and
$H_\varepsilon(u)=0$ for small $\varepsilon>0$, so that $u\in Z_\varepsilon$ and
\[
 m_\varepsilon\le E_\varepsilon(u)\le\max_s E_\varepsilon(\gamma(s))<m_\varepsilon ,
\]
which is a contradiction and proves \textup{(i)}.

Finally, to prove \textup{(ii)}, choose $z_\varepsilon\in Z_\varepsilon$ such that
$E_\varepsilon(z_\varepsilon)\le m_\varepsilon+\delta_\varepsilon$ and $\rho_\varepsilon-\delta_\varepsilon\le d_\varepsilon(z_\varepsilon)$. Since $d_\varepsilon(z_\varepsilon)\le r$
and $H_\varepsilon(z_\varepsilon)=0$, applying \eqref{eq:local-distance} to $z_\varepsilon$ gives
\[
 0\le\rho_\varepsilon\le d_\varepsilon(z_\varepsilon)+\delta_\varepsilon\rightarrow0\qquad\text{as }\varepsilon\rightarrow0 .
\]
This completes the proof.
\end{proof}

\subsubsection{Attainment of the minimum on $Z_\varepsilon$}
We now prove that $m_\varepsilon$ is attained for every sufficiently small $\varepsilon>0$.
By applying Ekeland's variational principle on $Z_\varepsilon$ and using
\eqref{eq:flow-signs}, we obtain a minimizing sequence $(z_k)$ for
$E_\varepsilon$ on $Z_\varepsilon$ such that
\[
 \big\|(E_\varepsilon|_{H^1_\mu(X_\varepsilon)})'(z_k)\big\|_{(T_{z_k}H^1_\mu(X_\varepsilon))'}
 \rightarrow0\qquad\text{as }k\rightarrow\infty .
\]
We then use \eqref{eq:shrinking-sublevel} to establish the compactness
of $(z_k)$, up to translations and a change of sign, for fixed $\varepsilon$.

\begin{lemma}\label{lem:fixed-attainment}
\leavevmode
\begin{enumerate}
\item[\textup{(i)}] For every sufficiently small $\varepsilon>0$, there exist $u_\varepsilon\in Z_\varepsilon$ and
$\lambda_\varepsilon>0$ such that
\begin{equation}\label{eq:attained-critical}
 E_\varepsilon(u_\varepsilon)=m_\varepsilon,\qquad
 a_\varepsilon(u_\varepsilon,v)+\lambda_\varepsilon(u_\varepsilon,v)_\varepsilon
 =\int_{\V_\varepsilon^d}|u_\varepsilon|^{p-2}u_\varepsilon v\,dm_{\V_\varepsilon^d}\qquad(v\in Y_\varepsilon).
\end{equation}
\item[\textup{(ii)}] The pairs $(u_\varepsilon,\lambda_\varepsilon)$ in \textup{(i)} may be chosen so that $\|u_\varepsilon-q_\varepsilon\|_\varepsilon\leq\rho_\varepsilon$ and
$\lambda_\varepsilon\rightarrow\omega$ as $\varepsilon\rightarrow0$.
\end{enumerate}
\end{lemma}
\begin{proof}
Since $Z_\varepsilon$ is closed in $Y_\varepsilon$ and $E_\varepsilon\geq \mathcal J_\varepsilon(\omega)-\omega\mu/2$ on $Z_\varepsilon$
by \eqref{eq:level-crossing}, Ekeland's variational principle
\cite[Theorem~1.1]{Ekeland} gives $z_k\in Z_\varepsilon$ such that
\begin{equation}\label{eq:ekeland}
 m_\varepsilon\leq E_\varepsilon(z_k)\leq m_\varepsilon+k^{-2},\qquad
 E_\varepsilon(z)\geq E_\varepsilon(z_k)-k^{-1}\|z-z_k\|_\varepsilon\qquad(z\in Z_\varepsilon).
\end{equation}
Firstly, we estimate $E_\varepsilon'(z_k)$ on $T_{z_k}Z_\varepsilon$ by applying
\eqref{eq:ekeland} along curves in $Z_\varepsilon$. For $\varepsilon$ small and
$k^{-2}\le \delta_\varepsilon$, \eqref{eq:shrinking-sublevel} gives $d_\varepsilon(z_k)\le\rho_\varepsilon<r/2$.
Since $(z_k,W_\varepsilon(z_k))_\varepsilon=0$ and $H_\varepsilon'(z_k)[W_\varepsilon(z_k)]\le-\kappa$
by \eqref{eq:graph-flow}--\eqref{eq:flow-signs}, the implicit function
theorem gives
\[
 T_{z_k}Z_\varepsilon=\{v\in Y_\varepsilon:(z_k,v)_\varepsilon=0,\ H_\varepsilon'(z_k)[v]=0\}.
\]
For $v\in T_{z_k}Z_\varepsilon$, choose a $C^1$ curve $\xi$ in $Z_\varepsilon$ with
$\xi(0)=z_k$ and $\xi'(0)=v$. By \eqref{eq:ekeland},
\[
 \pm E_\varepsilon'(z_k)[v]
 =\lim_{t\rightarrow0^+}\frac{E_\varepsilon(\xi(\pm t))-E_\varepsilon(z_k)}t
 \ge -\frac1k\lim_{t\rightarrow0^+}\frac{\|\xi(\pm t)-z_k\|_\varepsilon}t
 =-\frac{\|v\|_\varepsilon}k .
\]
To extend this estimate to $T_{z_k}H^1_\mu(X_\varepsilon)$, for every $v\in T_{z_k}H^1_\mu(X_\varepsilon)$
we set
\begin{equation}\label{eq:projection-tangent}
 v_0=v-\frac{H_\varepsilon'(z_k)[v]}{H_\varepsilon'(z_k)[W_\varepsilon(z_k)]}W_\varepsilon(z_k).
\end{equation}
By \eqref{eq:flow-signs}--\eqref{eq:flow-bounds}, $v_0\in T_{z_k}Z_\varepsilon$
and $\|v_0\|_\varepsilon\leq(1+C^2/\kappa)\|v\|_\varepsilon$, with $C,\kappa$ from
Lemma~\ref{lem:flow}. Using $E_\varepsilon'(z_k)[W_\varepsilon(z_k)]=H_\varepsilon(z_k)=0$,
we obtain
\[
 |E_\varepsilon'(z_k)[v]|=|E_\varepsilon'(z_k)[v_0]|\leq Ck^{-1}\|v\|_\varepsilon
 \qquad (v\in T_{z_k}H^1_\mu(X_\varepsilon)).
\]
For arbitrary $v\in Y_\varepsilon$, we have
\[
 v-\frac{(z_k,v)_\varepsilon}{\mu}z_k\in T_{z_k}H^1_\mu(X_\varepsilon),\qquad
 \left\|v-\frac{(z_k,v)_\varepsilon}{\mu}z_k\right\|_\varepsilon
 \le (1+\mu^{-1/2}\|z_k\|_\varepsilon)\|v\|_\varepsilon .
\]
Since $\|z_k\|_\varepsilon\le \|q_\varepsilon\|_\varepsilon+\rho_\varepsilon$ and
$E_\varepsilon'(z_k)[z_k]=A_\varepsilon(z_k)-B_\varepsilon(z_k)$, we obtain
\begin{equation}\label{eq:fixed-residual}
 \|E_\varepsilon'(z_k)+\lambda_k(z_k,\cdot)_\varepsilon\|_{Y_\varepsilon'}\leq C/k,\qquad
 \lambda_k=\frac{B_\varepsilon(z_k)-A_\varepsilon(z_k)}{\mu}.
\end{equation}

By \eqref{eq:distance-translates} and \eqref{eq:shrinking-sublevel},
for all large $k$ there exist $\sigma_k=\pm1$ and $y_k\in\V_\varepsilon^d$
such that $\|z_k-\sigma_k T_{y_k}q_\varepsilon\|_\varepsilon\le\rho_\varepsilon+1/k$.
Since $\mathcal K_\varepsilon T_y=T_y\mathcal K_\varepsilon$ for every
$y\in\V_\varepsilon^d$, the map $z\mapsto\sigma_k T_{-y_k}z$ is an isometry
of $Y_\varepsilon$ which maps $Z_\varepsilon$ onto itself and preserves $E_\varepsilon$.
Hence, replacing $z_k$ by $\sigma_k T_{-y_k}z_k$ in \eqref{eq:ekeland}
and \eqref{eq:fixed-residual}, we may assume
$\|z_k-q_\varepsilon\|_\varepsilon\le\rho_\varepsilon+1/k$.

In order to estimate $\lambda_k-\omega$, we first observe that, by
H\"older's inequality on $\V_\varepsilon^d$ and \eqref{eq:graph-gn}, for
$\|v\|_\varepsilon,\|w\|_\varepsilon\le L$ we have
\[
 |A_\varepsilon(v)-A_\varepsilon(w)|\le 2L\|v-w\|_\varepsilon,\qquad
 |B_\varepsilon(v)-B_\varepsilon(w)|\le pC_{d,p}L^{p-1}\|v-w\|_\varepsilon .
\]
Taking $L=2+(\mu+A_*)^{1/2}$ and using \eqref{eq:fixed-residual}, we obtain
\begin{equation}\label{eq:multiplier-bound}
 \left|\lambda_k-\omega\right|
 \leq C(\rho_\varepsilon+1/k)
  +\mu^{-1}\left|B_\varepsilon(q_\varepsilon)-A_\varepsilon(q_\varepsilon)-\omega\mu\right|,
\end{equation}
where \eqref{eq:normalized-integrals} gives
$B_\varepsilon(q_\varepsilon)-A_\varepsilon(q_\varepsilon)\rightarrow B_*-A_*=\omega\mu$ as $\varepsilon\rightarrow0$.
By \eqref{eq:shrinking-sublevel} and \eqref{eq:multiplier-bound},
for $\varepsilon$ sufficiently small and $k\ge k_0(\varepsilon,\delta_\varepsilon)$ we have
$k^{-2}\le \delta_\varepsilon$ and $|\lambda_k-\omega|<\omega/2$.

For such a fixed $\varepsilon$, we have
$\|z_k\|_\varepsilon\le\|q_\varepsilon\|_\varepsilon+\rho_\varepsilon+1/k$ and
$|z_k(x)|\le \varepsilon^{-d/2}\|z_k\|_\varepsilon$ for every $x\in\V_\varepsilon^d$.
Hence, after passing to a subsequence, as $k\rightarrow\infty$,
\[
 z_k\rightharpoonup u\quad\text{in }Y_\varepsilon,\qquad
 z_k(x)\rightarrow u(x)\quad(x\in\V_\varepsilon^d),\qquad
 \lambda_k\rightarrow\lambda\ge\omega/2 .
\]

For $R>0$, let $B_R=\{x\in\V_\varepsilon^d:|x|\le R\}$. Using pointwise convergence
on $B_R$ and applying H\"older's inequality on $\V_\varepsilon^d\setminus B_R$,
we obtain from \eqref{eq:graph-gn} that, for $v\in Y_\varepsilon$,
\[
 \limsup_{k\rightarrow\infty}
 \left|\int_{\V_\varepsilon^d}\big(|z_k|^{p-2}z_k-|u|^{p-2}u\big)v\,dm_{\V_\varepsilon^d}\right|
 \leq C_{d,p,\mu}\|v\|_{L^p(\V_\varepsilon^d\setminus B_R,m_{\V_\varepsilon^d})}
 \rightarrow0\qquad\text{as }R\rightarrow\infty .
\]
Passing to the limit as $k\rightarrow\infty$ in \eqref{eq:fixed-residual},
we therefore obtain
\begin{equation}\label{eq:weak-fixed}
 a_\varepsilon(u,v)+\lambda(u,v)_\varepsilon=\int_{\V_\varepsilon^d}|u|^{p-2}uv\,dm_{\V_\varepsilon^d}
 \qquad(v\in Y_\varepsilon).
\end{equation}
To prove that $z_k\rightarrow u$ in $Y_\varepsilon$ as $k\rightarrow\infty$,
set $w_k=z_k-u$. Since $z_k\rightharpoonup u$ in $Y_\varepsilon$ as
$k\rightarrow\infty$ and $\|z_k-q_\varepsilon\|_\varepsilon\le\rho_\varepsilon+1/k$, we have
\begin{equation}\label{eq:remainder-norm}
 \|w_k\|_\varepsilon^2=\|z_k-q_\varepsilon\|_\varepsilon^2-\|u-q_\varepsilon\|_\varepsilon^2+o_k(1),\qquad
 \limsup_{k\rightarrow\infty}\|w_k\|_\varepsilon\leq\rho_\varepsilon .
\end{equation}
By \eqref{eq:graph-gn}, $(z_k)$ is bounded in
$L^p(\V_\varepsilon^d,m_{\V_\varepsilon^d})$. Since $z_k(x)\rightarrow u(x)$ at each
vertex as $k\rightarrow\infty$, the Brezis--Lieb lemma
\cite[Theorem~1]{BrezisLieb} gives
\[
 B_\varepsilon(z_k)=B_\varepsilon(u)+B_\varepsilon(w_k)+o_k(1).
\]
By the definition of $\lambda_k$ in \eqref{eq:fixed-residual} and
$M_\varepsilon(z_k)=\mu$, we have
\[
 A_\varepsilon(z_k)+\lambda_k M_\varepsilon(z_k)=B_\varepsilon(z_k).
\]
Subtracting \eqref{eq:weak-fixed} with $v=u$ and using weak
convergence in $Y_\varepsilon$, we obtain
\[
 \begin{aligned}
 A_\varepsilon(w_k)+\lambda M_\varepsilon(w_k)
 &=A_\varepsilon(z_k)+\lambda_k M_\varepsilon(z_k)-A_\varepsilon(u)-\lambda M_\varepsilon(u)+o_k(1)\\
 &=B_\varepsilon(w_k)+o_k(1)\leq C_{d,p}\|w_k\|_\varepsilon^p+o_k(1)
 \end{aligned}
\]
by \eqref{eq:graph-gn}. For $l=\limsup_{k\rightarrow\infty}\|w_k\|_\varepsilon$,
it follows from \eqref{eq:remainder-norm} that
\[
 \min\{1,\omega/2\}l^2\le C_{d,p}l^p\le C_{d,p}\rho_\varepsilon^{p-2}l^2.
\]
By \eqref{eq:shrinking-sublevel}, $C_{d,p}\rho_\varepsilon^{p-2}<\min\{1,\omega/2\}$
for all sufficiently small $\varepsilon>0$, so that $l=0$ and
$z_k\rightarrow u$ in $Y_\varepsilon$ as $k\rightarrow\infty$ with $\varepsilon$ fixed.
Since $Z_\varepsilon$ is closed, $u\in Z_\varepsilon$ and $E_\varepsilon(u)=m_\varepsilon$ by \eqref{eq:ekeland}.
Taking $u_\varepsilon=u$ and $\lambda_\varepsilon=\lambda$ in \eqref{eq:weak-fixed}
gives \eqref{eq:attained-critical} and proves \textup{(i)}.
To prove \textup{(ii)}, we let $k\rightarrow\infty$ with $\varepsilon$ fixed
in $\|z_k-q_\varepsilon\|_\varepsilon\le\rho_\varepsilon+1/k$ and \eqref{eq:multiplier-bound}
and obtain
\[
 \|u_\varepsilon-q_\varepsilon\|_\varepsilon\leq\rho_\varepsilon,\qquad
 |\lambda_\varepsilon-\omega|\leq C\rho_\varepsilon+
 \mu^{-1}|B_\varepsilon(q_\varepsilon)-A_\varepsilon(q_\varepsilon)-\omega\mu|.
\]
By \eqref{eq:shrinking-sublevel} and \eqref{eq:normalized-integrals},
it follows that $\lambda_\varepsilon\rightarrow\omega$ as $\varepsilon\rightarrow0$.
This completes the proof.
\end{proof}

\subsubsection{A path through the constrained critical point}
\label{subsubsec:path-through-point}
By Lemmas~\ref{lem:local-level} and~\ref{lem:fixed-attainment},
$E_\varepsilon(u_\varepsilon)=m_\varepsilon\le c_{\V_\varepsilon^d}(\mu)$. For the reverse inequality we construct
a path from $s_\varepsilon(t_-)$ to $s_\varepsilon(t_+)$ along which $E_\varepsilon$ attains its
maximum at the critical point $u_\varepsilon$ of Lemma~\ref{lem:fixed-attainment}.

\begin{proposition}\label{prop:level-attainment}
For all sufficiently small $\varepsilon>0$, the constrained critical point $u_\varepsilon$
chosen in Lemma~\ref{lem:fixed-attainment}\textup{(ii)} satisfies
\[
 c_{\V_\varepsilon^d}(\mu)=E_\varepsilon(u_\varepsilon).
\]
\end{proposition}
\begin{proof}
In order to construct a path through $u_\varepsilon$ without changing the
endpoints $s_\varepsilon(t_-)$ and $s_\varepsilon(t_+)$, take $\eta\in C_c^\infty((t_-,t_+))$
such that $\eta=1$ in a neighborhood of $1$. Choosing $\eta$ in terms
of $K=[t_-,t_+]$ alone, we set, for $t\in K$,
\begin{equation}\label{eq:path-through-point}
 v_\varepsilon(t)=s_\varepsilon(t)+\eta(t)(u_\varepsilon-q_\varepsilon),\qquad \gamma_\varepsilon(t)=L_\varepsilon v_\varepsilon(t).
\end{equation}
By \eqref{eq:sampled-path-bound}, Lemma~\ref{lem:fixed-attainment}
and $M_\varepsilon(v_\varepsilon)-\mu=(v_\varepsilon-s_\varepsilon,v_\varepsilon+s_\varepsilon)_\varepsilon$, we obtain
\[
 \|v_\varepsilon-s_\varepsilon\|_{C^2(K;Y_\varepsilon)}\leq C_K\rho_\varepsilon,\qquad
 \|M_\varepsilon(v_\varepsilon(\cdot))-\mu\|_{C^2(K)}\leq C_{d,p,\mu,K}\rho_\varepsilon .
\]
In particular, $M_\varepsilon(v_\varepsilon(t))\geq\mu/2$ on $K$ for small $\varepsilon$, so by
\eqref{eq:path-through-point} we have
\[
 \|\gamma_\varepsilon-s_\varepsilon\|_{C^2(K;Y_\varepsilon)}\leq C_{d,p,\mu,K}\rho_\varepsilon,\qquad
 \gamma_\varepsilon(t_\pm)=s_\varepsilon(t_\pm),\quad \gamma_\varepsilon(1)=L_\varepsilon u_\varepsilon=u_\varepsilon .
\]
Consequently, by \eqref{eq:endpoint-limits},
$\xi_\varepsilon(s):=\gamma_\varepsilon((1-s)t_-+st_+)$ defines a path in
$\Gamma_{\V_\varepsilon^d}$ joining $s_\varepsilon(t_-)$ to $s_\varepsilon(t_+)$.

To compare $f_\varepsilon(t):=E_\varepsilon(\gamma_\varepsilon(t))$ with $e(t)$ in $C^2(K)$,
we use the fact that for any $C^2$ curve $z$ in $Y_\varepsilon$,
\[
 (E_\varepsilon(z))'=E_\varepsilon'(z)[z'],\qquad
 (E_\varepsilon(z))''=E_\varepsilon''(z)[z',z']+E_\varepsilon'(z)[z''] .
\]
By \eqref{eq:hessian-continuity} with $\theta=\min\{1,p-2\}$ and
Lemma~\ref{lem:sampled-dilation},
\begin{equation}\label{eq:path-curvature}
 \|f_\varepsilon-e\|_{C^2(K)}
 \leq C_{d,p,\mu,K}(\rho_\varepsilon+\rho_\varepsilon^\theta)
       +\|E_\varepsilon(s_\varepsilon(\cdot))-e\|_{C^2(K)}\rightarrow0
 \qquad\text{as }\varepsilon\rightarrow0 .
\end{equation}
Since $M_\varepsilon(\gamma_\varepsilon(t))=\mu$ and $\gamma_\varepsilon(1)=u_\varepsilon$ by
\eqref{eq:path-through-point}, it follows from \eqref{eq:attained-critical} that
\[
 f_\varepsilon'(1)=E_\varepsilon'(u_\varepsilon)[\gamma_\varepsilon'(1)]
 =-\lambda_\varepsilon(u_\varepsilon,\gamma_\varepsilon'(1))_\varepsilon
 =-\frac{\lambda_\varepsilon}{2}\left.\frac d{dt}M_\varepsilon(\gamma_\varepsilon(t))\right|_{t=1}=0 .
\]
By Lemma~\ref{lem:euclidean}, $e''(1)<0$ and $e(t)<e(1)$ for $t\ne1$.
Hence there exist $\tau,\nu,g>0$, depending only on $d,p,\mu,K$, with
$[1-\tau,1+\tau]\subset(t_-,t_+)$ and
\[
 \max_{|t-1|\le\tau}e''(t)\le-2\nu,\qquad
 \max_{t\in K,\,|t-1|\ge\tau}e(t)=e(1)-g .
\]
Taking $\varepsilon$ so small that $\|f_\varepsilon-e\|_{C^2(K)}<\min\{\nu,g/4\}$
by \eqref{eq:path-curvature} and using $f_\varepsilon'(1)=0$, we obtain
\begin{equation}\label{eq:path-maximum}
 \begin{aligned}
 f_\varepsilon(t)&\leq f_\varepsilon(1)-\tfrac{\nu}{2}|t-1|^2
      &&(|t-1|\leq\tau),\\
 f_\varepsilon(t)&\leq e(1)-3g/4\leq f_\varepsilon(1)-g/2
      &&(t\in K,\ |t-1|\geq\tau).
 \end{aligned}
\end{equation}
Since $\max_{t\in K}f_\varepsilon(t)=f_\varepsilon(1)$, by \eqref{eq:mp-path-class},
\eqref{eq:attained-critical} and \eqref{eq:local-level} we obtain
\begin{equation}\label{eq:level-attainment}
 \begin{aligned}
 c_{\V_\varepsilon^d}(\mu)
 &\le \inf_{\substack{\gamma\in\Gamma_{\V_\varepsilon^d}\\
       \gamma(0)=s_\varepsilon(t_-),\,\gamma(1)=s_\varepsilon(t_+)}}
       \max_{s\in[0,1]}E_\varepsilon(\gamma(s))\\
 &\le \max_{s\in[0,1]}E_\varepsilon(\xi_\varepsilon(s))=E_\varepsilon(u_\varepsilon)=m_\varepsilon\le c_{\V_\varepsilon^d}(\mu).
 \end{aligned}
\end{equation}
Thus $u_\varepsilon$ attains both the mountain-pass level defined in
\eqref{eq:mp-path-class} and the one obtained by fixing the endpoints
$s_\varepsilon(t_-)$ and $s_\varepsilon(t_+)$.
This completes the proof.
\end{proof}

\pagebreak[3]
\subsection{Convergence of mountain-pass levels and positive solutions}
We are now in a position to prove Theorem~\ref{thm:lattice}.\par\nopagebreak
\begin{proof}[Proof of Theorem~\ref{thm:lattice}]
Firstly, we prove \textup{(i)}. For $\gamma\in\Gamma_{\V_\varepsilon^d}$,
Lemma~\ref{lem:endpoint-signs} gives
$N_\varepsilon(\gamma(0))\ge\omega\mu/2>0>N_\varepsilon(\gamma(1))$.
By continuity of $s\mapsto N_\varepsilon(\gamma(s))$, there exists $s\in(0,1)$
with $N_\varepsilon(\gamma(s))=0$, and
$M_\varepsilon(\gamma(s))=\mu$ gives
\[
 \max_{0\leq r\leq1}E_\varepsilon(\gamma(r))\geq E_\varepsilon(\gamma(s))
 =J_{\omega,\varepsilon}(\gamma(s))-\frac{\omega\mu}{2}\geq \mathcal J_\varepsilon(\omega)-\frac{\omega\mu}{2}.
\]
Taking the infimum over $\gamma\in\Gamma_{\V_\varepsilon^d}$ and using
Lemma~\ref{lem:nehari-level}, $J_{\omega,\R^d}(\varphi_\mu)=E_{\R^d}(\varphi_\mu)+\omega\mu/2$
and \eqref{eq:levels-upper}, we obtain
\[
 E_{\R^d}(\varphi_\mu)-C_{d,p,\mu}\varepsilon^{\beta(d,p)}
 \leq \mathcal J_\varepsilon(\omega)-\frac{\omega\mu}{2}\leq c_{\V_\varepsilon^d}(\mu)
 \leq E_{\R^d}(\varphi_\mu)+C_{d,p,\mu,a}\varepsilon .
\]

Similarly, for $\gamma\in\Gamma_{\R^d}$, Lemma~\ref{lem:endpoint-signs}
gives $N_\omega(\gamma(0))>0>N_\omega(\gamma(1))$. Thus, by
Lemma~\ref{lem:euclidean} and \eqref{eq:levels-upper},
\[
 E_{\R^d}(\varphi_\mu)=J_{\omega,\R^d}(\varphi_\mu)-\frac{\omega\mu}{2}
 \le c_{\R^d}(\mu)\le E_{\R^d}(\varphi_\mu)
 =\Big(\frac12-\frac1\alpha\Big)A_*>0 .
\]
Since $\varepsilon\le \varepsilon^{\beta(d,p)}$ for $0<\varepsilon\le1$, we obtain
$|c_{\V_\varepsilon^d}(\mu)-c_{\R^d}(\mu)|\le C_{d,p,\mu,a}\varepsilon^{\beta(d,p)}$,
which proves \textup{(i)}.

To prove \textup{(ii)}, let $u_\varepsilon$ be the constrained critical
point chosen in Lemma~\ref{lem:fixed-attainment}\textup{(ii)}.
By Proposition~\ref{prop:level-attainment}, we have
$E_\varepsilon(u_\varepsilon)=c_{\V_\varepsilon^d}(\mu)$. Thus, it remains to show that
$u_\varepsilon>0$ and $\hat{\mathcal A}_\varepsilon u_\varepsilon\rightarrow\varphi_\mu$
in $H^1(\R^d)$ as $\varepsilon\rightarrow0$.
Since $0\le u_\varepsilon^-\le|u_\varepsilon-q_\varepsilon|$ by the positivity of $q_\varepsilon$, it follows
from \eqref{eq:graph-gn} and Lemma~\ref{lem:fixed-attainment}\textup{(ii)} that
\begin{equation}\label{eq:negative-part}
 B_\varepsilon(u_\varepsilon^-)^{1/p}\leq B_\varepsilon(u_\varepsilon-q_\varepsilon)^{1/p}\leq C_{d,p}^{1/p}\|u_\varepsilon-q_\varepsilon\|_\varepsilon
 \leq C_{d,p}^{1/p}\rho_\varepsilon\rightarrow0\qquad\text{as }\varepsilon\rightarrow0 .
\end{equation}

Testing \eqref{eq:attained-critical} with $-u_\varepsilon^-$ and using
$(a-b)(b^--a^-)\ge|a^--b^-|^2$ for $a,b\in\R$ and
$\lambda_\varepsilon\ge\omega_\mu/2$ for small $\varepsilon$, we obtain
\[
 \begin{aligned}
 \min\{1,\omega_\mu/2\}\|u_\varepsilon^-\|_\varepsilon^2
 &\leq A_\varepsilon(u_\varepsilon^-)+\lambda_\varepsilon M_\varepsilon(u_\varepsilon^-)
 \leq B_\varepsilon(u_\varepsilon^-)\\
 &= B_\varepsilon(u_\varepsilon^-)^{(p-2)/p} B_\varepsilon(u_\varepsilon^-)^{2/p}
 \leq C_{d,p}^{2/p}B_\varepsilon(u_\varepsilon^-)^{(p-2)/p}\|u_\varepsilon^-\|_\varepsilon^2 .
 \end{aligned}
\]
By \eqref{eq:negative-part} and $p>2$, we have
$C_{d,p}^{2/p}B_\varepsilon(u_\varepsilon^-)^{(p-2)/p}<\min\{1,\omega_\mu/2\}$ for all
sufficiently small $\varepsilon$. Hence $u_\varepsilon^-=0$, and Lemma~\ref{lem:positive}
gives $u_\varepsilon>0$ on $\V_\varepsilon^d$.

For the convergence of the extensions, we apply Lemmas~\ref{lem:l2-extension}
and~\ref{lem:sampled-dilation} to $u_\varepsilon-q_\varepsilon$ and $q_\varepsilon=s_\varepsilon(1)$,
respectively, and obtain
\postdisplaypenalty=10000
\[
 \|\hat{\mathcal A}_\varepsilon u_\varepsilon-\varphi_\mu\|_{H^1(\R^d)}
 \leq C_d\rho_\varepsilon+\|\hat{\mathcal A}_\varepsilon q_\varepsilon-\varphi_\mu\|_{H^1(\R^d)}
 \rightarrow0\qquad\text{as }\varepsilon\rightarrow0 .
\]
By Lemma~\ref{lem:fixed-attainment}\textup{(ii)}, $\lambda_\varepsilon\rightarrow\omega_\mu$
as $\varepsilon\rightarrow0$, which proves \textup{(ii)} with $y_\varepsilon=0$.
This completes the proof.
\end{proof}

\section{Normalized mountain-pass solutions on metric grids}\label{sec:metric}
In this section, we extend the results obtained in
Sections~\ref{sec:critical} and~\ref{sec:levels} to $\mathcal G_\varepsilon^d$
and prove Theorems~\ref{thm:critical-metric} and~\ref{thm:metric}.
Throughout this section, we take $d\ge2$, $X_\varepsilon=\mathcal G_\varepsilon^d$ and use the
notation of Section~\ref{sec:preliminaries}.

Compared with the proofs on $\V_\varepsilon^d$, an additional difficulty arises
from the fact that a function on $\mathcal G_\varepsilon^d$ is not determined
by its values at the vertices. Indeed, in view of
\eqref{eq:reverse-extension}, to deduce convergence in $Y_\varepsilon$ from
convergence of the piecewise-affine extensions, we also need to estimate
$A_\varepsilon(u-\widetilde{\hat u})$. For $p=2+4/d$, we use the sharp
Gagliardo--Nirenberg inequality on $\R^d$ in the proof of
Theorem~\ref{thm:critical-metric}\textup{(i)}. For positive solutions $v_n$
satisfying \eqref{eq:grid-limit-omega}, we use $-d v_n''+\lambda_n v_n=v_n^{p-1}$
on each edge and the Kirchhoff condition at each vertex.
For $2+4/d<p<2^*$, we use the convergence of the action ground-state level at
frequency $\omega_\mu$ and the sharp Gagliardo--Nirenberg inequality
on $\R^d$.

\subsection{The mass-critical problem}
To prove Theorem~\ref{thm:critical-metric}, we first determine how
the term of order $\varepsilon^2$ in \eqref{eq:critical-action} changes on
$\mathcal G_\varepsilon^d$. Let $p=2+4/d$, $K=[1/2,11]$ and $T=\|\nabla Q_*\|_2^2$,
and take $q=q_{\tau,a}$ as in Section~\ref{subsec:lattice-expansion}.
Here $J_{\tau,\varepsilon}$ denotes the action at frequency $\tau$ on $\mathcal G_\varepsilon^d$.

\subsubsection{Second-order expansion on the metric grid}
To see why the restriction of $q$ to $\mathcal G_\varepsilon^d$ needs to be
modified, consider an edge parallel to $e_j$. Since
$-\Delta q+\tau q=q^{p-1}$ on $\R^d$, we have
\[
 R_j:=-\partial_{jj}q+\frac{\tau q-q^{p-1}}d
     =-\partial_{jj}q+\frac{\Delta q}d,\qquad \sum_{j=1}^d R_j=0 .
\]
In order to compensate for $R_j$ without changing the values of $q$
at the vertices, let $c$ be the midpoint of the edge $\e$ and write
$x=c+(z-\varepsilon/2)e_j$ for $0\le z\le \varepsilon$. We then set
\begin{equation}\label{eq:critical-trial}
 b(x)=q(x)-R_j(c)\beta(z),\qquad \beta(z)=z(\varepsilon-z)/2 .
\end{equation}
Since $\beta(0)=\beta(\varepsilon)=0$ and $\beta''=-1$, the function
$b=b_{\varepsilon,\tau,a}\in Y_\varepsilon$ satisfies
\[
 b(k)=q(k)\quad(k\in\V_\varepsilon^d),\qquad
 -b''(x)=-\partial_{jj}q(x)-R_j(c)\quad(x\in \e).
\]

We shall show that for $b$ in \eqref{eq:critical-trial}, the
coefficient $D_1$ in \eqref{eq:critical-action} is replaced by
\begin{equation}\label{eq:grid-coefficient}
 D_2=\sum_{j=1}^d\left\|\partial_{jj}Q_*-\frac{\Delta Q_*}{d}\right\|_2^2
 =D_1-\frac1d\|\Delta Q_*\|_2^2
 =\frac{2(d-1)}{3d}D_1>0 .
\end{equation}
Since $Q_*$ is radial, a rotation through $\pi/4$ in the first two
coordinates gives
\[
 \begin{aligned}
 4\|\partial_{11}Q_*\|_2^2
 &=\|\partial_{11}Q_*+2\partial_{12}Q_*+\partial_{22}Q_*\|_2^2\\
 &=2\|\partial_{11}Q_*\|_2^2+6\|\partial_{12}Q_*\|_2^2,
 \end{aligned}
\]
where $\partial_{ii}Q_*\,\partial_{12}Q_*$ is odd in $x_1$ for
$i=1,2$ and $(\partial_{11}Q_*,\partial_{22}Q_*)_2=\|\partial_{12}Q_*\|_2^2$
by integration by parts. Hence $\|\Delta Q_*\|_2^2
=D_1+d(d-1)\|\partial_{12}Q_*\|_2^2=(d+2)D_1/3$,
which proves \eqref{eq:grid-coefficient}.

\begin{samepage}
We now estimate $M_\varepsilon(b)$, $J_{\tau,\varepsilon}(b)$ and $J_{\tau,\varepsilon}'(b)$
together with their derivatives with respect to $\tau$.

\begin{lemma}\label{lem:grid-trial}
There exist $C_d,\varepsilon_d>0$, depending only on $d$, such that for $0<\varepsilon<\varepsilon_d$,
$\tau\in K$, $a\in\R^d$ and $m=0,1$, the following estimates hold.
\begin{enumerate}
\item[\textup{(i)}] The mass and action of $b=b_{\varepsilon,\tau,a}$ satisfy
\begin{equation}\label{eq:grid-action}
 \big|\partial_\tau^m(M_\varepsilon(b)-\mu_*)\big|
 +\left|\partial_\tau^m\left(J_{\tau,\varepsilon}(b)-\frac{\tau\mu_*}{2}
                    +\frac{\varepsilon^2\tau^2D_2}{24}\right)\right|\le C_d\varepsilon^4 .
\end{equation}
\item[\textup{(ii)}] The functional $\mathcal R=J_{\tau,\varepsilon}'(b)$ satisfies
\begin{equation}\label{eq:grid-residual}
 \|\partial_\tau^m\mathcal R\|_{Y_\varepsilon'}\le C_d\varepsilon^2 .
\end{equation}
\end{enumerate}
\end{lemma}
\end{samepage}

\begin{proof}
To prove \textup{(i)}, we first estimate $b/q$ on each edge. Since
$|R_j(c)|\le C_d q(c)$ and $|\nabla\log q|\le C_d$ by
\eqref{eq:critical-profile-decay}, we have $q(c)/q(x)\le e^{C_d\varepsilon}$
on the edge with midpoint $c$. Thus \eqref{eq:critical-trial} and
$|\partial_\tau q(x)|\le C_d(1+|x-a|)q(x)$ give
\begin{equation}\label{eq:grid-ratio}
 \left|\frac{b(x)}{q(x)}-1\right|\le C_d\varepsilon^2,\qquad
 \left|\partial_\tau\frac{b(x)}{q(x)}\right|\le C_d\varepsilon^2(1+|x-a|).
\end{equation}
In particular, since $q>0$, we have $b\ge q/2>0$ on $\mathcal G_\varepsilon^d$
for all sufficiently small $\varepsilon>0$.

For $g=q^2,q^p,|\partial_jq|^2,qR_j,q^{p-1}R_j,R_j^2$,
by \eqref{eq:critical-profile-decay} and \eqref{eq:critical-quadrature},
\eqref{eq:critical-sum} holds for $m=0,1$. Integrating in the direction
$e_j$, we obtain
\begin{equation}\label{eq:grid-sum}
 \begin{aligned}
 \varepsilon^{d-1}\sum_{k\in\V_\varepsilon^d}\int_{\e_{k,j}}\partial_\tau^m g\,ds
 &=\int_0^1 \varepsilon^d\sum_{k\in\V_\varepsilon^d}\partial_\tau^m g(k+\theta \varepsilon e_j)\,d\theta\\
 &=\int_{\R^d}\partial_\tau^m g(x)\,dx+O_d(\varepsilon^4).
 \end{aligned}
\end{equation}
In particular, $\partial_\tau^m(J_{\tau,\varepsilon}(R_\varepsilon q)-\tau\mu_*/2)=O_d(\varepsilon^4)$.

To compute $J_{\tau,\varepsilon}(b)-J_{\tau,\varepsilon}(R_\varepsilon q)$, set
$P_\tau(t)=\tau t^2/2-|t|^p/p$. On an edge $\e$ parallel to $e_j$,
$b-q=-R_j(c)\beta$ is zero at both endpoints. Integrating by parts
and using $-\partial_{jj}q+P_\tau'(q)/d=R_j$, we obtain
\[
 \begin{aligned}
 \int_\e\left(q'(b-q)'+\frac1dP_\tau'(q)(b-q)\right)ds
 &=-R_j(c)\int_0^\varepsilon R_j(x)\beta(z)\,dz\\
 &=-\frac{\varepsilon^3}{12}R_j(c)^2+O_d(\varepsilon^5\vartheta_a(c)),\\
 \frac12\int_\e|(b-q)'|^2\,ds
 &=\frac12R_j(c)^2\int_0^\varepsilon|\beta'(z)|^2\,dz
 =\frac{\varepsilon^3}{24}R_j(c)^2 ,
 \end{aligned}
\]
where $x=c+(z-\varepsilon/2)e_j$, $\vartheta_a(c)=C_de^{-c_d|c-a|}$ and we
used $\int_0^\varepsilon\beta\,dz=\varepsilon^3/12$ and $\int_0^\varepsilon(z-\varepsilon/2)\beta\,dz=0$.
Moreover, by Taylor's formula and \eqref{eq:grid-ratio}, for $r=2,p$,
\[
 \int_\e|b^r-q^r-rq^{r-1}(b-q)|\,ds
 \le C_d \varepsilon^4\int_\e q^r\,ds\le C_d \varepsilon^5\vartheta_a(c) .
\]
Using again $\int_0^\varepsilon(z-\varepsilon/2)\beta(z)\,dz=0$, we obtain, for $r=2,p$,
\[
 \int_\e q^{r-1}(b-q)\,ds
 =-\frac{\varepsilon^3}{12}q(c)^{r-1}R_j(c)+O_d(\varepsilon^5\vartheta_a(c)).
\]
Summing over the edges and applying \eqref{eq:critical-sum} and
\eqref{eq:grid-sum}, we obtain
\begin{equation}\label{eq:grid-integrals}
 \begin{aligned}
 M_\varepsilon(b)&=\mu_*-\frac{\varepsilon^2}{6d}\int_{\R^d}q\sum_j R_j\,dx+O_d(\varepsilon^4),\\
 B_\varepsilon(b)&=\|q\|_p^p-\frac{p\varepsilon^2}{12d}\int_{\R^d}q^{p-1}\sum_j R_j\,dx+O_d(\varepsilon^4),\\
 J_{\tau,\varepsilon}(b)-J_{\tau,\varepsilon}(R_\varepsilon q)
 &=-\frac{\varepsilon^2}{24}\sum_j\|R_j\|_2^2+O_d(\varepsilon^4).
 \end{aligned}
\end{equation}
Since $\sum_jR_j=0$ and $\sum_j\|R_j\|_2^2=\tau^2 D_2$,
\eqref{eq:grid-integrals} gives \eqref{eq:grid-action} for $m=0$.
For $m=1$, let $z_0=b/q-1$. By \eqref{eq:grid-ratio} and Taylor's
formula, for $r=2,p$ and $\varepsilon$ small enough that $|z_0|\le1/2$,
\[
 \begin{aligned}
 \big|\partial_\tau\{q^r[(1+z_0)^r-1-rz_0]\}\big|
 &\le C_d q^r\big((1+|x-a|)|z_0|^2+|z_0|\,|\partial_\tau z_0|\big)\\
 &\le C_d\varepsilon^4\vartheta_a(x).
 \end{aligned}
\]
Applying \eqref{eq:critical-sum} and \eqref{eq:grid-sum} to the derivatives
in $\tau$ at fixed $\varepsilon,a$, we obtain
\begin{equation}\label{eq:grid-integral-derivatives}
 \begin{aligned}
 \partial_\tau M_\varepsilon(b)&=O_d(\varepsilon^4),\qquad
 \partial_\tau B_\varepsilon(b)=\|Q_*\|_p^p+O_d(\varepsilon^4),\\
 \partial_\tau J_{\tau,\varepsilon}(b)
 &=\frac{\mu_*}{2}-\frac{\varepsilon^2}{12}\sum_j(R_j,\partial_\tau R_j)_2+O_d(\varepsilon^4)
 =\frac{\mu_*}{2}-\frac{\varepsilon^2\tau D_2}{12}+O_d(\varepsilon^4),
 \end{aligned}
\end{equation}
which proves \eqref{eq:grid-action} for $m=1$.

To prove \textup{(ii)}, let $\psi\in Y_\varepsilon$. Integrating by parts on
each edge, we obtain
\[
 \partial_\tau^m\mathcal R[\psi]=\varepsilon^{d-1}\sum_\e\int_\e
 \partial_\tau^m\big(-b''+(\tau b-b^{p-1})/d\big)\psi\,ds
 -\varepsilon^{d-1}\sum_k\psi(k)\sum_{\e\succ k}\frac{d}{dx_\e}(\partial_\tau^m b)(k).
\]
To estimate the two terms on the right-hand side, let $c_\e$ be the
midpoint of an edge $\e$ parallel to $e_j$. Since
$\sum_j\partial_\tau^m R_j=0$ for $m=0,1$,
Taylor's formula, \eqref{eq:critical-trial} and \eqref{eq:grid-ratio} give
\begin{equation}\label{eq:grid-edge-derivative}
 \begin{aligned}
 \partial_\tau^m\big(-b''+(\tau b-b^{p-1})/d\big)
 &=(z-\varepsilon/2)\partial_j\partial_\tau^m R_j(c_\e)+O_d(\varepsilon^2\vartheta_a(c_\e)),\\
 \sum_{\e\succ k}\frac{d}{dx_\e}(\partial_\tau^m b)(k)
 &=-\frac \varepsilon2\sum_{j,\pm}\partial_\tau^m R_j(k\pm \varepsilon e_j/2)
 =O_d(\varepsilon^3\vartheta_a(k)).
 \end{aligned}
\end{equation}
Letting $\bar\psi_\e=\varepsilon^{-1}\int_\e\psi\,ds$, by the Poincar\'e
inequality on $\e$ and the fundamental theorem of
calculus, for every endpoint $k$ of $\e$ we have
\[
 \|\psi-\bar\psi_\e\|_{L^2(\e)}\le (\varepsilon/\pi)\|\psi'\|_{L^2(\e)},\qquad
 \varepsilon|\psi(k)|^2\le 2\int_\e|\psi|^2\,ds+2\varepsilon^2\int_\e|\psi'|^2\,ds .
\]
Since $\|z-\varepsilon/2\|_{L^2(0,\varepsilon)}=\varepsilon^{3/2}/\sqrt{12}$ and each vertex
belongs to $2d$ edges, we obtain
\begin{equation}\label{eq:grid-psi}
 \begin{aligned}
 \left|\int_0^\varepsilon(z-\varepsilon/2)(\psi-\bar\psi_\e)\,dz\right|
 &\le C \varepsilon^{5/2}\|\psi'\|_{L^2(\e)},\\
 \varepsilon^d\sum_{k\in \V_\varepsilon^d}|\psi(k)|^2
 &\le C_d\big(M_\varepsilon(\psi)+\varepsilon^2 A_\varepsilon(\psi)\big).
 \end{aligned}
\end{equation}
Since $\int_0^\varepsilon(z-\varepsilon/2)\bar\psi_\e\,dz=0$, we obtain from
\eqref{eq:grid-edge-derivative} and \eqref{eq:grid-psi} by the
Cauchy--Schwarz inequality on the edges and on $\V_\varepsilon^d$
\[
 \begin{aligned}
 |\partial_\tau^m\mathcal R[\psi]|
 &\le C_d \varepsilon^{d-1}\sum_\e \vartheta_a(c_\e)
      \left(\varepsilon^{5/2}\|\psi'\|_{L^2(\e)}+\varepsilon^2\int_\e|\psi|\,ds\right)
      +C_d \varepsilon^{d+2}\sum_{k\in \V_\varepsilon^d}\vartheta_a(k)|\psi(k)|\\
 &\le C_d\varepsilon^2\left(A_\varepsilon(\psi)^{1/2}+M_\varepsilon(\psi)^{1/2}
           +\bigl(M_\varepsilon(\psi)+\varepsilon^2 A_\varepsilon(\psi)\bigr)^{1/2}\right)
 \le C_d\varepsilon^2\|\psi\|_\varepsilon ,
 \end{aligned}
\]
which gives \eqref{eq:grid-residual} for $m=0,1$. This completes the proof.
\end{proof}

To apply Lemma~\ref{lem:critical-minimizers} on $\mathcal G_\varepsilon^d$, we
take $b=b_{\varepsilon,1,0}$ in \eqref{eq:critical-trial} and set
$w=(\mu_*/M_\varepsilon(b))^{1/2}b$. By \eqref{eq:grid-action} and
\eqref{eq:grid-integrals}, we obtain
\begin{equation}\label{eq:grid-negative}
 M_\varepsilon(w)=\mu_*,\qquad
 \mathcal E_\varepsilon(\mu_*)\le E_\varepsilon(w)=-\frac{\varepsilon^2D_2}{24}+O_d(\varepsilon^4)
 \quad\text{as }\varepsilon\rightarrow0 .
\end{equation}
Since $D_2>0$, it follows from \eqref{eq:mesh-scaling} that
$\mathcal E_1(\mu_*)=\varepsilon^2\mathcal E_\varepsilon(\mu_*)<0$ for small $\varepsilon>0$.

\subsubsection{Finite-dimensional reduction}
With the estimates in Lemma~\ref{lem:grid-trial} at hand, we can now
apply the finite-dimensional reduction in Section~\ref{subsec:lattice-reduction}
to the mass-critical problem on $\mathcal G_\varepsilon^d$.
For $m=\mu_*-\delta$ and $\eta=|\delta|+\varepsilon^2$, set
$w=w_{\tau,a}=(m/M_\varepsilon(b))^{1/2}b$ with $b$ given by \eqref{eq:critical-trial}.
We define $N_{\tau,a}$ and $\Phi_{\tau,a}$ as in \eqref{eq:critical-chart},
using the inner product on $L^2(\mathcal G_\varepsilon^d,m_{\mathcal G_\varepsilon^d})$.

\begin{lemma}\label{lem:grid-reduction}
For $\eta$ sufficiently small in terms of $d$, the conclusions of
Lemma~\ref{lem:critical-reduction} hold on $\mathcal G_\varepsilon^d$ with
$D_2$ in place of $D_1$. In particular, uniformly for $\tau\in K$
and $a\in\R^d$,
\begin{align}
 F(\tau,a)&=\frac{\delta\tau}2-\frac{\varepsilon^2\tau^2D_2}{24}
                 +O_d(\eta^2),\label{eq:grid-value}\\
 \partial_\tau F(\tau,a)&=\frac\delta2-\frac{\varepsilon^2\tau D_2}{12}
            +o(\eta)\qquad\text{as }\eta\rightarrow0^+ .\label{eq:grid-derivative}
\end{align}
\end{lemma}
\begin{proof}
To adapt the proof of Lemma~\ref{lem:critical-reduction} to
$\mathcal G_\varepsilon^d$, we first check that the derivatives of
$b-q$ with respect to $\tau$ and $a$ tend to zero in $Y_\varepsilon$ as
$\varepsilon\rightarrow0$. Indeed, by \eqref{eq:critical-trial} and
\eqref{eq:critical-profile-decay}, on each edge with midpoint $c$,
\begin{equation}\label{eq:grid-correction}
 |\partial_{\tau,a}^\gamma(b-q)|+\varepsilon|(\partial_{\tau,a}^\gamma(b-q))'|
 \le C_{d,\gamma}\varepsilon^2 e^{-c_d|c-a|}\qquad(|\gamma|\le3).
\end{equation}
Squaring, integrating on the edges and summing, we obtain
\[
 \|\partial_{\tau,a}^\gamma(b-R_\varepsilon q)\|_\varepsilon^2
 \le C_{d,\gamma}\varepsilon^{d+2}\sum_{k\in\V_\varepsilon^d}e^{-2c_d|k-a|}
 \le C_{d,\gamma}'\varepsilon^2\qquad(|\gamma|\le3).
\]
For $(b_i)=(w,\partial_\tau w,\nabla_a w)$ and
$(g_i)=(q,\partial_\tau q,\nabla_a q)$, we obtain
\eqref{eq:critical-gram} as in the proof of
Lemma~\ref{lem:critical-reduction}\textup{(i)}, since
\eqref{eq:grid-action}, \eqref{eq:grid-correction} and
\eqref{eq:critical-quadrature} give
\[
 \sup_{\tau,a}\max_{i,j}|(b_i,b_j)_\varepsilon-(g_i,g_j)_2|\rightarrow0
 \qquad\text{as }\eta\rightarrow0^+ .
\]

For $\mathcal F=E_\varepsilon\circ\Phi_{\tau,a}$, we next prove that
$\mathcal F''(0)[v,v]\ge c_d\|v\|_\varepsilon^2$ for every $v\in N_{\tau,a}$.
By \eqref{eq:critical-chart} and \eqref{eq:grid-residual},
\[
 \mathcal F''(0)[v,v]= A_\varepsilon(v)+\lambda_w M_\varepsilon(v)
 -(p-1)\int_{X_\varepsilon}w^{p-2}v^2\,dm_{X_\varepsilon},
 \qquad \lambda_w=\frac{B_\varepsilon(w)-A_\varepsilon(w)}m=\tau+O_d(\eta).
\]
Arguing by contradiction as in the proof of
Lemma~\ref{lem:critical-reduction}\textup{(i)}, we may choose
$(\varepsilon_n,\delta_n,\tau_n,a_n)$ with $\eta_n=|\delta_n|+\varepsilon_n^2\rightarrow0^+$
as $n\rightarrow\infty$ and
\[
 v_n\in N_{\tau_n,a_n},\qquad \|v_n\|_{\varepsilon_n}=1,\qquad
 \mathcal F_n''(0)[v_n,v_n]\le1/n ,
\]
where $\mathcal F_n,w_n,\lambda_{w_n}$ denote $\mathcal F,w,\lambda_w$ at $(\varepsilon_n,\delta_n,\tau_n,a_n)$.
After translations by vectors in $\V_{\varepsilon_n}^d$ and passage to a
subsequence, we may assume that $a_n\in[0,\varepsilon_n)^d$ and
$\tau_n\rightarrow\tau_0\in K$ as $n\rightarrow\infty$.

Let $b_{i,n}$ and $g_i$ be evaluated at $(\varepsilon_n,\delta_n,\tau_n,a_n)$ and
$(\tau_0,0)$, respectively. By \eqref{eq:grid-action} and
\eqref{eq:grid-correction}, for every $R>0$,
\[
 |U_{\varepsilon_n}b_{i,n}(x,j,t)|\le C_de^{-c_d|x|},\qquad
 U_{\varepsilon_n}b_{i,n}\rightarrow g_i\quad\text{uniformly on }\Omega_R
 \quad\text{as }n\rightarrow\infty ,
\]
where $\Omega_R$ is as in the proof of
Lemma~\ref{lem:critical-reduction}\textup{(i)}. Hence
\eqref{eq:weighted-outside} holds on $\mathcal G_{\varepsilon_n}^d$ as well.
Since $\|\nabla \mathcal A_{\varepsilon_n}v_n\|_2^2\le A_{\varepsilon_n}(v_n)$ by
\eqref{eq:edge-defect}, repeating the argument following
\eqref{eq:critical-normal-form} we obtain, up to a subsequence,
\[
 \mathcal A_{\varepsilon_n}v_n\rightharpoonup v\quad\text{in }H^1(\R^d),\qquad
 \int_{X_{\varepsilon_n}}w_n^{p-2}v_n^2\,dm_{X_{\varepsilon_n}}
 \rightarrow\int_{\R^d}q_{\tau_0,0}^{p-2}v^2\,dx
 \quad\text{as }n\rightarrow\infty ,
\]
with $(v,g_i)_2=0$ for $0\le i\le d+1$. Thus, by
\eqref{eq:extension-l2} and \eqref{eq:critical-euclidean-form},
\[
 c_d\|v\|_{H^1}^2\le\langle L_{\tau_0,0}v,v\rangle
 \le\liminf_{n\rightarrow\infty}\mathcal F_n''(0)[v_n,v_n]\le0 .
\]
Since $v=0$ and $\|v_n\|_{\varepsilon_n}=1$, we obtain
\[
 0<\min\{1,\tau_0\}
 \le\liminf_{n\rightarrow\infty}(A_{\varepsilon_n}(v_n)+\lambda_{w_n} M_{\varepsilon_n}(v_n))
 =\liminf_{n\rightarrow\infty}\mathcal F_n''(0)[v_n,v_n]\le0 .
\]
This contradiction proves that $\mathcal F''(0)[v,v]\ge c_d\|v\|_\varepsilon^2$ for
$v\in N_{\tau,a}$. By \eqref{eq:hessian-continuity} and
\eqref{eq:grid-residual}, we obtain \eqref{eq:critical-contraction}
as in the proof of Lemma~\ref{lem:critical-reduction}\textup{(i)}.
Hence, for $r=r(d)>0$ sufficiently small, the contraction mapping
theorem and Taylor's formula give a unique critical point $v_{\tau,a}$
of $\mathcal F$ in $\{v\in N_{\tau,a}:\|v\|_\varepsilon<r\}$ with
\[
 \|v_{\tau,a}\|_\varepsilon\le C_d\eta,\qquad
 \mathcal F(v)-\mathcal F(v_{\tau,a})\ge c_d\|v-v_{\tau,a}\|_\varepsilon^2
 \quad(v\in N_{\tau,a},\ \|v\|_\varepsilon<r).
\]

By \eqref{eq:critical-profile-decay}, \eqref{eq:grid-action} and
\eqref{eq:grid-correction}, for all sufficiently small $\varepsilon>0$ we have
\[
 M_\varepsilon(b)\ge\frac{\mu_*}{2},\qquad
 \max_{|\gamma|\le3}\|\partial_{\tau,a}^\gamma b\|_\varepsilon\le C_d .
\]
Hence, differentiating $w_{\tau,a}=(m/M_\varepsilon(b))^{1/2}b$, we obtain
$\|\partial_{\tau,a}^\gamma w_{\tau,a}\|_\varepsilon\le C_d$ for $|\gamma|\le3$.
In view of \eqref{eq:critical-gram}, we may therefore argue as in
the proof of Lemma~\ref{lem:critical-reduction}\textup{(ii)} and apply the
implicit function theorem to $D_zG(\tau,a,z)=0$, with $G$ defined as in
\eqref{eq:critical-G}. Hence $v_{\tau,a}$ and $F$ are of class $C^1$
with respect to $(\tau,a)$. Moreover, since $b_{\varepsilon,\tau,a+k}=T_k b_{\varepsilon,\tau,a}$
for $k\in\V_\varepsilon^d$, uniqueness gives $F(\tau,a+k)=F(\tau,a)$.

For each compact subinterval $K_0\subset K^\circ$, the same estimates
and \eqref{eq:critical-gram} allow us to apply the proof of
Lemma~\ref{lem:critical-reduction}\textup{(iii)} on $\mathcal G_\varepsilon^d$
with $r_0,r_1$ depending only on $d$ and $K_0$.

Finally, for $\alpha=(m/M_\varepsilon(b))^{1/2}$ and $j=0,1$, we obtain from
\eqref{eq:grid-action}, \eqref{eq:grid-integrals} and
\eqref{eq:grid-integral-derivatives} that
\[
 \partial_\tau^j \mathcal F(0)
 =\partial_\tau^j\left(\alpha^2 E_\varepsilon(b)+\frac{\alpha^2-\alpha^p}{p}B_\varepsilon(b)\right)
 =\partial_\tau^j\left(\frac{\delta\tau}2-\frac{\varepsilon^2\tau^2D_2}{24}\right)
 +O_d(\eta^2).
\]
Moreover, by \eqref{eq:grid-action} and \eqref{eq:grid-residual},
$\|D_zG(\tau,a,0)\|+\|\partial_\tau D_zG(\tau,a,0)\|\le C_d\eta$.
Repeating the argument leading to \eqref{eq:critical-integrate},
with \eqref{eq:grid-action} and \eqref{eq:grid-residual} in place of
\eqref{eq:critical-action} and \eqref{eq:critical-residual}, respectively,
we obtain
\[
 |F-\mathcal F(0)|\le C_d\eta^2,\qquad
 |\partial_\tau(F-\mathcal F(0))|\le C_d(\eta^2+\eta^{1+\min\{1,p-2\}}),
\]
which yield \eqref{eq:grid-value} and \eqref{eq:grid-derivative}.
This completes the proof.
\end{proof}

\subsubsection{Strong convergence on the metric grid}
In the proof of Theorem~\ref{thm:critical-metric}\textup{(ii)}, we shall apply
Lemma~\ref{lem:grid-reduction} to a sequence of positive solutions $f_n$ on
$\mathcal G_{\sigma_n}^d$ with uniformly bounded masses. To this end, we need to deduce
$\|f_n-R_{\sigma_n}Q_*\|_{\sigma_n}\rightarrow0$ from the convergence of
$\mathcal A_{\sigma_n}f_n$ to $Q_*$ in $H^1(\R^d)$ as $n\rightarrow\infty$.
In view of \eqref{eq:reverse-extension}, the main point is to show that
$A_{\sigma_n}(f_n-\widetilde{\hat f_n})\rightarrow0$
as $n\rightarrow\infty$.

\begin{lemma}\label{lem:critical-edges}
Let $\sigma_n>0$ satisfy $\sigma_n\rightarrow0$ as $n\rightarrow\infty$, and let
$f_n$ be positive solutions of \eqref{eq:metric} on
$\mathcal G_{\sigma_n}^d$ satisfying
$\sup_n M_{\sigma_n}(f_n)<\infty$. If
$\mathcal A_{\sigma_n}f_n\rightarrow Q_*$ in $H^1(\R^d)$ as
$n\rightarrow\infty$, then
$\|f_n-R_{\sigma_n}Q_*\|_{\sigma_n}\rightarrow0$ as
$n\rightarrow\infty$.
\end{lemma}
\begin{proof}
Set $\sigma=\sigma_n$, $f=f_n$ and $g=\mathcal A_\sigma f$.
In this proof, $C$ depends only on $d$, $\sup_n M_{\sigma_n}(f_n)$
and $\sup_n\|\mathcal A_{\sigma_n}f_n\|_{H^1(\R^d)}$, and $o(1)$ is taken
as $n\rightarrow\infty$. By \eqref{eq:critical-interpolation} with
$q_{1,0}=Q_*$, we have
$\|\mathcal A_\sigma R_\sigma Q_*-Q_*\|_{H^1(\R^d)}
\le C_d\sigma\rightarrow0$ as $n\rightarrow\infty$.

In order to estimate $M_\sigma(f-\widetilde{\hat f})$, we first
derive an upper bound for the $L^\infty$-norm of the corresponding
solution on $\mathcal G_1^d$. For this purpose, set
$U(x)=\sigma^{d/2}f(\sigma x)$ and denote its Lagrange
multiplier by $\lambda_1$. Since $U>0$, for every
compactly supported real $\phi\in Y_1$ we have $\phi^2/U\in Y_1$.
Taking $\varphi=\phi^2/U$ in \eqref{eq:metric-weak-edge} and dividing by $d$, we obtain
\[
 A_1(\phi)+\lambda_1 M_1(\phi)
 =\int_{X_1} U^{p-2}\phi^2\,dm_{X_1}
   +\int_{X_1}|\phi'-\phi U'/U|^2\,ds .
\]
For $\phi_R(x)=\min\{1,(2-|x|_\infty/R)_+\}$, since
$M_1(\phi_R)\ge c_dR^d$ and $A_1(\phi_R)\le C_dR^{d-2}$, we have
\[
 \lambda_1\ge-\frac{A_1(\phi_R)}{M_1(\phi_R)}
 \ge-\frac{C_d}{R^2}\qquad(R\ge1),
\]
which gives $\lambda_1\ge0$ as $R\rightarrow+\infty$.
Integrating $(U^2)'$ along a simple infinite path from any point
and taking $\varphi=U$ in \eqref{eq:metric-weak-edge} with $\varepsilon=1$, $u=U$
and $\lambda=\lambda_1$, we obtain
\[
 \|U\|_\infty^2\le 2(dM_1(U)A_1(U))^{1/2},\qquad
 A_1(U)+\lambda_1 M_1(U)=B_1(U)\le \|U\|_\infty^{p-2}M_1(U).
\]
Since $p=2+4/d<6$ and $M_1(U)=M_\sigma(f)$, we obtain
\begin{equation}\label{eq:unit-grid-bounds}
 \|U\|_\infty^{6-p}\le4dM_\sigma(f)^2,\qquad
 A_1(U)\le M_\sigma(f)\|U\|_\infty^{p-2},\qquad
 0\le \lambda_1\le\|U\|_\infty^{p-2}.
\end{equation}

To show that $\|U\|_\infty\rightarrow0$ as $n\rightarrow\infty$,
we estimate $U$ first at the vertices and then along each edge.
By equivalence of norms on the space of affine functions on a simplex,
\begin{equation}\label{eq:unit-grid-vertices}
 \sup_{k\in \V_1^d}|U(k)|^2
 \le C_d\sup_{x\in \V_\sigma^d}
             \int_{x+[0,\sigma]^d}|g|^2
 \le 2C_d\left(\|g-Q_*\|_2^2+\sigma^d\|Q_*\|_\infty^2\right).
\end{equation}
To estimate $U$ in the interior of each edge in terms of its values
at the vertices, we make use of the Kirchhoff condition.
For $k\in\V_1^d$ and $\e\succ k$, let $U_\e(t)$ denote the value of $U$
at distance $t$ from $k$ along $\e$ and set
$V_k(t)=\sum_{\e\succ k}U_\e(t)$ for $0\le t\le1$. By
\eqref{eq:unit-grid-bounds}, we may choose $b>0$ depending only on
$d$ and $\sup_n M_{\sigma_n}(f_n)$ such that $\lambda_1\le db^2$.
Summing the equations on these edges and using \eqref{eq:vertex-flux},
we obtain
\[
 V_k(0)=2dU(k),\qquad V_k'(0)=0,\qquad
 V_k''-b^2V_k=(\lambda_1/d-b^2)V_k-\frac1d\sum_{\e\succ k}U_\e^{p-1}\le0 .
\]
By $V_k'(0)=0$ and
\[
 \frac{d}{dt}\big(V_k'(t)\cosh(bt)-bV_k(t)\sinh(bt)\big)
 =\big(V_k''(t)-b^2V_k(t)\big)\cosh(bt)\le0 ,
\]
we have $(V_k(t)/\cosh(bt))'\le0$, so that
$0<U_\e(t)\le V_k(t)\le2dU(k)\cosh(bt)$ for $\e\succ k$.
Thus, by \eqref{eq:unit-grid-bounds} and \eqref{eq:unit-grid-vertices},
\[
 \|U\|_\infty\le2d\cosh(b)\sup_{k\in\V_1^d}U(k)\rightarrow0,\qquad
 0\le\lambda_1\le\|U\|_\infty^{p-2}\rightarrow0
 \qquad\text{as }n\rightarrow\infty .
\]

For $V=U-\widetilde{\hat U}$, by the Poincar\'e inequality on each edge $\e$
and integration by parts, we have
\[
 \pi^2\|V\|_{L^2(\e)}^2\le\|V'\|_{L^2(\e)}^2
 =-\int_\e VU''\,ds\le\|V\|_{L^2(\e)}\|U''\|_{L^2(\e)} .
\]
Using $dU''=\lambda_1 U-U^{p-1}$, summing in $\e$ and applying
\eqref{eq:mesh-scaling}, we obtain, for $v=f-\widetilde{\hat f}$,
\begin{equation}\label{eq:critical-interior}
 M_\sigma(v)^{1/2}
 \le \frac{\lambda_1+\|U\|_\infty^{p-2}}{d\pi^2}M_\sigma(f)^{1/2}
 \rightarrow0\qquad\text{as }n\rightarrow\infty .
\end{equation}
Having proved \eqref{eq:critical-interior}, we next show that
$A_\sigma(v)\rightarrow0$ as $n\rightarrow\infty$. To this end,
we first establish a uniform upper bound for $A_\sigma(f)$.
For each edge $\e$, choose a simplex $T_{k,\pi}$ having $\e$ as a side.
By scaling and the equivalence of norms for affine functions on the
unit simplex, we have
\[
 \sigma^{d-1}\int_\e|\widetilde{\hat f}|^p\,ds
 \le C_d\int_{T_{k,\pi}}|g|^p\,dx,\qquad
 B_\sigma(\widetilde{\hat f})\le C_d\|g\|_p^p ,
\]
where in summing over the edges we count each simplex at most $d(d+1)/2$ times.
Let $\nu=\lambda_1/\sigma^2$ denote
the multiplier of $f$. Testing \eqref{eq:metric-weak-edge} with $f$ and
using \eqref{eq:graph-gn}, \eqref{eq:edge-defect} and
\eqref{eq:critical-interior}, we obtain
\begin{equation}\label{eq:grid-kinetic}
 A_\sigma(f)+\nu M_\sigma(f)=B_\sigma(f)
 \le C_d\big(B_\sigma(\widetilde{\hat f})
       +M_\sigma(v)^{2/d}A_\sigma(v)\big)
 \le C+o(1)A_\sigma(f).
\end{equation}
Since $\nu\ge0$, by \eqref{eq:grid-kinetic} and \eqref{eq:extension-l2},
for all sufficiently large $n$,
\[
 A_\sigma(f)+\nu M_\sigma(f)\le 2C,\qquad
 |M_\sigma(f)^{1/2}-\|g\|_2|
 \le C_d\sigma A_\sigma(f)^{1/2}\rightarrow0
 \quad\text{as }n\rightarrow\infty .
\]
Together with $g\rightarrow Q_*$ in $L^2(\R^d)$ as $n\rightarrow\infty$,
this gives $M_\sigma(f)\rightarrow\mu_*$ as $n\rightarrow\infty$
and $0\le\nu\le4C/\mu_*$ for all large $n$. Moreover, by
\eqref{eq:graph-gn}, \eqref{eq:edge-defect} and \eqref{eq:critical-interior},
\[
 B_\sigma(v)\le C_d M_\sigma(v)^{2/d}A_\sigma(v)
 \le C_d M_\sigma(v)^{2/d}A_\sigma(f)
 \rightarrow0 \qquad\text{as }n\rightarrow\infty .
\]
Testing \eqref{eq:metric-weak-edge} with $v=f-\widetilde{\hat f}$
and using $\int_\e v'(\widetilde{\hat f})'\,ds=0$ on each edge $\e$,
we obtain by H\"older's inequality on $\mathcal G_\sigma^d$
\[
 A_\sigma(v)
 \le B_\sigma(f)^{(p-1)/p}B_\sigma(v)^{1/p}
  +|\nu|M_\sigma(f)^{1/2}M_\sigma(v)^{1/2}=o(1).
\]
Moreover, setting $w=R_\sigma Q_*$ and using \eqref{eq:edge-defect},
\eqref{eq:critical-interpolation} and \eqref{eq:grid-sum} with $q_{1,0}=Q_*$,
we obtain
\[
 A_\sigma(w-\widetilde{\hat w})=A_\sigma(w)-\|\nabla\mathcal A_\sigma w\|_2^2
 \rightarrow0\qquad\text{as }n\rightarrow\infty .
\]
Consequently, for $z=f-w$,
\[
 A_\sigma(z-\widetilde{\hat z})^{1/2}
 \le A_\sigma(v)^{1/2}
     +A_\sigma(w-\widetilde{\hat w})^{1/2}
 \rightarrow0\qquad\text{as }n\rightarrow\infty .
\]
Since $\mathcal A_\sigma z=g-\mathcal A_\sigma w\rightarrow0$
in $H^1(\R^d)$ as $n\rightarrow\infty$, \eqref{eq:reverse-extension}
gives $\|z\|_\sigma\rightarrow0$ as $n\rightarrow\infty$.
This completes the proof.
\end{proof}

\subsubsection{Existence and singular limit of normalized solutions}
We are now in a position to prove Theorem~\ref{thm:critical-metric}.\par\nopagebreak
\begin{proof}[Proof of Theorem~\ref{thm:critical-metric}]
Firstly, we prove \textup{(i)}.
By \eqref{eq:grid-negative} and Lemma~\ref{lem:critical-minimizers},
for every $\varepsilon>0$ and every $m<\mu_*$ sufficiently close to $\mu_*$,
there exists a positive energy ground state $g_\varepsilon$ of mass $m$ with $E_\varepsilon(g_\varepsilon)<0$.

For $\delta=\mu_*-m$ and $\theta=(\delta/D_2)^{1/2}$, we next
construct a mountain-pass solution on $\mathcal G_\theta^d$.
In order to compare the mountain-pass levels of $E_\theta$ and $F$,
we first establish an analogue of Lemma~\ref{lem:critical-crossing}
on $\mathcal G_\theta^d$. To this end, let $\delta_n\rightarrow0^+$ as
$n\rightarrow\infty$, $\theta_n=(\delta_n/D_2)^{1/2}$ and
$0\le f_n\in H^1_{\mu_*-\delta_n}(X_{\theta_n})$ with
\[
 5/2\le A_{\theta_n}(f_n)/T\le19/2,\qquad
 E_{\theta_n}(f_n)\le C_0\delta_n
\]
for some $C_0>0$ independent of $n$. Setting $g_n=\mathcal A_{\theta_n}f_n$,
by Lemma~\ref{lem:power-comparison} we have, as $n\rightarrow\infty$,
\[
 \|g_n\|_2^2=\mu_*-\delta_n+o(1)\rightarrow\mu_*,
 \qquad
 \|g_n\|_p^p=\tfrac p2 A_{\theta_n}(f_n)
              -pE_{\theta_n}(f_n)+o(1).
\]
Thus, by \eqref{eq:critical-sharp} and Lemma~\ref{lem:kinetic},
\[
 \tfrac p2 A_{\theta_n}(f_n)-o(1)
 \le\|g_n\|_p^p\le(\tfrac p2+o(1))\|\nabla g_n\|_2^2
 \le(\tfrac p2+o(1))A_{\theta_n}(f_n)
 \quad\text{as }n\rightarrow\infty .
\]
Consequently, by \eqref{eq:edge-defect},
\[
 0\le A_{\theta_n}(f_n-\widetilde{\hat f_n})
 = A_{\theta_n}(f_n)-\|\nabla g_n\|_2^2
 \rightarrow0\qquad\text{as }n\rightarrow\infty .
\]
Applying \cite[Theorems~1.1 and~3.5]{Frank} as in the proof of
Lemma~\ref{lem:critical-crossing}, we obtain along a subsequence
\[
 A_{\theta_n}(f_n)/T\rightarrow\tau_0,\qquad
 \|g_n-q_n\|_{H^1(\R^d)}\rightarrow0\quad\text{as }n\rightarrow\infty,
 \qquad q_n=q_{\tau_0,y_n},\quad y_n\in\V_{\theta_n}^d .
\]
Moreover, by \eqref{eq:grid-sum} and \eqref{eq:critical-interpolation},
$A_{\theta_n}(R_{\theta_n}q_n)\rightarrow\tau_0T$ and
$\|\nabla \mathcal A_{\theta_n}R_{\theta_n}q_n\|_2^2\rightarrow\tau_0T$
as $n\rightarrow\infty$. Hence, for $z_n=f_n-R_{\theta_n}q_n$,
\eqref{eq:edge-defect} gives
\[
 \begin{aligned}
 A_{\theta_n}(z_n-\widetilde{\hat z_n})^{1/2}
 &\le \big(A_{\theta_n}(f_n)-\|\nabla g_n\|_2^2\big)^{1/2}\\
 &\quad+\big(A_{\theta_n}(R_{\theta_n}q_n)
 -\|\nabla \mathcal A_{\theta_n}R_{\theta_n}q_n\|_2^2\big)^{1/2}
 \rightarrow0
 \end{aligned}
\]
as $n\rightarrow\infty$.
By \eqref{eq:reverse-extension} and \eqref{eq:critical-interpolation},
we obtain
\[
 \|z_n\|_{\theta_n}
 \le C_d\big(\|g_n-q_n\|_{H^1(\R^d)}+\theta_n
 +A_{\theta_n}(z_n-\widetilde{\hat z_n})^{1/2}\big)
 \rightarrow0\qquad\text{as }n\rightarrow\infty .
\]
Hence \eqref{eq:grid-correction} and Lemma~\ref{lem:grid-reduction}
give $f_n=\Phi_{\tau_n,a_n}(v_n)$ with
\begin{equation}\label{eq:grid-chart-limit}
 \|v_n\|_{\theta_n}+|\tau_n-A_{\theta_n}(f_n)/T|
 \rightarrow0\qquad\text{as }n\rightarrow\infty .
\end{equation}
Arguing as at the end of the proof of Lemma~\ref{lem:critical-crossing},
we obtain \eqref{eq:grid-chart-limit} for the whole sequence.

We now compare $c_m$ and $L_m$ in \eqref{eq:critical-paths}, with
$H^1_m(\mathcal G_\theta^d)$ in place of $H^1_m(\V_\theta^d)$,
$b$ as in \eqref{eq:critical-trial} and $P=[3,9]\times(\R^d/\V_\theta^d)$.
Since $\theta^2D_2=\delta$, \eqref{eq:grid-value} gives
\eqref{eq:critical-caps}.

Every admissible path for $L_m$ crosses
$\tau=6$, while $s\mapsto(3+6s,0)$ is admissible, so that
\begin{equation}\label{eq:grid-reduced-level}
 \frac32-C_d\delta\le\min_a\frac{F(6,a)}{\delta}
 \le\frac{L_m}{\delta}\le\max_{3\le\tau\le9}\frac{F(\tau,0)}{\delta}
 \le\frac32+C_d\delta .
\end{equation}
For small $\delta>0$, since $\max_{\partial P}F\le9\delta/8+C_d\delta^2<L_m$,
applying \eqref{eq:critical-deformation} as in the proof of
Theorem~\ref{thm:critical-lattice}\textup{(i)}, we obtain $(\tau,a)\in P^\circ$ such that
\begin{equation}\label{eq:grid-critical-point}
 \nabla F(\tau,a)=0,\qquad F(\tau,a)=L_m .
\end{equation}
To prove $c_m\le L_m$, let $\xi=(\tau,a)$ be admissible for $L_m$
and lift $a$ to $\R^d$. By Lemma~\ref{lem:grid-reduction},
\eqref{eq:critical-join} and \eqref{eq:critical-endpoints} hold on
$\mathcal G_\theta^d$ with $\theta^2D_2=\delta$.
Extending $s\mapsto\Phi_{\tau(s),a(s)}(v_{\tau(s),a(s)})$ at both
ends as in Section~\ref{subsec:critical-attainment}, we obtain a path
$\gamma$ from $w_{2,0}$ to $w_{10,0}$ with
\[
 c_m\le\max_{s\in[0,1]}E_\theta(\gamma(s))
 =\max_{s\in[0,1]}F(\xi(s)).
\]
Taking the infimum over $\xi$, we obtain $c_m\le L_m$.

Conversely, if $c_m<L_m$ along a sequence $\delta\rightarrow0^+$,
by \eqref{eq:critical-paths} we may choose $\gamma$ such that
\[
 \gamma(0)=w_{2,0},\qquad\gamma(1)=w_{10,0},\qquad
 \max_s E_\theta(\gamma(s))<L_m .
\]
To replace $\gamma$ by $|\gamma|$, it suffices to prove the continuity
of $u\mapsto|u|$ in $Y_\theta$, since $w_{2,0},w_{10,0}>0$ by
\eqref{eq:grid-ratio} and $E_\theta(|u|)=E_\theta(u)$. Let $u_j\rightarrow u$ in $Y_\theta$ as
$j\rightarrow\infty$. By the compact embedding $H^1(\e)\hookrightarrow C(\overline \e)$
on each edge $\e$ and the fact that $u'=0$ a.e. on $\{u=0\}$, we have
\[
 \begin{aligned}
 (\operatorname{sgn}u_j-\operatorname{sgn}u)u'
 &\rightarrow0\quad\text{a.e. as }j\rightarrow\infty,\\
 |(\operatorname{sgn}u_j-\operatorname{sgn}u)u'|^2
 &\le4|u'|^2\in L^1(\mathcal G_\theta^d,ds).
 \end{aligned}
\]
Hence, by Lebesgue's dominated convergence theorem, we obtain
\[
 \begin{aligned}
 \||u_j|-|u|\|_2&\le\|u_j-u\|_2\rightarrow0,\\
 \|(|u_j|)'-(|u|)'\|_2
 &\le\|u_j'-u'\|_2+\|(\operatorname{sgn}u_j-\operatorname{sgn}u)u'\|_2
 \rightarrow0
 \end{aligned}
\]
as $j\rightarrow\infty$, where the norms are taken on
$\mathcal G_\theta^d$ with respect to arclength.
Thus we may assume that $\gamma(s)\ge0$ for every $s\in[0,1]$.

For $k(s)=A_\theta(\gamma(s))/T$, by \eqref{eq:grid-action}
and \eqref{eq:grid-integrals} we have $k(0)\rightarrow2$ and
$k(1)\rightarrow10$ as $\delta\rightarrow0^+$. Hence there exist
$s_0<s_1$ such that
\[
 k(s_0)=5/2,\qquad k(s_1)=19/2,\qquad
 5/2\le k(s)\le19/2\quad(s_0\le s\le s_1).
\]
Since $E_\theta(\gamma(s))<L_m\le2\delta$ for all sufficiently
small $\delta>0$ by \eqref{eq:grid-reduced-level}, we may apply
\eqref{eq:grid-chart-limit} to any sequence of points $\gamma(s)$
with $s\in[s_0,s_1]$. Hence, by the uniqueness and continuous dependence
of the parameters in Lemma~\ref{lem:grid-reduction} with $K_0=[2,10]$,
arguing as in the proof of \eqref{eq:critical-path-coordinates}, we obtain
continuous functions $\tau(s),a(s)$ and $v(s)$ on $[s_0,s_1]$ such
that $\gamma(s)=\Phi_{\tau(s),a(s)}(v(s))$ and
\[
 \sup_{s_0\le s\le s_1}\big(\|v(s)\|_\theta+|\tau(s)-k(s)|\big)
 \rightarrow0\qquad\text{as }\delta\rightarrow0^+ .
\]
Choosing $s_2,s_3$ as in \eqref{eq:critical-times} and setting
$s(t)=(1-t)s_2+ts_3$, we obtain an admissible path
$t\mapsto(\tau(s(t)),a(s(t))\bmod\V_\theta^d)$ for $L_m$. Thus
Lemma~\ref{lem:grid-reduction} gives
\[
 L_m\le\max_{s_2\le s\le s_3}F(\tau(s),a(s))
 \le\max_{0\le s\le1}E_\theta(\gamma(s))<L_m .
\]
It follows that $c_m=L_m$ for all sufficiently small $\delta>0$.

At a critical point $(\tau,a)$ of $F$ with $F(\tau,a)=L_m$,
Lemma~\ref{lem:grid-reduction} gives a constrained critical point
$u=\Phi_{\tau,a}(v_{\tau,a})$ satisfying
\begin{equation}\label{eq:grid-level-solution}
 E_\theta(u)=c_m,\qquad \|u-w\|_\theta\le C_d\delta,\qquad
 \lambda=\frac{B_\theta(u)-A_\theta(u)}m=\tau+O_d(\delta)\ge1.
\end{equation}
Testing \eqref{eq:metric} with $-u^-$ and using $\lambda\ge1$,
$0\le u^-\le|u-w|$, \eqref{eq:grid-level-solution} and
\eqref{eq:graph-gn}, we obtain
\[
 \|u^-\|_\theta^2\le B_\theta(u^-)
 \le C_d\delta^{p-2}\|u^-\|_\theta^2 .
\]
Since $C_d\delta^{p-2}<1$ for small $\delta$, we have $u^-=0$
and hence $u>0$ by Lemma~\ref{lem:positive}.

To return to the prescribed edge length $\varepsilon>0$, set
$\ell=\theta/\varepsilon$ and
$v_\varepsilon(x)=\ell^{d/2}u(\ell x)$. As in \eqref{eq:critical-path-scaling},
the map $\gamma\mapsto\gamma_\varepsilon$ is a bijection between the paths
defining $c_m$ and the paths in $H^1_m(\mathcal G_\varepsilon^d)$ joining
$\ell^{d/2}w_{2,0}(\ell\,\cdot)$ and $\ell^{d/2}w_{10,0}(\ell\,\cdot)$.
Hence, by \eqref{eq:mesh-scaling} and \eqref{eq:rescaled-equation},
$v_\varepsilon$ solves \eqref{eq:metric} and
\[
 M_\varepsilon(v_\varepsilon)=m,\qquad \inf_{\gamma_\varepsilon}\max_s E_\varepsilon(\gamma_\varepsilon(s))
 =\ell^2 c_m=E_\varepsilon(v_\varepsilon)>0.
\]
Thus $E_\varepsilon(g_\varepsilon)<0<E_\varepsilon(v_\varepsilon)$, so that $g_\varepsilon$ and $v_\varepsilon$ are distinct.
Decreasing $\delta_d$ if necessary, we obtain the same mass interval
in Theorems~\ref{thm:critical-lattice} and~\ref{thm:critical-metric},
which proves \textup{(i)}.

To prove \textup{(ii)}, let $v_n$ be positive solutions of \eqref{eq:metric}
with masses $m_n$ and Lagrange multipliers $\lambda_n$. Suppose first
that \eqref{eq:grid-limit-omega} holds with $\omega=1$. For
$\sigma_n=\varepsilon_n/\ell_n\rightarrow0$ as $n\rightarrow\infty$, set
\[
 f_n(x)=\ell_n^{d/2}v_n(y_n+\ell_n x),\qquad x\in\mathcal G_{\sigma_n}^d.
\]
By \eqref{eq:mesh-scaling} and \eqref{eq:rescaled-equation}, $f_n$
solves \eqref{eq:metric} with mass $m_n$ and multiplier $\ell_n^2\lambda_n$.
Thus $\sup_n M_{\sigma_n}(f_n)=\sup_n m_n<\infty$ by assumption.
Moreover, by \eqref{eq:rescaled-extension} and \eqref{eq:grid-limit-omega},
$\mathcal A_{\sigma_n}f_n\rightarrow Q_*$ in $H^1(\R^d)$ as $n\rightarrow\infty$.
It follows from Lemma~\ref{lem:critical-edges} and \eqref{eq:grid-sum} that
\[
 |\sqrt{m_n}-\sqrt{\mu_*}|
 \le\|f_n-R_{\sigma_n}Q_*\|_{\sigma_n}
 +|M_{\sigma_n}(R_{\sigma_n}Q_*)^{1/2}-\sqrt{\mu_*}|
 \rightarrow0\qquad\text{as }n\rightarrow\infty .
\]
For $\delta_n=\mu_*-m_n$, by \eqref{eq:grid-action} and
\eqref{eq:grid-correction},
\[
 \|w_{1,0}-R_{\sigma_n}Q_*\|_{\sigma_n}
 \le C_d(\sigma_n+|\delta_n|)\rightarrow0\qquad\text{as }n\rightarrow\infty .
\]
Let $F_n$ denote the reduced functional at $\varepsilon=\sigma_n$ and
$m=m_n$. Since $\|f_n-w_{1,0}\|_{\sigma_n}\rightarrow0$ as
$n\rightarrow\infty$ and $f_n$ is a constrained critical point,
Lemma~\ref{lem:grid-reduction} gives
\[
 f_n=\Phi_{\tau_n,a_n}(v_{\tau_n,a_n}),\qquad
 \partial_\tau F_n(\tau_n,a_n)=0,\qquad
 (\tau_n,a_n)\rightarrow(1,0)\quad\text{as }n\rightarrow\infty .
\]
Hence \eqref{eq:grid-derivative} gives
\begin{equation}\label{eq:grid-scale-equation}
 \frac{\delta_n}2=\frac{\sigma_n^2\tau_n D_2}{12}
 +o(|\delta_n|+\sigma_n^2)\qquad\text{as }n\rightarrow\infty .
\end{equation}
By \eqref{eq:grid-scale-equation}, for all sufficiently large $n$,
$|\delta_n|/2\le|\delta_n|/4+C_d\sigma_n^2$ and hence
$|\delta_n|\le4C_d\sigma_n^2$. Dividing \eqref{eq:grid-scale-equation}
by $\sigma_n^2/2$ and using \eqref{eq:grid-coefficient}, we obtain
\begin{equation}\label{eq:grid-deficit}
 \frac{\mu_*-m_n}{(\varepsilon_n/\ell_n)^2}\rightarrow\frac{D_2}{6}
 =\frac{d-1}{9d}D_1>0\qquad\text{as }n\rightarrow\infty .
\end{equation}

For $\omega>0$, we set $\widetilde\ell_n=\ell_n/\sqrt\omega$
and use \eqref{eq:grid-limit-omega} together with
$\omega^{-d/4}q_{\omega,0}(\cdot/\sqrt\omega)=Q_*$ to obtain
\[
 \widetilde\ell_n^{d/2}(\mathcal A_{\varepsilon_n}v_n)(y_n+\widetilde\ell_n\,\cdot)
 \rightarrow Q_*\quad\text{in }H^1(\R^d)\quad\text{as }n\rightarrow\infty .
\]
Applying \eqref{eq:grid-deficit} with $\widetilde\ell_n$ in place of
$\ell_n$, we have
\[
 \frac{\mu_*-m_n}{(\varepsilon_n/\ell_n)^2}
 =\omega\frac{\mu_*-m_n}{(\varepsilon_n/\widetilde\ell_n)^2}
 \rightarrow\frac{\omega D_2}{6}\qquad\text{as }n\rightarrow\infty ,
\]
which proves \eqref{eq:grid-mass-omega}. Since $D_2>0$,
\eqref{eq:grid-mass-omega} implies that $m_n\rightarrow\mu_*$ as
$n\rightarrow\infty$ and $m_n<\mu_*$ for all sufficiently large $n$.
Thus \eqref{eq:grid-limit-omega} is impossible at fixed mass, which
proves \textup{(ii)}.

Finally, to prove \textup{(iii)}, suppose that the masses $m_n$
satisfy \eqref{eq:grid-mass-omega} and set $\delta_n=\mu_*-m_n$.
Then $\delta_n\rightarrow0^+$ as $n\rightarrow\infty$, so that for all
sufficiently large $n$ we may apply the construction in \textup{(i)}
with $m=m_n$ and $\theta=\theta_n=(\delta_n/D_2)^{1/2}$.
Let $F_n$ now denote the reduced functional at mass $m_n$ and edge length
$\theta_n$. By \eqref{eq:grid-critical-point} and the $\V_{\theta_n}^d$-periodicity
of $F_n$ in $a$, we may choose $(\tau_n,a_n)$ such that
\[
 \nabla F_n(\tau_n,a_n)=0,\qquad F_n(\tau_n,a_n)=L_{m_n},\qquad
 a_n\in[0,\theta_n)^d.
\]
As in \eqref{eq:critical-selected-scale}, by \eqref{eq:grid-value} and
\eqref{eq:grid-reduced-level} we have $|\tau_n-6|\le C_d\sqrt{\delta_n}$.
Moreover, by \eqref{eq:grid-level-solution}, the positive solution $U_n$
on $\mathcal G_{\theta_n}^d$ and its multiplier $\nu_n$ satisfy
\eqref{eq:critical-selected-solution}.

Since $\beta(0)=\beta(\theta_n)=0$ in \eqref{eq:critical-trial},
it follows from \eqref{eq:grid-action} that
\[
 \mathcal A_{\theta_n}w_{\tau_n,a_n}
 =\left(\frac{m_n}{M_{\theta_n}(b_{\theta_n,\tau_n,a_n})}\right)^{1/2}
 \mathcal A_{\theta_n}R_{\theta_n}q_{\tau_n,a_n}
 =(1+O_d(\delta_n))\mathcal A_{\theta_n}R_{\theta_n}q_{\tau_n,a_n}.
\]
Thus, by \eqref{eq:critical-selected-solution}, Lemma~\ref{lem:l2-extension}
and \eqref{eq:critical-interpolation}, we obtain
\[
 \|\mathcal A_{\theta_n}U_n-q_{\tau_n,a_n}\|_{H^1(\R^d)}
 \le C_d(\delta_n+\theta_n).
\]

With $\rho_n=\theta_n/\varepsilon_n$ and $s_n=\rho_n\ell_n$, set
$v_n(x)=\rho_n^{d/2}U_n(\rho_n x)$. By \eqref{eq:mesh-scaling},
\eqref{eq:rescaled-equation} and \eqref{eq:critical-path-scaling},
$v_n$ attains the mountain-pass level $\rho_n^2L_{m_n}$ at mass $m_n$
on $\mathcal G_{\varepsilon_n}^d$ and has multiplier $\lambda_n=\rho_n^2\nu_n$.
Since $|\tau_n-6|\le C_d\sqrt{\delta_n}$, by \eqref{eq:grid-mass-omega}
and \eqref{eq:critical-selected-solution} we obtain, as $n\rightarrow\infty$,
\[
 s_n^2=\frac{\delta_n}{D_2(\varepsilon_n/\ell_n)^2}\rightarrow\frac{\omega}{6},
 \qquad s_n^2\tau_n\rightarrow\omega,\qquad
 \frac{a_n}{s_n}\rightarrow0,\qquad
 \ell_n^2\lambda_n=s_n^2\nu_n\rightarrow\omega .
\]
Applying \eqref{eq:rescaled-extension} as in \eqref{eq:critical-return-profile}, we obtain
\[
 \|\ell_n^{d/2}(\mathcal A_{\varepsilon_n}v_n)(\ell_n\,\cdot)-q_{\omega,0}\|_{H^1(\R^d)}
 \le C_{d,\omega}\big(\theta_n+|s_n^2\tau_n-\omega|+|a_n|\big)
 \rightarrow0\qquad\text{as }n\rightarrow\infty ,
\]
which proves \eqref{eq:grid-limit-omega} with $y_n=0$.
For any positive energy ground state $g_n$ of mass $m_n$, applying
\eqref{eq:minimizer-bounds} on $\mathcal G_{\varepsilon_n}^d$ as in
\eqref{eq:scaled-minimizer}, we obtain
\postdisplaypenalty=10000
\[
 \ell_n\big\|\nabla \mathcal A_{\varepsilon_n} g_n\big\|_2
 \ge c_d\,\ell_n/\varepsilon_n\rightarrow+\infty
 \qquad\text{as }n\rightarrow\infty .
\]
This completes the proof.
\end{proof}

As in the case of $\V_\varepsilon^d$, for a suitable choice of the masses $m_n$,
we can also obtain a rate of convergence in \eqref{eq:grid-limit-omega}.
Indeed, taking $\ell_n=1$ and
\[
 m_n=\mu_*-\frac{\omega D_2}{6}\varepsilon_n^2,
\]
with $\varepsilon_n>0$ and $\varepsilon_n\rightarrow0$ as $n\rightarrow\infty$, we have $s_n^2=\omega/6$
and $|\tau_n-6|+|a_n|\le C_{d,\omega}\varepsilon_n$ for all sufficiently large $n$.
Since $\lambda_n=s_n^2\nu_n$, by \eqref{eq:critical-selected-solution}
we obtain
\[
 |\lambda_n-\omega|=\frac{\omega}{6}|\nu_n-6|
 \le\frac{\omega}{6}\big(|\nu_n-\tau_n|+|\tau_n-6|\big)
 \le C_{d,\omega}\varepsilon_n .
\]
Combining these estimates with \eqref{eq:grid-reduced-level}, we obtain
\eqref{eq:lattice-exact-mass} with $\mathcal A_{\varepsilon_n}$, $v_n$ and $D_2$
in place of $\hat{\mathcal A}_{\varepsilon_n}$, $u_n$ and $D_1$, respectively.

\subsection{The mass-supercritical problem}
In this subsection, we prove Theorem~\ref{thm:metric} by adapting the
arguments in Section~\ref{sec:levels} to $\mathcal G_\varepsilon^d$. We first
establish the same estimate for the mountain-pass level as in
Theorem~\ref{thm:lattice}\textup{(i)} and then prove the existence and
convergence of positive normalized mountain-pass solutions.

Let $2+4/d<p<2^*$, $\mu>0$ and $0<a\le a_0(d,p,\mu)$. For each
$\varepsilon>0$, fix $\delta_\varepsilon\in(0,\varepsilon]$.
We use $\varphi_\mu,\omega=\omega_\mu,\alpha,A_*,B_*$ as in Section~\ref{sec:preliminaries}
and the path $s_\varepsilon$ in \eqref{eq:path-qt} with $X_\varepsilon=\mathcal G_\varepsilon^d$.
As on $\V_\varepsilon^d$, set $q_\varepsilon=s_\varepsilon(1)$ and
$N_\varepsilon(u)=J_{\omega,\varepsilon}'(u)[u]=A_\varepsilon(u)+\omega M_\varepsilon(u)-B_\varepsilon(u)$.

We are now in a position to prove Theorem~\ref{thm:metric}.\par\nopagebreak
\begin{proof}[Proof of Theorem~\ref{thm:metric}]
To prove \textup{(i)}, we first estimate $c_{X_\varepsilon}(\mu)$ from above.
For this purpose, choose $t_\pm$ as in \eqref{eq:path-extremes}.
By Lemma~\ref{lem:sampled-dilation},
$A_\varepsilon(s_\varepsilon(t_-))<a$, $E_\varepsilon(s_\varepsilon(t_+))<0$ and
\begin{equation}\label{eq:grid-upper}
 c_{X_\varepsilon}(\mu)\le\max_{t_-\le t\le t_+} E_\varepsilon(s_\varepsilon(t))
 \le E_{\R^d}(\varphi_\mu)+C_{d,p,\mu,a}\varepsilon .
\end{equation}
To obtain the lower bound for $c_{\mathcal G_\varepsilon^d}(\mu)$, we first show that
\[
 \mathcal J_\varepsilon(\omega)\ge J_{\omega,\R^d}(\varphi_\mu)-C_{d,p,\mu}\varepsilon^{\beta(d,p)} .
\]
Since $J_{\omega,\varepsilon}$ is $\varepsilon^{d-1}$ times the action functional in \cite[(7)]{Dovetta},
it follows from \cite[Theorem~2.1\textup{(i)}]{Dovetta} that
$\mathcal J_\varepsilon(\omega)\rightarrow J_{\omega,\R^d}(\varphi_\mu)>0$ as $\varepsilon\rightarrow0$.
Thus, taking $u_\varepsilon\ne0$ with $N_\varepsilon(u_\varepsilon)=0$ and
$\mathcal J_\varepsilon(\omega)\le J_{\omega,\varepsilon}(u_\varepsilon)
\le \mathcal J_\varepsilon(\omega)+\delta_\varepsilon$, we obtain
\[
 A_\varepsilon(u_\varepsilon)+\omega M_\varepsilon(u_\varepsilon)=B_\varepsilon(u_\varepsilon)
 =\frac{2p}{p-2}J_{\omega,\varepsilon}(u_\varepsilon)\rightarrow B_*
 \qquad\text{as }\varepsilon\rightarrow0 .
\]
Since $B_*>0$, for $f_\varepsilon=\mathcal A_\varepsilon u_\varepsilon$ and all sufficiently small $\varepsilon>0$,
Lemmas~\ref{lem:kinetic} and~\ref{lem:power-comparison} give
\[
 t_\varepsilon^{p-2}:=\frac{\|\nabla f_\varepsilon\|_2^2+\omega\|f_\varepsilon\|_2^2}{\|f_\varepsilon\|_p^p}
 \le \frac{B_\varepsilon(u_\varepsilon)+C_{d,p,\mu}\varepsilon}{B_\varepsilon(u_\varepsilon)-C_{d,p,\mu}\varepsilon^{\beta(d,p)}}
 \le 1+C'_{d,p,\mu}\varepsilon^{\beta(d,p)} .
\]
Applying Lemma~\ref{lem:euclidean} to $t_\varepsilon f_\varepsilon$ with $N_\omega(t_\varepsilon f_\varepsilon)=0$
and using $\delta_\varepsilon\le\varepsilon\le\varepsilon^{\beta(d,p)}$ for $0<\varepsilon\le1$, we obtain
\[
 J_{\omega,\R^d}(\varphi_\mu)\le J_{\omega,\R^d}(t_\varepsilon f_\varepsilon)
 =\Big(\frac12-\frac1p\Big)t_\varepsilon^p\|f_\varepsilon\|_p^p
 \le \mathcal J_\varepsilon(\omega)+C_{d,p,\mu}\varepsilon^{\beta(d,p)} .
\]

We next determine the signs of $N_\varepsilon$ at the endpoints of every
$\gamma\in\Gamma_{\mathcal G_\varepsilon^d}$. Since $\|\nabla \mathcal A_\varepsilon u\|_2^2\le A_\varepsilon(u)$
by \eqref{eq:edge-defect} and \eqref{eq:graph-gn} holds on
$\mathcal G_\varepsilon^d$ with the same constant $C_{d,p}$, the proof of
Lemma~\ref{lem:endpoint-signs} applies with $X=\mathcal G_\varepsilon^d$. Hence,
\begin{equation}\label{eq:grid-signs}
 N_\varepsilon(\gamma(0))\ge\omega\mu/2,\qquad
 N_\varepsilon(\gamma(1))<\omega\mu-(p/2-1)A_*=-\Big(\frac p2-\frac p\alpha\Big)A_*<0.
\end{equation}
By continuity of $N_\varepsilon\circ\gamma$, there exists $s\in(0,1)$ with
$N_\varepsilon(\gamma(s))=0$. Hence
\[
 \max_{0\le t\le1}E_\varepsilon(\gamma(t))\ge E_\varepsilon(\gamma(s))
 =J_{\omega,\varepsilon}(\gamma(s))-\frac{\omega\mu}{2}\ge \mathcal J_\varepsilon(\omega)-\frac{\omega\mu}{2}.
\]
Taking the infimum over $\gamma$ and using \eqref{eq:grid-upper},
we obtain
\begin{equation}\label{eq:grid-level}
 E_{\R^d}(\varphi_\mu)-C_{d,p,\mu}\varepsilon^{\beta(d,p)}
 \le \mathcal J_\varepsilon(\omega)-\omega\mu/2\le c_{X_\varepsilon}(\mu)
 \le E_{\R^d}(\varphi_\mu)+C_{d,p,\mu,a}\varepsilon .
\end{equation}
Since $c_{\R^d}(\mu)=E_{\R^d}(\varphi_\mu)$ by Theorem~\ref{thm:lattice}\textup{(i)}
and $\varepsilon\le \varepsilon^{\beta(d,p)}$ for $0<\varepsilon\le1$, \eqref{eq:grid-level} gives
\textup{(i)}.

To prove \textup{(ii)}, we first show that the conclusion of
Lemma~\ref{lem:crossing-compact} also holds on $\mathcal G_\varepsilon^d$.
Let $c=E_{\R^d}(\varphi_\mu)$ and define $d_\varepsilon(u)$ by
\eqref{eq:distance-translates} with $q_\varepsilon=s_\varepsilon(1)$ on
$\mathcal G_\varepsilon^d$. We claim that if $w_\varepsilon\in H^1_\mu(X_\varepsilon)$,
$N_\varepsilon(w_\varepsilon)=0$ and $E_\varepsilon(w_\varepsilon)\le c+o(1)$ as
$\varepsilon\rightarrow0$, then
\begin{equation}\label{eq:grid-distance}
 d_\varepsilon(w_\varepsilon)\rightarrow0\qquad\text{as }\varepsilon\rightarrow0 .
\end{equation}
By \eqref{eq:grid-level} and $N_\varepsilon(w_\varepsilon)=0$,
\[
 \mathcal J_\varepsilon(\omega)\le\left(\frac12-\frac1p\right)B_\varepsilon(w_\varepsilon)
 = E_\varepsilon(w_\varepsilon)+\frac{\omega\mu}2\le J_{\omega,\R^d}(\varphi_\mu)+o(1).
\]
Let $f_\varepsilon=\mathcal A_\varepsilon w_\varepsilon$. Since $\mathcal J_\varepsilon(\omega)\rightarrow J_{\omega,\R^d}(\varphi_\mu)$ as
$\varepsilon\rightarrow0$ and $A_\varepsilon(w_\varepsilon)=B_\varepsilon(w_\varepsilon)-\omega\mu$, we obtain
by Lemma~\ref{lem:power-comparison}
\[
 B_\varepsilon(w_\varepsilon)\rightarrow B_*,\qquad A_\varepsilon(w_\varepsilon)\rightarrow A_*,\qquad
 \|f_\varepsilon\|_2^2\rightarrow\mu,\qquad \|f_\varepsilon\|_p^p\rightarrow B_*
 \qquad\text{as }\varepsilon\rightarrow0 .
\]
To estimate $A_\varepsilon(w_\varepsilon-\widetilde{\hat w_\varepsilon})$ in
\eqref{eq:reverse-extension}, we apply \eqref{eq:sharp-gn} and
\eqref{eq:edge-defect} to obtain
\[
 A_*\le\liminf_{\varepsilon\rightarrow0}\|\nabla f_\varepsilon\|_2^2
 \le\limsup_{\varepsilon\rightarrow0}\|\nabla f_\varepsilon\|_2^2
 \le\lim_{\varepsilon\rightarrow0} A_\varepsilon(w_\varepsilon)=A_* .
\]
It follows that $A_\varepsilon(w_\varepsilon)-\|\nabla f_\varepsilon\|_2^2\rightarrow0$ as $\varepsilon\rightarrow0$.
Applying \cite[Theorem~3.5]{Frank} as in the proof of
Lemma~\ref{lem:crossing-compact}, we may choose, along a subsequence,
$y_\varepsilon\in\V_\varepsilon^d$ and $\sigma_\varepsilon=\pm1$ such that
$\|\mathcal A_\varepsilon r_\varepsilon\|_{H^1(\R^d)}\rightarrow0$ as $\varepsilon\rightarrow0$,
where $r_\varepsilon=w_\varepsilon-\sigma_\varepsilon T_{y_\varepsilon}q_\varepsilon$.
Since $\widetilde{\widehat{T_yu}}=T_y\widetilde{\hat u}$ for $y\in\V_\varepsilon^d$,
\eqref{eq:edge-defect} and Lemma~\ref{lem:sampled-dilation} give
\[
 \begin{aligned}
 A_\varepsilon(r_\varepsilon-\widetilde{\hat r_\varepsilon})^{1/2}
 &\le A_\varepsilon(w_\varepsilon-\widetilde{\hat w_\varepsilon})^{1/2}+A_\varepsilon(q_\varepsilon-\widetilde{\hat q_\varepsilon})^{1/2}\\
 &=\big(A_\varepsilon(w_\varepsilon)-\|\nabla f_\varepsilon\|_2^2\big)^{1/2}
   +\big(A_\varepsilon(q_\varepsilon)-\|\nabla \mathcal A_\varepsilon q_\varepsilon\|_2^2\big)^{1/2}
 \rightarrow0
 \end{aligned}
\]
as $\varepsilon\rightarrow0$ along this subsequence. By
\eqref{eq:reverse-extension}, $d_\varepsilon(w_\varepsilon)\le\|r_\varepsilon\|_\varepsilon\rightarrow0$
as $\varepsilon\rightarrow0$. Since the argument applies to every sequence
of edge lengths tending to zero, \eqref{eq:grid-distance} follows.

We next verify that the flow in \eqref{eq:graph-flow} satisfies
\eqref{eq:flow-signs} and \eqref{eq:flow-bounds} on $\mathcal G_\varepsilon^d$.
Since $T_y$ maps each edge to a parallel edge for $y\in\V_\varepsilon^d$, we have
\[
 a_\varepsilon(T_yu,T_yv)=a_\varepsilon(u,v),\qquad (T_yu,T_yv)_\varepsilon=(u,v)_\varepsilon,\qquad
 R_\varepsilon T_y=T_yR_\varepsilon .
\]
To verify \eqref{eq:flow-products} on $\mathcal G_\varepsilon^d$, let
$\varphi,\psi$ be smooth functions on $\R^d$ such that
\[
 |\varphi(x)|+|\psi(x)|+|\nabla\varphi(x)|+|\nabla\psi(x)|
 \le Ce^{-b|x|}\qquad(x\in\R^d)
\]
for some $C,b>0$. By \eqref{eq:cell-continuity} and
\eqref{eq:sample-sum-difference}, we obtain
\begin{equation}\label{eq:grid-inner}
 a_\varepsilon(R_\varepsilon\varphi,R_\varepsilon\psi)
 =\sum_{j=1}^d\int_0^1\varepsilon^d\sum_{x\in \V_\varepsilon^d}
 (\partial_j\varphi\,\partial_j\psi)(x+\theta \varepsilon e_j)\,d\theta
 \rightarrow\int_{\R^d}\nabla\varphi\cdot\nabla\psi\,dx
 \quad\text{as }\varepsilon\rightarrow0 .
\end{equation}
Choosing $\mathcal K_\varepsilon=\sum_j b_jT_{a_{j,\varepsilon}}$ as in the proof of
Lemma~\ref{lem:flow} and using $R_\varepsilon T_y=T_yR_\varepsilon$, we obtain
\eqref{eq:flow-restrictions} on $\mathcal G_\varepsilon^d$ for $i=0,1,2$.
By \eqref{eq:flow-translate-bound}, we may therefore
apply \eqref{eq:grid-inner} with $\varphi=\mathcal K^i \varphi_\mu$ and
$\psi=\mathcal K^j \varphi_\mu$ and use \eqref{eq:cell-continuity} for the
integrals with respect to $\varepsilon^{d-1}ds/d$ to obtain \eqref{eq:flow-products}.

Let $L_\varepsilon v=(\mu/M_\varepsilon(v))^{1/2}v$ for $v\ne0$ and define
$\Phi_s,W_\varepsilon,H_\varepsilon$ by \eqref{eq:graph-flow}. Since
$\|\mathcal K_\varepsilon\|_{\mathcal L(Y_\varepsilon)}\le\sum_j|b_j|$, the proof of
Lemma~\ref{lem:flow} applies by \eqref{eq:second-variation},
\eqref{eq:flow-products} and \eqref{eq:hessian-continuity}.
Thus \eqref{eq:flow-signs} and \eqref{eq:flow-bounds} hold for
$u\in H^1_\mu(X_\varepsilon)$ with $d_\varepsilon(u)<R$, where $R,\kappa,C>0$ depend only on
$d,p,\mu$. Moreover, by \eqref{eq:flow-derivatives-q} on
$\mathcal G_\varepsilon^d$, we may take
\[
 \eta_\varepsilon=|N_\varepsilon(q_\varepsilon)|+|H_\varepsilon(q_\varepsilon)|\rightarrow0
 \qquad\text{as }\varepsilon\rightarrow0 .
\]
Choose $s_0>0$ with $Cs_0<R/2$ and then $r>0$ so small that, for
all sufficiently small $\varepsilon>0$,
\begin{equation}\label{eq:grid-radius}
 2r<R/2,\qquad
 \eta_\varepsilon+2Cr<\min\{\kappa s_0,\omega\mu/2,(p/2-p/\alpha)A_*\}.
\end{equation}
For $u\in H^1_\mu(X_\varepsilon)$ with $d_\varepsilon(u)\le2r$, \eqref{eq:flow-distance} and
\eqref{eq:flow-derivative-interval} therefore hold for $|s|\le s_0$.
Hence there exist unique $s_N(u),s_H(u)\in(-s_0,s_0)$ satisfying
\eqref{eq:flow-zeros} and \eqref{eq:flow-maximum}.

To compare $c_{X_\varepsilon}(\mu)$ with the infimum of $E_\varepsilon$ under the
additional constraint $H_\varepsilon=0$, set
\[
 Z_\varepsilon=\{z\in H^1_\mu(X_\varepsilon):d_\varepsilon(z)\le r,\ H_\varepsilon(z)=0\},\qquad m_\varepsilon=\inf_{z\in Z_\varepsilon}E_\varepsilon(z).
\]
By \eqref{eq:grid-signs}, \eqref{eq:grid-radius} and
\eqref{eq:flow-bounds}, every $\gamma\in\Gamma_{\mathcal G_\varepsilon^d}$ satisfies
\[
 \min_{i=0,1}|N_\varepsilon(\gamma(i))|>\eta_\varepsilon+2Cr,\qquad
 d_\varepsilon(\gamma(i))>2r\quad(i=0,1).
\]
Moreover, $\mathcal J_\varepsilon(\omega)-\omega\mu/2\rightarrow c$ as $\varepsilon\rightarrow0$ by
\eqref{eq:grid-level}. Thus, repeating the proof of
Lemma~\ref{lem:local-level} with \eqref{eq:grid-signs} and
\eqref{eq:grid-distance} in place of Lemmas~\ref{lem:endpoint-signs}
and~\ref{lem:crossing-compact}, respectively, we obtain $Z_\varepsilon\ne\varnothing$
for all sufficiently small $\varepsilon>0$, $m_\varepsilon\rightarrow c$ as $\varepsilon\rightarrow0$, and
\begin{equation}\label{eq:grid-local}
 m_\varepsilon\le c_{X_\varepsilon}(\mu),\qquad
 \rho_\varepsilon:=\sup\{d_\varepsilon(z):z\in Z_\varepsilon,\ E_\varepsilon(z)\le m_\varepsilon+\delta_\varepsilon\}\rightarrow0
 \quad\text{as }\varepsilon\rightarrow0 .
\end{equation}

To prove that $m_\varepsilon$ is attained, fix $\varepsilon>0$ sufficiently small that
$\rho_\varepsilon<r/2$. Since \eqref{eq:flow-signs}, \eqref{eq:flow-bounds}
and \eqref{eq:level-crossing} hold on $\mathcal G_\varepsilon^d$, applying
Ekeland's variational principle as in the proof of
Lemma~\ref{lem:fixed-attainment}, we obtain a minimizing sequence
$(z_k)\subset Z_\varepsilon$ satisfying \eqref{eq:ekeland}. By the argument
leading to \eqref{eq:projection-tangent}--\eqref{eq:multiplier-bound},
after translations by vectors in $\V_\varepsilon^d$ and a change of sign if
necessary, we obtain, for $k^{-2}\le \delta_\varepsilon$ and
$\lambda_k=(B_\varepsilon(z_k)-A_\varepsilon(z_k))/\mu$,
\begin{equation}\label{eq:grid-fixed-residual}
 \begin{aligned}
 \|z_k-q_\varepsilon\|_\varepsilon&\le\rho_\varepsilon+1/k,\\
 \|E_\varepsilon'(z_k)+\lambda_k(z_k,\cdot)_\varepsilon\|_{Y_\varepsilon'}&\le C_{d,p,\mu}/k,\\
 |\lambda_k-\omega|&\le C_{d,p,\mu}(\rho_\varepsilon+1/k)
     +\mu^{-1}|B_\varepsilon(q_\varepsilon)-A_\varepsilon(q_\varepsilon)-\omega\mu|\\
 &\le C'_{d,p,\mu}(\rho_\varepsilon+1/k+\varepsilon),
 \end{aligned}
\end{equation}
where the last inequality follows from
Lemma~\ref{lem:sampled-dilation}\textup{(i)}.
For all sufficiently small $\varepsilon$ and $k\ge k_0(\varepsilon,\delta_\varepsilon)$ we therefore have
$\lambda_k\ge\omega/2$. With $\varepsilon$ fixed, by the compact embedding of
$H^1(0,\varepsilon)$ into $C[0,\varepsilon]$ and a diagonal argument, we obtain along a
subsequence, as $k\rightarrow\infty$,
\[
 z_k\rightharpoonup v_\varepsilon\ \text{in }Y_\varepsilon,\qquad
 z_k\rightarrow v_\varepsilon\ \text{in }C(\overline \e)\ \text{for every edge }\e,
 \qquad\lambda_k\rightarrow\lambda_\varepsilon\ge\omega/2.
\]
Passing to the limit in \eqref{eq:grid-fixed-residual}
as $k\rightarrow\infty$
for compactly supported test functions and using their density in $Y_\varepsilon$,
we obtain
\begin{equation}\label{eq:grid-weak-fixed}
 a_\varepsilon(v_\varepsilon,\varphi)+\lambda_\varepsilon(v_\varepsilon,\varphi)_\varepsilon
 =\int_{\mathcal G_\varepsilon^d}|v_\varepsilon|^{p-2}v_\varepsilon\varphi\,dm_{\mathcal G_\varepsilon^d}
 \qquad(\varphi\in Y_\varepsilon).
\end{equation}
Taking $\varphi=v_\varepsilon$ in \eqref{eq:grid-weak-fixed} and using $A_\varepsilon(z_k)+\lambda_k\mu=B_\varepsilon(z_k)$ together with
the weak convergence of $z_k$ to $v_\varepsilon$ in $Y_\varepsilon$,
we obtain, for $w_k=z_k-v_\varepsilon$,
\[
 A_\varepsilon(w_k)+\lambda_\varepsilon M_\varepsilon(w_k)=B_\varepsilon(z_k)-B_\varepsilon(v_\varepsilon)+o_k(1).
\]
Since $(z_k)$ is bounded in $L^p(X_\varepsilon,m_{X_\varepsilon})$ by \eqref{eq:graph-gn}
and $z_k\rightarrow v_\varepsilon$ pointwise on $\mathcal G_\varepsilon^d$ as
$k\rightarrow\infty$, the Brezis--Lieb lemma and \eqref{eq:graph-gn}
give
\[
 A_\varepsilon(w_k)+\lambda_\varepsilon M_\varepsilon(w_k)=B_\varepsilon(w_k)+o_k(1)
 \le C_{d,p}\|w_k\|_\varepsilon^p+o_k(1).
\]
As in \eqref{eq:remainder-norm}, weak convergence in $Y_\varepsilon$ gives
$l=\limsup_{k\rightarrow\infty}\|w_k\|_\varepsilon\le\rho_\varepsilon$, so that
$\min\{1,\omega/2\}l^2\le C_{d,p}\rho_\varepsilon^{p-2}l^2$.
Since $C_{d,p}\rho_\varepsilon^{p-2}<\min\{1,\omega/2\}$ for small $\varepsilon$ by
\eqref{eq:grid-local}, it follows that $z_k\rightarrow v_\varepsilon$ in $Y_\varepsilon$
as $k\rightarrow\infty$ with $\varepsilon$ fixed and
\[
 v_\varepsilon\in Z_\varepsilon,\qquad E_\varepsilon(v_\varepsilon)=m_\varepsilon,\qquad \|v_\varepsilon-q_\varepsilon\|_\varepsilon\le\rho_\varepsilon,\qquad
 |\lambda_\varepsilon-\omega|\le C_{d,p,\mu}(\rho_\varepsilon+\varepsilon).
\]

By \eqref{eq:grid-local}, $E_\varepsilon(v_\varepsilon)=m_\varepsilon\le c_{X_\varepsilon}(\mu)$.
For the reverse inequality, we construct a path through $v_\varepsilon$ as in the proof of
Proposition~\ref{prop:level-attainment}. More precisely, set
\[
 \gamma_\varepsilon(t)=L_\varepsilon\big(s_\varepsilon(t)+\eta(t)(v_\varepsilon-q_\varepsilon)\big)
 \qquad t\in K=[t_-,t_+],
\]
where $\eta$ is chosen as in \eqref{eq:path-through-point}. Since
$M_\varepsilon(s_\varepsilon(t)+\eta(t)(v_\varepsilon-q_\varepsilon))^{1/2}\ge\sqrt\mu-\|\eta\|_\infty\rho_\varepsilon>0$
for small $\varepsilon>0$, $\gamma_\varepsilon$ is well defined and satisfies
$\gamma_\varepsilon(t_\pm)=s_\varepsilon(t_\pm)$ and $\gamma_\varepsilon(1)=v_\varepsilon$.
By \eqref{eq:hessian-continuity}, \eqref{eq:sampled-path-bound},
Lemma~\ref{lem:sampled-dilation} and \eqref{eq:grid-local}, the argument
leading to \eqref{eq:path-curvature} gives
$E_\varepsilon\circ\gamma_\varepsilon\rightarrow e$ in $C^2(K)$ as $\varepsilon\rightarrow0$.
Moreover, taking $\varphi=\gamma_\varepsilon'(1)$ in \eqref{eq:grid-weak-fixed}
and using $M_\varepsilon(\gamma_\varepsilon(t))=\mu$, we obtain
\[
 (E_\varepsilon\circ\gamma_\varepsilon)'(1)=-\lambda_\varepsilon(v_\varepsilon,\gamma_\varepsilon'(1))_\varepsilon
 =-\frac{\lambda_\varepsilon}{2}\left.\frac{d}{dt}M_\varepsilon(\gamma_\varepsilon(t))\right|_{t=1}=0 .
\]
Thus \eqref{eq:path-maximum} holds with $f_\varepsilon=E_\varepsilon\circ\gamma_\varepsilon$.
Since $\xi_\varepsilon(s)=\gamma_\varepsilon((1-s)t_-+st_+)$ belongs to $\Gamma_{X_\varepsilon}$,
by \eqref{eq:grid-local} we obtain as in \eqref{eq:level-attainment}
\[
 \begin{aligned}
 c_{X_\varepsilon}(\mu)
 &\le \inf_{\substack{\gamma\in\Gamma_{X_\varepsilon}\\
       \gamma(0)=s_\varepsilon(t_-),\,\gamma(1)=s_\varepsilon(t_+)}}
       \max_{s\in[0,1]}E_\varepsilon(\gamma(s))\\
 &\le \max_{s\in[0,1]}E_\varepsilon(\xi_\varepsilon(s))=E_\varepsilon(v_\varepsilon)=m_\varepsilon\le c_{X_\varepsilon}(\mu).
 \end{aligned}
\]

It remains to prove that $v_\varepsilon>0$ on $\mathcal G_\varepsilon^d$ and that its
piecewise-affine extension converges to $\varphi_\mu$ in $H^1(\R^d)$ as $\varepsilon\rightarrow0$.
Since $0\le v_\varepsilon^-\le|v_\varepsilon-q_\varepsilon|$, by \eqref{eq:graph-gn} we obtain
$B_\varepsilon(v_\varepsilon^-)^{1/p}\le C_{d,p}\rho_\varepsilon$.
Taking $\varphi=-v_\varepsilon^-$ in \eqref{eq:grid-weak-fixed} and using
$(v_\varepsilon^-)'=-v_\varepsilon'\mathbf1_{\{v_\varepsilon<0\}}$ on each edge, we obtain
\[
 \min\{1,\omega/2\}\|v_\varepsilon^-\|_\varepsilon^2\le B_\varepsilon(v_\varepsilon^-)
 \le C_{d,p}\rho_\varepsilon^{p-2}\|v_\varepsilon^-\|_\varepsilon^2 .
\]
Since $\rho_\varepsilon\rightarrow0$ as $\varepsilon\rightarrow0$ by \eqref{eq:grid-local},
we obtain $v_\varepsilon^-=0$ for small $\varepsilon>0$. Hence $v_\varepsilon>0$ on
$\mathcal G_\varepsilon^d$ by Lemma~\ref{lem:positive}. Moreover, by
Lemmas~\ref{lem:l2-extension} and~\ref{lem:sampled-dilation},
\postdisplaypenalty=10000
\[
 \|\mathcal A_\varepsilon v_\varepsilon-\varphi_\mu\|_{H^1(\R^d)}
 \le C_d\rho_\varepsilon+\|\mathcal A_\varepsilon q_\varepsilon-\varphi_\mu\|_{H^1(\R^d)}
 \rightarrow0\qquad\text{as }\varepsilon\rightarrow0 .
\]
Together with $\lambda_\varepsilon\rightarrow\omega_\mu$ as $\varepsilon\rightarrow0$,
this proves \textup{(ii)} with $y_\varepsilon=0$. Taking $\varepsilon_0$ smaller and $C$
larger if necessary, we obtain the same constants in
Theorems~\ref{thm:lattice} and~\ref{thm:metric}. This completes the proof.
\end{proof}

\appendix
\section{The Sobolev critical Lane--Emden equation on the lattice}
\label{app:lane-emden}

In this appendix, we study the singular limit of solutions of the Sobolev
critical Lane--Emden equation on $\Z_\varepsilon^d$ without any restriction
on their action levels.

Let $d\geq3$, $s=2^*$ and $k=(d-2)/2$. Denote by
$D^{1,2}(\V_\varepsilon^d)$ and $D^{1,2}(\R^d)$ the completions of the finitely
supported functions on $\V_\varepsilon^d$ and of $C_c^\infty(\R^d)$ in the norms
$|u|_\varepsilon=A_{\V_\varepsilon^d}(u)^{1/2}$ and $\|\nabla u\|_2$, respectively.
For $t>0$ and $a\in\R^d$, set
\[
 W_{t,a}(x)=t^k W(t(x-a)),\qquad
 W(x)=\frac{[d(d-2)]^{(d-2)/4}}{(1+|x|^2)^k}
 \quad\text{(see \cite{Talenti}).}
\]

\begin{proposition}\label{prop:lane-emden}
Let $\varepsilon_n>0$ and let $u_n\in D^{1,2}(\V_{\varepsilon_n}^d)$ be real solutions of
\[
 -\Delta_{\varepsilon_n}u_n=|u_n|^{s-2}u_n\quad\text{on }\V_{\varepsilon_n}^d .
\]
Then, for any $y_n\in\V_{\varepsilon_n}^d$ and $\ell_n>0$ satisfying
$\varepsilon_n/\ell_n\rightarrow0$ as $n\rightarrow\infty$, it is impossible that
\begin{equation}\label{eq:lane-limit}
 \ell_n^k(\hat{\mathcal A}_{\varepsilon_n}u_n)(y_n+\ell_n\,\cdot)
 \rightarrow\sigma W_{t_*,a_*}\quad\text{in }D^{1,2}(\R^d)
 \quad\text{as }n\rightarrow\infty
\end{equation}
for some $\sigma\in\{-1,1\}$, $t_*>0$ and $a_*\in\R^d$.
\end{proposition}

\begin{proof}
Assuming \eqref{eq:lane-limit}, we set $\varepsilon=\varepsilon_n/\ell_n$ and
$u(x)=\sigma\ell_n^k u_n(y_n+\ell_n x)$. Since $k(s-1)=k+2$, we obtain
\[
 -\Delta_\varepsilon u=f(u)\quad\text{on }\V_\varepsilon^d,\qquad
 \hat{\mathcal A}_\varepsilon u\rightarrow W_{t_*,a_*}\quad\text{in }D^{1,2}(\R^d)
 \quad\text{as }n\rightarrow\infty,
\]
where $f(z)=|z|^{s-2}z$. In this proof $\|\cdot\|_{r,\varepsilon}$ denotes the
$L^r(\V_\varepsilon^d,m_{\V_\varepsilon^d})$ norm and $\|\cdot\|_{\varepsilon,*}$ the dual norm
associated with $|\cdot|_\varepsilon$. Applying Lemma~\ref{lem:kinetic}\textup{(i)},
\eqref{eq:extension-l2} and \eqref{eq:graph-gn} to finitely supported
functions and using their density in $D^{1,2}(\V_\varepsilon^d)$, we obtain
\begin{equation}\label{eq:lane-extension}
 |v|_\varepsilon=\|\nabla \hat{\mathcal A}_\varepsilon v\|_2,\qquad
 \|v\|_{s,\varepsilon}+\varepsilon^{-1}\|P_\varepsilon v-\hat{\mathcal A}_\varepsilon v\|_2\le C_d|v|_\varepsilon
 \quad(v\in D^{1,2}(\V_\varepsilon^d)).
\end{equation}

To test the equation with $t\partial_tW_{t,a}$, let
$K\subset(0,\infty)\times\R^d$ be a closed ball of positive radius
centered at $(t_*,a_*)$. For $(t,a)\in K$, set
\[
 B=W_{t,a},\qquad Z_0=t\partial_tB,\qquad Z_j=\partial_{a_j}B
 \quad(1\le j\le d).
\]
Let $\chi_R$ be a smooth cutoff equal to $1$ on $B_R(0)$ and $0$ outside
$B_{2R}(0)$, with $|\nabla\chi_R|\le C_d/R$. For $F=B,Z_0,\ldots,Z_d$,
since $|\partial^\alpha F(x)|\le C_{d,K,\alpha}(1+|x|)^{2-d-|\alpha|}$,
for $R\ge2$ and $0<\varepsilon\le1$ we obtain
\[
 |R_\varepsilon(F-\chi_RF)|_\varepsilon^2
 \le C_{d,K}\varepsilon^d\sum_{\substack{x\in\V_\varepsilon^d\\ |x|\ge R-\varepsilon}}
 (1+|x|)^{2-2d}\le C_{d,K} R^{2-d}.
\]
Thus $R_\varepsilon F\in D^{1,2}(\V_\varepsilon^d)$ and, by \eqref{eq:affine-approximation},
$|\nabla(\hat{\mathcal A}_\varepsilon R_\varepsilon F-F)(x)|\le C_{d,K}\varepsilon(1+|x|)^{-d}$ for almost every
$x\in\R^d$, so that $\|\nabla(\hat{\mathcal A}_\varepsilon R_\varepsilon F-F)\|_2\le C_{d,K}\varepsilon$ uniformly on $K$.
Moreover, since the estimate for $R_\varepsilon(F-\chi_RF)$ holds uniformly on
$K$ for $F=B,Z_0,\ldots,Z_d$, we have
\[
 R_\varepsilon(\chi_R W_{t,a})\rightarrow R_\varepsilon W_{t,a}
 \quad\text{in }C^1\big(K,D^{1,2}(\V_\varepsilon^d)\big)
 \quad\text{as }R\rightarrow+\infty .
\]
By compactness of $K$, identifying functions with their restrictions
to $\V_\varepsilon^d$ in the sums, we may choose $(t,a)\in K$ such that
\[
 \begin{aligned}
 |u-B|_\varepsilon
 &=\min_{(t',y)\in K}|u-W_{t',y}|_\varepsilon
 \le |u-R_\varepsilon W_{t_*,a_*}|_\varepsilon\\
 &\le \|\nabla(\hat{\mathcal A}_\varepsilon u-W_{t_*,a_*})\|_2+C_{d,K}\varepsilon
 \rightarrow0\quad\text{as }n\rightarrow\infty .
 \end{aligned}
\]
Together with $\|\nabla(B-\hat{\mathcal A}_\varepsilon R_\varepsilon B)\|_2\le C_{d,K}\varepsilon$, this gives
$\|\nabla(B-W_{t_*,a_*})\|_2\rightarrow0$ as $n\rightarrow\infty$.
By compactness of $K$ and injectivity of $(t,a)\mapsto W_{t,a}$,
$(t,a)\rightarrow(t_*,a_*)$ as $n\rightarrow\infty$. Thus $(t,a)\in K^\circ$
for all large $n$, and differentiating $|u-W_{t,a}|_\varepsilon^2$ at its minimum
gives, for $r=u-B$,
\[
 |r|_\varepsilon\rightarrow0\quad\text{as }n\rightarrow\infty,\qquad
 a_\varepsilon(r,Z_j)=0\quad(0\le j\le d).
\]

Set $\mathcal L_\varepsilon=-\Delta_\varepsilon-f'(B)$, $\rho_\varepsilon=-\Delta_\varepsilon B-f(B)$ and
$N=f(B+r)-f(B)-f'(B)r$, so that $\mathcal L_\varepsilon r=-\rho_\varepsilon+N$.
Taylor's formula for the centered differences gives
(see also \cite[Proposition~4.1, (26)]{GarayNovoa})
\begin{equation}\label{eq:lane-difference}
 \rho_\varepsilon(x)=-\frac{\varepsilon^2}{12}\sum_{j=1}^d\partial_j^4B(x)
            +O_{d,K}\big(\varepsilon^4(1+|x|)^{-d-4}\big).
\end{equation}
Since $-\Delta Z_0=f'(B)Z_0$, Taylor's formula also gives
\[
 \mathcal L_\varepsilon Z_0=(\Delta-\Delta_\varepsilon)Z_0
 =-\frac{\varepsilon^2}{12}\sum_{j=1}^d\partial_j^4Z_0
 +O_{d,K}\big(\varepsilon^4(1+|x|)^{-d-4}\big).
\]
By \eqref{eq:lane-difference}, H\"older's inequality on $\V_\varepsilon^d$
and \eqref{eq:lane-extension}, we obtain
$\|\rho_\varepsilon\|_{\varepsilon,*}+\|\mathcal L_\varepsilon Z_0\|_{\varepsilon,*}\le C_{d,K}\varepsilon^2$.
Moreover, for $\theta=\min\{1,s-2\}$,
\[
 |N|\le C_d(B+|r|)^{s-2-\theta}|r|^{1+\theta},
 \qquad
 \|N\|_{\varepsilon,*}\le C_d\|N\|_{s/(s-1),\varepsilon}\le C_{d,K}|r|_\varepsilon^{1+\theta}.
\]

We claim that $|r|_\varepsilon=O_{d,K}(\varepsilon^2)$ as $n\rightarrow\infty$.
Otherwise, passing to a subsequence with $|r|_\varepsilon/\varepsilon^2\rightarrow\infty$
as $n\rightarrow\infty$ and setting $v=r/|r|_\varepsilon$, we obtain
\[
 |v|_\varepsilon=1,\qquad a_\varepsilon(v,Z_j)=0,\qquad
 \|\mathcal L_\varepsilon v\|_{\varepsilon,*}\le C_{d,K}(\varepsilon^2/|r|_\varepsilon+|r|_\varepsilon^\theta)
 \rightarrow0\quad\text{as }n\rightarrow\infty .
\]
By \eqref{eq:lane-extension} and the Sobolev inequality on $\R^d$,
$\|\hat{\mathcal A}_\varepsilon v\|_{H^1(B_R)}\le C_{d,R}$ on every ball $B_R$ centered at $0$.
Since $H^1(B_R)$ is compactly embedded in $L^2(B_R)$ and
$\|P_\varepsilon v-\hat{\mathcal A}_\varepsilon v\|_2\le C_d\varepsilon$, along a further subsequence we obtain
\[
 \hat{\mathcal A}_\varepsilon v\rightharpoonup v_0\quad\text{in }D^{1,2}(\R^d),\qquad
 P_\varepsilon v\rightarrow v_0\quad\text{in }L^2_{\rm loc}(\R^d)
 \qquad\text{as }n\rightarrow\infty .
\]
For every $\zeta\in C_c^\infty(\R^d)$, by \eqref{eq:affine-approximation}
and \eqref{eq:lane-extension} we have
$\nabla \hat{\mathcal A}_\varepsilon R_\varepsilon\zeta\rightarrow\nabla\zeta$ in $L^2(\R^d)$ as $n\rightarrow\infty$
and
\[
 |\langle\mathcal L_\varepsilon v,R_\varepsilon\zeta\rangle|
 \le\|\mathcal L_\varepsilon v\|_{\varepsilon,*}|R_\varepsilon\zeta|_\varepsilon
 \le C_{d,\zeta}\|\mathcal L_\varepsilon v\|_{\varepsilon,*}\rightarrow0
 \qquad\text{as }n\rightarrow\infty .
\]
Since $P_\varepsilon B\rightarrow W_{t_*,a_*}$ and $P_\varepsilon R_\varepsilon\zeta\rightarrow\zeta$
locally uniformly on $\R^d$, by polarization in \eqref{eq:lane-extension}
we obtain, as $n\rightarrow\infty$,
\[
 \begin{aligned}
 \langle \mathcal L_\varepsilon v,R_\varepsilon\zeta\rangle
 &=\int_{\R^d}\nabla \hat{\mathcal A}_\varepsilon v\cdot\nabla \hat{\mathcal A}_\varepsilon R_\varepsilon\zeta\,dx
 -\int_{\R^d} f'(P_\varepsilon B)P_\varepsilon v\,P_\varepsilon R_\varepsilon\zeta\,dx\\
 &\rightarrow\int_{\R^d}\nabla v_0\cdot\nabla\zeta\,dx
 -\int_{\R^d} f'(W_{t_*,a_*})v_0\zeta\,dx=0 .
 \end{aligned}
\]
Moreover, denoting by $Z_{j,*}$ the function $Z_j$ at $(t_*,a_*)$,
we obtain
\[
 0=a_\varepsilon(v,Z_j)=\int_{\R^d}\nabla \hat{\mathcal A}_\varepsilon v\cdot\nabla \hat{\mathcal A}_\varepsilon R_\varepsilon Z_j\,dx
 \rightarrow\int_{\R^d}\nabla v_0\cdot\nabla Z_{j,*}\,dx
 \quad\text{as }n\rightarrow\infty
\]
for $0\le j\le d$. By \cite[Theorem~1.1, $p=2$]{PistoiaVaira},
$v_0\in\operatorname{span}\{Z_{0,*},\ldots,Z_{d,*}\}$, so that
$\|\nabla v_0\|_2^2=0$ and hence $v_0=0$.

To show that $v_0=0$ contradicts $|v|_\varepsilon=1$, we use
$f'(B)\le C_{d,K}(1+|x|)^{-4}$ and \eqref{eq:lane-extension} to obtain,
for $R\ge2$,
\[
 \varepsilon^d\sum_{|x|>R}f'(B)v^2
 \le\|\mathbf1_{\{|x|>R\}}f'(B)\|_{d/2,\varepsilon}\|v\|_{s,\varepsilon}^2
 \le C_{d,K}R^{-2}.
\]
By $P_\varepsilon v\rightarrow0$ in $L^2_{\rm loc}(\R^d)$ as $n\rightarrow\infty$,
\[
 1=\limsup_{n\rightarrow\infty}\left(\langle \mathcal L_\varepsilon v,v\rangle+
 \varepsilon^d\sum_x f'(B)v^2\right)\le C_{d,K}R^{-2},
\]
which is impossible for sufficiently large $R$. Thus
$|r|_\varepsilon\le C_{d,K}\varepsilon^2$ for all sufficiently large $n$.

Finally, testing $\mathcal L_\varepsilon r=-\rho_\varepsilon+N$ with $Z_0$ and using
$\|\mathcal L_\varepsilon Z_0\|_{\varepsilon,*}\le C_{d,K}\varepsilon^2$ and
$\|N\|_{\varepsilon,*}\le C_{d,K}|r|_\varepsilon^{1+\theta}$, we obtain
\begin{equation}\label{eq:lane-scale}
 |\langle\rho_\varepsilon,Z_0\rangle|
 \le\|\mathcal L_\varepsilon Z_0\|_{\varepsilon,*}|r|_\varepsilon+\|N\|_{\varepsilon,*}|Z_0|_\varepsilon
 =o(\varepsilon^2)\qquad\text{as }n\rightarrow\infty .
\end{equation}
On the other hand, integrating twice by parts gives
\[
 \int_{\R^d}\partial_j^4B\,Z_0\,dx
 =\frac t2\partial_t\|\partial_{jj}W_{t,a}\|_2^2
 =t^2\|\partial_{jj}W\|_2^2 .
\]
Since $(t,a)\rightarrow(t_*,a_*)$ as $n\rightarrow\infty$ and
\[
 |\partial_j^4B(x)Z_0(x)|\le C_{d,K}(1+|x|)^{-2d}
 \qquad(x\in\R^d,\ 1\le j\le d),
\]
by \eqref{eq:lane-difference} and Lebesgue's dominated convergence theorem
applied to the piecewise constant extensions, we obtain
\[
 \varepsilon^{-2}\langle\rho_\varepsilon,Z_0\rangle
 \rightarrow-\frac{t_*^2}{12}\sum_{j=1}^d\|\partial_{jj}W\|_2^2<0
 \qquad\text{as }n\rightarrow\infty,
\]
contrary to \eqref{eq:lane-scale}. This completes the proof.
\end{proof}

\noindent
\textbf{Conflict of interest.}
On behalf of all authors, the corresponding author states that there is no conflict of interest.

\medskip

\noindent
\textbf{Ethics approval.}
 Not applicable.

\medskip

\noindent
\textbf{Data Availability Statements.}
Data sharing is not applicable to this article as no datasets were generated or analysed during the current study.

\medskip

\noindent
\textbf{AI Declaration.}
ChatGPT (GPT-6.3) was used only to improve the English and the clarity of the exposition in the preparation of this manuscript. All suggestions were independently reviewed and verified by the authors, who take full responsibility for the content of the paper.

\noindent\textbf{Acknowledgements.}
The authors would like to thank Dr. Zhentao He for helpful discussions and suggestions.  C. Ji is partially supported by National Natural Science Foundation of China (No. 12571117).


\begin{thebibliography}{99}
\bibitem{AdamiDovetta}
R. Adami and S. Dovetta,
\href{https://arxiv.org/abs/1811.01386}{\emph{One-dimensional versions of
three-dimensional system: ground states for the NLS on the spatial grid}},
Rend. Mat. Appl. (7) \textbf{39} (2018), 181--194.

\bibitem{AdamiDovettaSerraTilli}
R. Adami, S. Dovetta, E. Serra and P. Tilli,
\href{https://doi.org/10.2140/apde.2019.12.1597}{\emph{Dimensional crossover
with a continuum of critical exponents for NLS on doubly periodic metric
graphs}}, Anal. PDE \textbf{12} (2019), 1597--1612.

\bibitem{AmbrosettiBadiale}
A. Ambrosetti and M. Badiale,
\href{https://doi.org/10.1016/S0294-1449(97)89300-6}{\emph{Homoclinics:
Poincar\'e--Melnikov type results via a variational approach}}, Ann. Inst.
H. Poincar\'e C Anal. Non Lin\'eaire \textbf{15} (1998), 233--252.

\bibitem{BambusiPenati}
D. Bambusi and T. Penati,
\href{https://doi.org/10.1088/0951-7715/23/1/008}{\emph{Continuous approximation
of breathers in one- and two-dimensional DNLS lattices}},
Nonlinearity \textbf{23} (2010), 143--157.

\bibitem{BartschSoave}
T. Bartsch and N. Soave,
\href{https://doi.org/10.1016/j.jfa.2017.01.025}{\emph{A natural
constraint approach to normalized solutions of nonlinear Schr\"odinger
equations and systems}}, J. Funct. Anal. \textbf{272} (2017), 4998--5037.

\bibitem{BartschSoaveCorrection}
T. Bartsch and N. Soave,
\href{https://doi.org/10.1016/j.jfa.2018.02.007}{\emph{Correction to:
``A natural constraint approach to normalized solutions of nonlinear
Schr\"odinger equations and systems'' [J. Funct. Anal. 272 (12) (2017)
4998--5037]}}, J. Funct. Anal. \textbf{275} (2018), 516--521.

\bibitem{BieganowskiMederski}
B. Bieganowski and J. Mederski,
\href{https://doi.org/10.1016/j.jfa.2021.108989}{\emph{Normalized ground
states of the nonlinear Schr\"odinger equation with at least mass critical
growth}}, J. Funct. Anal. \textbf{280} (2021), 108989.

\bibitem{BCJS24}
J. Borthwick, X. Chang, L. Jeanjean and N. Soave,
\href{https://doi.org/10.1090/tran/9145}{\emph{Bounded Palais--Smale
sequences with Morse type information for some constrained functionals}},
Trans. Amer. Math. Soc. \textbf{377} (2024), 4481--4517.

\bibitem{BrezisLieb}
H. Brezis and E. Lieb,
\href{https://doi.org/10.1090/S0002-9939-1983-0699419-3}{\emph{A relation
between pointwise convergence of functions and convergence of functionals}},
Proc. Amer. Math. Soc. \textbf{88} (1983), 486--490.

\bibitem{CarlenFrankLieb}
E. A. Carlen, R. L. Frank and E. H. Lieb,
\href{https://doi.org/10.1007/s00039-014-0253-z}{\emph{Stability
estimates for the lowest eigenvalue of a Schr\"odinger operator}},
Geom. Funct. Anal. \textbf{24} (2014), 63--84,
\href{https://arxiv.org/abs/1301.5032v2}{arXiv:1301.5032v2}.

\bibitem{Cazenave}
T. Cazenave, \href{https://doi.org/10.1090/cln/010}{\emph{Semilinear
Schr\"odinger equations}}, Courant Lecture Notes in Mathematics, vol.~10,
Courant Institute of Mathematical Sciences, New York, and American
Mathematical Society, Providence, RI, 2003.

\bibitem{CazenaveLions}
T. Cazenave and P.-L. Lions,
\href{https://doi.org/10.1007/BF01403504}{\emph{Orbital stability of
standing waves for some nonlinear Schr\"odinger equations}}, Comm. Math.
Phys. \textbf{85} (1982), 549--561.

\bibitem{Cohn}
H. Cohn, \href{https://doi.org/10.1142/9789814324359_0152}{\emph{Order
and disorder in energy minimization}}, in \emph{Proceedings of the International Congress of Mathematicians,
Hyderabad, 2010}, vol.~IV, Hindustan Book Agency, New Delhi, 2010,
pp.~2416--2443.

\bibitem{Dovetta}
S. Dovetta, \href{https://doi.org/10.1016/j.aim.2024.109633}{\emph{Singular limit of periodic metric grids}}, Adv. Math.
\textbf{444} (2024), 109633.

\bibitem{DovettaJeanjeanSerra}
S. Dovetta, L. Jeanjean and E. Serra,
\href{https://doi.org/10.1017/prm.2025.29}{\emph{Normalized solutions of
$L^2$-supercritical NLS equations on non-compact metric graphs}}, Proc. Roy. Soc. Edinburgh Sect. A, First View (11 December 2025), 1--34.

\bibitem{Ekeland}
I. Ekeland, \href{https://doi.org/10.1016/0022-247X(74)90025-0}{\emph{On the
variational principle}}, J. Math. Anal. Appl. \textbf{47} (1974), 324--353.

\bibitem{Frank}
R. L. Frank, \href{https://www.math.lmu.de/~frank/luminy140202.pdf}{\emph{Ground states of semi-linear PDEs}}, lecture notes for the summer school \emph{Current Topics in Mathematical Physics},
Luminy, September 2013.

\bibitem{GarayNovoa}
N. Garay and J. Novoa, \emph{Failure of the subcritical Liouville property
for the Lane--Emden equation on $\Z^d$}, 2026,
\href{https://arxiv.org/abs/2612.03397}{arXiv:2612.03397}.

\bibitem{GnutzmannWaltner}
S. Gnutzmann and D. Waltner,
\href{https://doi.org/10.1103/PhysRevE.93.032204}{\emph{Stationary waves on
nonlinear quantum graphs: General framework and canonical perturbation
theory}}, Phys. Rev. E \textbf{93} (2016), 032204.

\bibitem{HeJi}
Z. He and C. Ji, \emph{Singular limit of lattice graphs and its application to
critical Lane--Emden equations on lattice graphs}, 2026,
\href{https://arxiv.org/abs/2606.03150v3}{arXiv:2606.03150v3}.

\bibitem{HeJiTao}
Z. He, C. Ji and Y. Tao, \emph{Existence of normalized solutions to
nonlinear Schr\"odinger equations on lattice graphs}, 2025,
\href{https://arxiv.org/abs/2507.01591}{arXiv:2507.01591}.

\bibitem{IkomaTanaka}
N. Ikoma and K. Tanaka,
\href{https://doi.org/10.57262/ade/1571731543}{\emph{A note on deformation
argument for $L^2$ normalized solutions of nonlinear Schr\"odinger equations
and systems}}, Adv. Differential Equations \textbf{24} (2019), 609--646.

\bibitem{Jeanjean}
L. Jeanjean,
\href{https://doi.org/10.1016/S0362-546X(96)00021-1}{\emph{Existence of
solutions with prescribed norm for semilinear elliptic equations}},
Nonlinear Anal. \textbf{28} (1997), 1633--1659.

\bibitem{Je99}
L. Jeanjean,
\href{https://doi.org/10.1017/S0308210500013147}{\emph{On the existence
of bounded Palais--Smale sequences and application to a
Landesman--Lazer-type problem set on $\R^N$}},
Proc. Roy. Soc. Edinburgh Sect. A \textbf{129} (1999), 787--809.

\bibitem{JeanjeanLu}
L. Jeanjean and S.-S. Lu,
\href{https://doi.org/10.1088/1361-6544/ab435e}{\emph{Nonradial normalized
solutions for nonlinear scalar field equations}}, Nonlinearity
\textbf{32} (2019), 4942--4966.

\bibitem{JeanjeanLu2020}
{\frenchspacing
L. Jeanjean and S.-S. Lu,
\href{https://doi.org/10.1007/s00526-020-01828-z}{\emph{A mass
supercritical problem revisited}}, Calc. Var. Partial Differential
Equations \textbf{59}~(2020),~174.\par}

\bibitem{JenkinsonWeinstein}
M. Jenkinson and M. I. Weinstein,
\href{https://doi.org/10.1088/0951-7715/29/1/27}{\emph{Onsite and offsite
bound states of the discrete nonlinear Schr\"odinger equation and the
Peierls--Nabarro barrier}}, Nonlinearity \textbf{29} (2016), 27--86.

\bibitem{PistoiaVaira}
A. Pistoia and G. Vaira,
\href{https://doi.org/10.1017/prm.2020.7}{\emph{Nondegeneracy of the bubble
for the critical $p$-Laplace equation}}, Proc. Roy. Soc. Edinburgh Sect. A
\textbf{151} (2021), 151--168.

\bibitem{Soave2020}
N. Soave,
\href{https://doi.org/10.1016/j.jde.2020.05.016}{\emph{Normalized ground
states for the NLS equation with combined nonlinearities}},
J. Differential Equations \textbf{269} (2020), 6941--6987.

\bibitem{Str88}
M. Struwe,
\href{https://doi.org/10.1007/BF02392272}{\emph{The existence of surfaces
of constant mean curvature with free boundaries}},
Acta Math. \textbf{160} (1988), 19--64.

\bibitem{Talenti}
G. Talenti, \href{https://doi.org/10.1007/BF02418013}{\emph{Best constant
in Sobolev inequality}}, Ann. Mat. Pura Appl. (4) \textbf{110}
(1976), 353--372.

\bibitem{WeinsteinSharp}
M. I. Weinstein,
\href{https://doi.org/10.1007/BF01208265}{\emph{Nonlinear Schr\"odinger
equations and sharp interpolation estimates}}, Comm. Math. Phys.
\textbf{87} (1983), 567--576.

\bibitem{Weinstein}
M. I. Weinstein,
\href{https://doi.org/10.1088/0951-7715/12/3/314}{\emph{Excitation
thresholds for nonlinear localized modes on lattices}}, Nonlinearity
\textbf{12} (1999), 673--691.
\end{thebibliography}
\end{document}